\pdfoutput=1
\documentclass[11pt]{article}
\usepackage[T1]{fontenc}
\usepackage{lmodern,microtype}
\usepackage[margin=1in]{geometry}
\usepackage{amsmath,amssymb,amsthm,mathtools,enumitem,needspace}
\usepackage{booktabs,tabularx,tikz}
\usetikzlibrary{arrows.meta,positioning,calc}
\definecolor{proofblue}{RGB}{35,79,115}
\definecolor{proofgreen}{RGB}{42,108,86}
\definecolor{proofamber}{RGB}{145,93,22}
\tikzset{proofbox/.style={draw=proofblue,fill=proofblue!5,rounded corners=2pt,align=center,inner sep=6pt,font=\small},proofarrow/.style={-{Stealth[length=2mm]},thick,draw=proofblue}}
\usepackage[hidelinks]{hyperref}
\newtheorem{theorem}{Theorem}[section]
\newtheorem{lemma}[theorem]{Lemma}
\newtheorem{proposition}[theorem]{Proposition}
\newtheorem{corollary}[theorem]{Corollary}

\newtheorem{question}[theorem]{Question}
\theoremstyle{remark}\newtheorem{remark}[theorem]{Remark}
\newcommand{\R}{\mathbb R}\newcommand{\Q}{\mathbb Q}\newcommand{\Z}{\mathbb Z}
\DeclareMathOperator{\rec}{rec}\DeclareMathOperator{\cone}{cone}
\DeclareMathOperator{\conv}{conv}\DeclareMathOperator{\spanof}{span}
\DeclareMathOperator{\relint}{relint}\DeclareMathOperator{\size}{size}
\newcommand{\norm}[1]{\lVert#1\rVert}

\newtheorem{fact}[theorem]{Fact}

\newtheorem*{attainmentobservation}{Observation}
\theoremstyle{definition}
\newtheorem{definition}[theorem]{Definition}

\newcommand{\C}{\mathbb C}
\DeclareMathOperator{\intr}{int}

\newcommand{\F}{\mathbb F}\newcommand{\Log}{\operatorname{Log}}

\title{Cubic Integer Programming:\\Unboundedness and the Size of Optimal Solutions}
\author{Cinar Ari \qquad Alberto Del Pia \qquad Robert Hildebrand}
\date{}
\begin{document}
\maketitle

\begin{abstract}
We study rational cubic optimization over the integer points of unbounded rational polyhedra. In every fixed dimension, we give a polynomial-time algorithm that detects integer infeasibility, unboundedness below, or boundedness below of the objective on a nonempty integer feasible set. The algorithm reduces the search for a descent ray to polynomially many bounded rational integer quadratic programs. In contrast, already in dimension three, every optimizer can require exponentially many bits, even when the optimal value is one. We show that threshold feasibility in dimension three is in NP, and that for some $c>0$ it is NP-hard to distinguish optimal value $1$ from optimal value at least $2^{c\cdot\varphi}$ for objectives bounded below, where $\varphi$ is the input length. So threshold feasibility is NP-complete, and positive optimal values are NP-hard to approximate within a factor $2^{c\cdot\varphi}$. Compact representations give polynomial-size certificates. With an NP oracle, exact optimal values and compact representations of optimizers can then be computed in polynomial time, that is, in $\mathrm{FP}^{\mathrm{NP}}$. We prove polynomial bounds on optimizer encoding length when the cubic zero set on the recession cone is a finite union of rational polyhedral cones, and give further sufficient conditions for short optimizers.
\end{abstract}



% Part of repository-root main.tex. Stable labels are shared across these files.
\section{Introduction}\label{sec:intro}

We study the cubic integer optimization problem
\begin{equation}\label{eq:cubic-ip}
 \inf\bigl\{f(\boldsymbol{x}):\ \boldsymbol{x}\in P\cap\Z^n\bigr\},
 \qquad P=\{\boldsymbol{x}\in\R^n:A\boldsymbol{x}\le\boldsymbol{b}\},
\end{equation}
where $A$ and $\boldsymbol b$ are rational and $f$ has rational coefficients and degree at most three. Our focus is on unbounded polyhedra. Even when the objective has a finite minimum, an optimal integer solution may require exponentially many bits to write down. Thus the complexity of computing the optimal value must be distinguished from the size of an optimizer.

For bounded $P$, Ari and Hildebrand \cite[Theorem~1.2]{AHHidden} give a polynomial-time algorithm in every fixed dimension. In dimension two, Del Pia, Hildebrand, Weismantel, and Zemmer \cite{DHWZ} establish polynomial-time solvability over arbitrary rational polyhedra. We investigate the unbounded case in higher fixed dimension. Our results address three questions: whether the objective is unbounded below, how difficult it is to compute a finite optimal value, and how an optimizer can be represented.

Cubic objectives also arise in congestion costs and energy models \cite{PaccagnanGairing,BansalSpeed}. Third-moment portfolio objectives, combined with integer trading lots, provide another motivation for cubic integer optimization \cite{WangPortfolio,BonamiLejeune}.

We use the binary Turing model. The input length $\varphi$ includes the rational coefficients of $f$ and the inequality description of $P$; for threshold feasibility it also includes the rational threshold $\tau$. Integer coordinates are encoded in binary, and fixed parameters are specified in each complexity statement.

\paragraph{Size of optimal solutions.}
A rational polynomial that is bounded below on a nonempty integer feasible set attains its minimum. This does not, however, guarantee an optimizer of polynomial encoding length.

\begin{theorem}[Exponentially long optimal solutions]\label{thm:largeoptimizers}  
There is a family of rational cubic integer optimization problems over rational polyhedra in $\R^3$, of binary input length $\varphi$, with minimum value $1$, for which every integer minimizer has encoding length $2^{\Omega(\varphi)}$.
\end{theorem}

The construction uses a cubic Pell equation. An integer transformation generates solutions of value one, and a congruence excludes the first many solutions in this sequence. The proof uses a factorization and integer inequalities to establish the resulting growth. This rules out a polynomial-time algorithm that always writes an optimizer explicitly, even in dimension three. It leaves open the possibility of computing the optimal value or returning an optimizer in a compact form.

\paragraph{Testing unboundedness.}
Del Pia \cite[Propositions~4--5]{DPnew} proves that a cubic objective is unbounded below on $P\cap\Z^n$ if and only if there are an integer feasible point $\boldsymbol z$ and a nonzero direction $\boldsymbol d\in\rec(P)$ such that
\[
 f(\boldsymbol z+t\boldsymbol d)\longrightarrow-\infty
 \qquad(t\longrightarrow+\infty).
\]
The direction may be irrational, so the ray need not contain any other integer point. Nevertheless, Del Pia's characterization makes such a pair a certificate of integer unboundedness. Our algorithm finds a certificate with an algebraic direction, represented by finite exact data, or establishes that the objective is bounded below.

\begin{theorem}[Polynomial-time unboundedness testing]\label{thm:decision}
For every fixed $n\ge1$, there is a polynomial-time algorithm that, given a rational polyhedron $P\subseteq\R^n$ and a rational polynomial $f$ of degree at most three, returns exactly one of the following: a report that $P\cap\Z^n$ is empty; a polynomial-size algebraic descent-ray certificate proving unboundedness below; or a report that $P\cap\Z^n$ is nonempty and $f$ is bounded below on it.
\end{theorem}

The algorithm reduces the search for a decreasing ray to polynomially many bounded rational integer quadratic programs (IQPs) in at most $n$ variables, which are solved using \cite[Theorem~1.1]{AHHidden}. The main additional difficulty is that candidate directions may be algebraic. Our auxiliary lemmas provide the geometric description and the encoding bounds needed to carry out this reduction.

\paragraph{Short integer solutions.}
The absence of short optimizers does not prevent short certificates of arbitrarily low values on unbounded instances. In every fixed dimension, if the objective is unbounded below, there is a feasible integer point below any prescribed rational threshold whose encoding length is polynomial in the instance and threshold lengths (Theorem~\ref{thm:main}).

We also give a sufficient condition for short optimizers when the objective is bounded below. If the zero set of the homogeneous cubic part on the recession cone is a finite union of rational polyhedral cones, an optimizer of polynomial encoding length exists whenever the dimension of the recession cone is fixed (Theorem~\ref{thm:rational-localization}). The bound is uniform in the ambient dimension. When the ambient dimension is fixed as well, it yields a polynomial-time optimization algorithm.

\paragraph{Optimization in dimension three.}
An optimizer with exponentially many bits may still have a representation of polynomial size. We use either explicit binary coordinates or a repeated-squaring program with data for checking feasibility and objective value without expanding the coordinates (Definition~\ref{adp:def:comprep}). This allows us to study threshold feasibility---whether some feasible integer point has value at most a given $\tau$---even when no short optimizer exists.

\begin{theorem}[Optimization in dimension three]\label{thm:optimization}
\begin{enumerate}[label=(\roman*)]
\item Cubic integer threshold feasibility in dimension three, that is, deciding for a rational cubic $f$, a rational polyhedron $P\subseteq\R^3$ and $\tau\in\Q$ whether $f(\boldsymbol x)\le\tau$ for some $\boldsymbol x\in P\cap\Z^3$, is in NP.
\item There is a constant $c>0$ such that, for a rational polyhedron $P\subseteq\R^3$ and a rational cubic $f$ bounded below on $P\cap\Z^3\ne\varnothing$ with optimal value either $1$ or at least $2^{c\cdot\varphi}$, it is NP-hard to decide which of the two holds. This holds even when $f$ and $P$ have integer coefficients. In particular, approximating the optimal value within a factor $2^{c\cdot\varphi}$ is NP-hard.
\item For a rational polyhedron $P\subseteq\R^3$ and a rational cubic $f$ bounded below on $P\cap\Z^3\ne\varnothing$, the exact optimal value and a compact representation of an optimizer can be computed in polynomial time with an NP oracle, that is, in $\mathrm{FP}^{\mathrm{NP}}$.
\end{enumerate}
\end{theorem}

Here $\mathrm{FP}^{\mathrm{NP}}$ denotes the functions computable in deterministic polynomial time with an oracle for an NP-complete decision problem \cite[Section~3]{Krentel88}. Queries may depend on earlier answers; writing queries and output counts toward the running time, while an oracle answer costs one step. Part~(iii) returns the optimal value as a binary-encoded rational number and an optimizer in compact form. It does not require expanding the optimizer's coordinates or assert polynomial-time optimization without an oracle.

Parts~(i) and~(ii) establish NP-completeness of threshold feasibility in dimension three, even on nonempty bounded-below instances. Wei \cite{Wei26b} independently proves NP-hardness over $\Z^3_+$ with an optimal-value gap between $1$ and $2$, and conjectures NP membership. Part~(i) proves this conjecture and applies more generally to every rational polyhedron in dimension three. Our hardness result gives an exponential approximation gap, but uses translates of rational simplicial cones; it does not establish that stronger gap over $\Z^3_+$.

The upper bounds in parts~(i) and~(iii) rest on a classification. In dimension three, a feasible bounded-below instance either has an optimizer of polynomial encoding length, or its objective is, after a rational affine change of coordinates, a positive multiple of a cubic Pell form plus a constant, with zero direction in the interior of the recession cone (Corollary~\ref{oc:cor:dim3P}). Thus objectives of the kind used for Theorem~\ref{thm:largeoptimizers} are the only obstruction to short optimizers in dimension three.

\paragraph{Organization.}
Section~\ref{sec:preliminaries} gives the notation, exact representations of algebraic numbers, and standard tools. Section~\ref{sec:shared} proves the two supporting lemmas on short quadratic witnesses and zero sets of nonnegative homogeneous polynomials. Section~\ref{sec:unboundedness-main} proves Theorem~\ref{thm:decision} by reducing unboundedness testing to bounded IQP, and derives the short-threshold-witness result. Section~\ref{sec:finiteoptima} establishes sufficient conditions for short optimizers, including the rational-zero result. Section~\ref{sec:pell-long} proves Theorem~\ref{thm:largeoptimizers} through the elementary cubic Pell construction. Section~\ref{adp:sec:prelim} develops the arithmetic tools shared by the last two sections: companion-matrix identities, multiplicative lattices, and Pell orbits. Section~\ref{sec:optimization-three} proves the hardness result in Theorem~\ref{thm:optimization}(ii). Section~\ref{sec:certificates-three} proves parts~(i) and~(iii) through the classification of instances without short optimizers and compact-certificate arguments. Section~\ref{sec:open} concludes with open questions. Appendix~\ref{app:encoding} gives the detailed arithmetic estimates, and Appendix~\ref{app:threshold-witnesses} proves the short-threshold-witness bound.

% Part of repository-root main.tex. Stable labels are shared across these files.
\section{Preliminaries}\label{sec:preliminaries}

This section fixes the notation and representations of rational and algebraic data. It also records the polynomial identities, feasibility results, and arithmetic and polyhedral bounds used in the proofs. The two principal supporting lemmas are established separately in Section~\ref{sec:shared}.

\subsection{Polyhedra, dimensions, and encoding}
Throughout, $P\subseteq\R^n$ is a rational polyhedron given by linear inequalities. We write $\rec(P)$ for its recession cone, $\conv$ and $\cone$ for convex and conic hulls, and $\spanof$ for linear span. The symbols $\intr$ and $\relint$ denote interior and relative interior. A cone is pointed if it contains no nonzero line.

We write $\boldsymbol0$ and $\boldsymbol1$ for the zero and all-ones vectors, with dimension determined by context. Vectors are written in bold, including bases and generators viewed as points or directions; scalar coordinates and scalar indices remain in ordinary type. Multi-indices are bold, whereas individual field elements are written in ordinary type. Vector norms without a subscript are Euclidean; $\norm{\boldsymbol{x}}_\infty$ is the maximum norm. Matrix norms without a subscript are induced Euclidean norms; the subscript $\infty$ specifies the induced maximum norm. We use $\Z_+=\Z_{\ge0}$ and $\R_+=\R_{\ge0}$. The symbol $\log$ denotes the natural logarithm; binary-length estimates use $\log_2$.

All rational data use explicit binary encoding. The input length $\varphi$ includes the dimension and all nonzero polynomial terms, and $\varphi\ge n$ is assumed.
\subsection{Exact representations of irrational solutions}\label{sec:exact-representations}
Although the input data are rational, the search for a decreasing ray can produce an irrational direction. To return such a direction as a finite certificate and check polynomial equalities and inequalities exactly, we need a representation of its algebraic coordinates.

An algebraic solution can be specified by finite rational data, even when its coordinates are irrational. We use a \emph{primitive-element representation with an isolating interval}: an irreducible polynomial $p\in\Z[t]$, rational numbers $a<b$ such that $p$ has exactly one real root $\theta$ in $(a,b)$, and coordinate polynomials $q_i\in\Q[t]$ of degree less than $D=\deg p$. These data specify the vector by $x_i=q_i(\theta)$. Equivalently, all coordinates are given in the power basis $1,\theta,\ldots,\theta^{D-1}$ of one number field. The encoding length counts the binary lengths of all polynomial coefficients and interval endpoints, including the numerators and denominators of rational data.

For example,
\[
 p(t)=t^2-2,\qquad (a,b)=(1,2),\qquad
 (q_1(t),q_2(t),q_3(t))=(1,t,1+t)
\]
specifies $(1,\sqrt2,1+\sqrt2)$ exactly. The interval selects the positive root; it is not a prescribed numerical approximation to that root.

In real algebraic geometry, a \emph{Thom encoding} selects a real root by the signs of the successive derivatives of its defining polynomial. A \emph{real univariate representation} specifies a vector through rational functions $g_i(\theta)/g_0(\theta)$, with $g_0(\theta)\ne0$, and a selected real root $\theta$, commonly given by a Thom encoding. These are standard alternatives to the convention above; see \cite[Definition~2.29 and Section~12.4]{BPR} for the definitions and \cite[Chapters~10--14]{BPR} for algorithms.

These representations support effective exact arithmetic, equality and sign tests, and rational approximation to any requested precision. In particular, whether a polynomial vanishes at an encoded point is decided exactly, rather than inferred from a small numerical residual. For the bounded-degree number fields used here, the required operations have polynomial bit complexity in the encoded data and, for approximation, the requested precision. Thus ``compute an algebraic solution'' means return its finite exact representation. The continuous feasibility subroutines below use this meaning of output; they do not require an infinite decimal expansion or an oracle for arbitrary real numbers.

A ray certificate consists of ${\boldsymbol{z}}\in P\cap\Z^n$ and $\boldsymbol0\ne {\boldsymbol{d}}\in\rec(P)$ with $f({\boldsymbol{z}}+t{\boldsymbol{d}})\to-\infty$. Its integer starting point is encoded in binary and its algebraic direction by the representation just described.

An \emph{effectively computable} bound means that the proof gives an algorithm for constructing the bound from the fixed parameters. We call data \emph{short} if their encoding length is bounded by an effectively computable polynomial in the input length. Its constants may depend only on parameters explicitly fixed in the statement, such as the dimension of the recession cone or the coefficient-field degree. The polynomial may change between statements. This is a bound on binary length: a coordinate of magnitude $2^{\varphi^2}$ is still short.

We use \emph{localization} to mean proving that a box with polynomial encoding length contains a feasible point or an optimizer, as specified in each statement. A \emph{slice} is the intersection with one equation $\boldsymbol{a}^\top\boldsymbol{x}=k$; a \emph{slab} is the region between two parallel hyperplanes. These terms describe the sets used in the proofs.

A fixed dimension fixes the number of coordinates, not their magnitudes. Fixing the dimension of the recession cone bounds only $\dim\rec(P)$; $n$ may still grow. We state explicitly which restriction each size or running-time bound requires.

\subsection{Cubic decomposition and ray coefficients}

A polynomial $h$ is \emph{homogeneous of degree $d$} if all its nonzero monomials have total degree $d$. Equivalently, scaling the variables scales the value by $t^d$: $h(t\boldsymbol{x})=t^d h(\boldsymbol{x})$. The following derivative identities will be used repeatedly.

For homogeneous $h$ of degree $d$, differentiating $h(t\boldsymbol{x})=t^dh(\boldsymbol{x})$ and then its gradient gives Euler's identities
\[
 \boldsymbol{x}^\top\nabla h(\boldsymbol{x})=dh(\boldsymbol{x}),\qquad
 \nabla^2h(\boldsymbol{x})\boldsymbol{x}=(d-1)\nabla h(\boldsymbol{x}).
\]
In particular, a stationary point of a homogeneous cubic is a zero and lies in the kernel of its Hessian.

We write a rational polynomial of degree at most three as
\[
 f({\boldsymbol{x}})=F({\boldsymbol{x}})+Q({\boldsymbol{x}})+{\boldsymbol{a}}^\top {\boldsymbol{x}}+c,\qquad Q({\boldsymbol{x}})={\boldsymbol{x}}^\top M{\boldsymbol{x}},\quad M=M^\top,
\]
on $\R^n$, with $F$ homogeneous cubic and $Q$ homogeneous quadratic; either may vanish identically. Define
\[
 \boldsymbol{\gamma}({\boldsymbol{d}}):=\nabla F({\boldsymbol{d}}),\qquad
 b({\boldsymbol{x}},{\boldsymbol{d}}):=Q({\boldsymbol{d}})+\boldsymbol{\gamma}({\boldsymbol{d}})^\top {\boldsymbol{x}},
\]
\[
 \ell({\boldsymbol{x}},{\boldsymbol{d}}):=\nabla F({\boldsymbol{x}})^\top {\boldsymbol{d}}+2{\boldsymbol{x}}^\top M{\boldsymbol{d}}+{\boldsymbol{a}}^\top {\boldsymbol{d}}.
\]
Taylor expansion and homogeneity give
\begin{equation}\label{eq:ray}
 f({\boldsymbol{x}}+t{\boldsymbol{d}})=f({\boldsymbol{x}})+t\ell({\boldsymbol{x}},{\boldsymbol{d}})+t^2b({\boldsymbol{x}},{\boldsymbol{d}})+t^3F({\boldsymbol{d}}).
\end{equation}

The highest nonzero coefficient of $t$ in~\eqref{eq:ray} determines whether
$f$ decreases to $-\infty$ along the ray. Once the cubic and quadratic
coefficients vanish, the remaining coefficient
$\ell({\boldsymbol{x}},{\boldsymbol{d}})$ is quadratic in the starting point
${\boldsymbol{x}}$ and linear in the direction ${\boldsymbol{d}}$.
This is the quadratic integer search used in the unboundedness algorithm.

\subsection{Geometric and algorithmic tools}

The following characterization reduces integer unboundedness to finding
a decreasing ray with an integer starting point.

\begin{theorem}[Integer-based decreasing rays, Del Pia \cite{DPnew}]\label{thm:integer-ray}
Let $P\subseteq\R^n$ be a rational polyhedron and let $f:\R^n\to\R$ be a polynomial of degree at most three with real coefficients. Then $f$ is unbounded below on $P\cap\Z^n$ if and only if there exist $\boldsymbol z\in P\cap\Z^n$ and $\boldsymbol 0\ne\boldsymbol d\in\rec(P)$ such that
\[
 \lim_{t\to+\infty} f(\boldsymbol z+t\boldsymbol d)=-\infty.
\]
The direction need not be rational. Moreover, given such a ray, there exists $\overline{\boldsymbol z}\in P\cap\Z^n$ such that, for every $\epsilon>0$, $f$ is unbounded below on the integer feasible points at distance less than $\epsilon$ from $\{\overline{\boldsymbol z}+t\boldsymbol d:t\ge0\}$. The direction is unchanged, but the starting point may change.
\end{theorem}
Proposition~4 of \cite{DPnew} supplies the integer-based decreasing ray in every dimension. Proposition~5 supplies the converse via arbitrarily thin neighborhoods of a possibly translated ray, making the certificate sound even when the original ray contains no further integer points. Both results allow arbitrary real objective coefficients; our quantitative bounds below require rational input.

We use two standard feasibility results, first for continuous variables and then for integer variables.
\begin{proposition}[Continuous polynomial feasibility in fixed dimension, Basu--Pollack--Roy \cite{BPR}]\label{thm:algebraic-sampling}
Let
\[
 S=\{\boldsymbol x\in\R^n:p_i(\boldsymbol x)\le0\ (1\le i\le s),\quad q_j(\boldsymbol x)=0\ (1\le j\le t)\},
\]
where the polynomials have rational coefficients and degree at most $d\ge2$; inequalities may also be strict. Put $N=s+t$, and let $\tau\ge1$ bound the coefficient bit lengths after positive denominator clearing in each polynomial. No convexity or boundedness assumption is needed.
\begin{enumerate}[label=(\alph*)]
\item \emph{Feasibility and sampling.} Emptiness of $S$ can be decided and, if $S\ne\varnothing$, a point in $S$ returned in a real univariate representation within
\[
 ((N+1)d)^{O(n+1)}(\tau+1)^{O(1)}\quad\text{bit operations}.
\]
\item \emph{Encoding bounds.} The representation has degree at most $d^{O(n+1)}$ and coefficient bit length at most $(\tau+1)d^{O(n+1)}$. The constants in (a)--(b) are absolute. For fixed $n,d$, the running time and encoding length are polynomial, and the algebraic degree is bounded.
\item \emph{Algebraic coefficients and computation.} The fixed-dimensional conclusions hold for coefficients in a common encoded real number field of fixed degree $D$. Exact arithmetic, sign tests, and approximation to a prescribed number of bits take polynomial time in the resulting representation length and requested precision.
\end{enumerate}
\end{proposition}

The rational bounds follow from \cite[Theorems~13.11--13.13 and Algorithm~13.2]{BPR}, with samples in $\R^n$ rather than an infinitesimal extension. For coefficients in an encoded field of degree $D$, introduce its primitive element as one additional real variable, constrained by its defining polynomial and isolating interval. Apply the displayed bounds with $n+1$ variables, at most $N+3$ polynomials, degree at most $d+D$, and the coefficient bit length of this expanded, denominator-cleared system. This keeps the input field and sampled coordinates in one common field.

For example, this proposition tests whether a recession cone contains a direction satisfying
\[
 \boldsymbol{d}\in K,\qquad \|\boldsymbol{d}\|^2=1,\qquad F(\boldsymbol{d})<0,
\]
and returns such a direction when one exists. No minimizer is needed: a feasible point with the required signs suffices. The algebraic representation records that point exactly, including any equality constraints.

We sometimes apply the proposition successively, using coordinates returned by one call as coefficients in the next. Here the number of successive calls, rather than the total number of independent calls, is what matters. If the $i$th call enlarges the preceding field by degree at most $D_i$, the tower law bounds the final degree by $D_0\prod_i D_i$. In fixed dimension and degree, each $D_i$ is bounded in terms of the preceding fixed degree. A fixed number of calls therefore gives a fixed final degree. Similarly, if one call changes encoding length $s$ to at most $P(s)$ for a fixed monotone polynomial $P$, a chain of $h$ calls has length at most $P^{\circ h}(s)$, still polynomial when $h$ is fixed. Exact primitive-element conversion is included in this bound. We keep independent branches in separate fields; no bound on the degree of their collective compositum is claimed.

The next result allows integer variables and auxiliary continuous variables. The auxiliary variables describe the feasible region; only the integer coordinates need a short encoding.
\begin{theorem}[Short integer points in convex polynomial feasible regions, Khachiyan--Porkolab \cite{KP}]\label{thm:convex-integer}
Let
\[
 C=\{\boldsymbol x\in\R^m:\exists\boldsymbol y\in\R^k,\quad
 p_i(\boldsymbol x,\boldsymbol y)\le0\ (1\le i\le s),\quad
 q_j(\boldsymbol x,\boldsymbol y)=0\ (1\le j\le t)\}
\]
be convex. The polynomials have rational coefficients and degree at most $d\ge2$; inequalities may also be strict. Put $N=s+t$, $\kappa=\max\{1,k\}$, and let $\tau\ge1$ bound coefficient bit lengths after positive denominator clearing. The set $C$ may be unbounded or lower-dimensional.
\begin{enumerate}[label=(\alph*)]
\item \emph{Short integer points.} If $C\cap\Z^m\ne\varnothing$, it contains a point with
\[
 \log_2(1+\|\boldsymbol x\|_\infty)
 \le(\tau+1)d^{O((m+1)^4\kappa)}.
\]
This bound is independent of $N$.
\item \emph{Feasibility and construction.} Emptiness of $C\cap\Z^m$ can be decided and, when nonempty, a point satisfying (a) found within
\[
 (\tau+1)^{O(1)}((N+1)d)^{O((m+1)^4\kappa)}
 \quad\text{bit operations}.
\]
The constants in (a)--(b) are absolute. Thus, for fixed $m+k,d$, the running time and integer-point encoding length are polynomial.
\item \emph{Algebraic coefficients.} For coefficients in one encoded real number field of degree $D$, the bounds apply to the expanded system described below, with $k+1$ real variables, degree at most $d+D$, at most $N+3$ polynomials, and its coefficient bit length. In particular, the conclusions remain polynomial for fixed dimension, polynomial degree, and field degree.
\end{enumerate}
\end{theorem}
These are the feasibility specializations of \cite[Theorems~1.1--1.2]{KP}, with an objective coordinate fixed to zero. Convexity is required only after projection onto the $\boldsymbol{x}$ coordinates: neither the individual constraint polynomials nor the joint feasible region in $(\boldsymbol{x},\boldsymbol{y})$ need be convex. With no auxiliary variables, this is simply a short-point result for a convex region defined by polynomial constraints.

For part~(c), introduce the primitive element as an additional existential real variable, with its defining polynomial and isolating interval, and clear denominators in the expanded system. The objective coordinate used to apply the cited theorem is still fixed to zero. Algebraic coefficients are thus handled within the same theorem, using quantified variables to specify them exactly. Khachiyan--Porkolab illustrate
this explicitly for algebraic polyhedra \cite[pp.~208--209]{KP}.
Our fixed-degree polynomial setting is another application of their
quantified-formula framework, not an extension of their result. The proof of Lemma~\ref{lem:quadratic} gives the encoding for the convex quadratic case.

\paragraph{Rational polyhedra and their integer lattices.}
We also use the standard polyhedral and lattice bounds in \cite[Chapters~4--5, 10, and~17]{Schrijver}: vertices and primitive recession rays have polynomial encoding length; a rational polyhedron containing an integer point contains one of polynomial encoding length; and the integer points of a rational affine subspace, when nonempty, admit an affine-lattice parameterization with polynomial-size integral data. Minkowski--Weyl and conic Caratheodory give the finite generating representations used below. Lemma~\ref{lem:hullalgorithm} collects the integer-hull preprocessing needed by the unboundedness algorithm.

\paragraph{Continuous rays versus integer thin rays.}
Bienstock, Del Pia, and Hildebrand \cite[Theorem~5.2]{BDH} prove that a cubic unbounded on a real polyhedron is unbounded along a real ray (apply their maximization statement to $-f$). The proof in \cite{BDH} explicitly follows Klatte's continuous cubic argument \cite{Klatte}. Its use of small real displacements cannot simply be repeated on integer points: subtracting a small multiple of a limiting recession direction generally leaves the lattice. This continuous result therefore does not by itself supply an integer base or integer points near the ray. Our proofs use the integer-based ray characterization Theorem~\ref{thm:integer-ray} for that additional step. The all-dimensional integer statement is established in \cite[Propositions~4 and~5]{DPnew}.

\subsection{Standard arithmetic estimates}
Exact arithmetic tells us whether an algebraic number is zero. To replace it by a rational approximation without changing its sign, we also need a lower bound on its magnitude when it is nonzero. The next fact supplies that bound in terms of the input length.

\begin{fact}[Algebraic separation; Cauchy bounds {\cite[Lemma~4.2]{BDH}}]\label{lem:separation}
Let $p\in\Z[t]$ be irreducible of degree $D$, let $\theta$ be a real root, and let $a=g(\theta)/q\ne0$, where $g\in\Z[t]$, $\deg g<D$, and $q\ge1$ is an integer. For fixed $D$, representations of encoding length $s$ give effective bounds
\[
 2^{-\operatorname{poly}(s)}\le |a|\le 2^{\operatorname{poly}(s)}.
\]
\end{fact}
The Cauchy bounds give this estimate; the conversion from the encoded field representation is recorded in Appendix~\ref{app:separation}.

For a quadratic form that is not positive semidefinite, we will round a real direction of negative curvature to a rational direction and then clear denominators. The following bound tells us how much rounding error the negative eigenvalue can tolerate.

\begin{fact}[Eigenvalue separation; consequence of Cauchy bounds {\cite[Theorem~10.2]{BPR}}]\label{fact:eigenvalue-separation}
Fix positive integers $d,D$. Let $B\in\R^{d\times d}$ be symmetric, with entries in an
encoded real number field of degree at most $D$, and let $s$ be the total
encoding length. One can compute positive dyadic bounds $\mu$ and $H\ge1$
in polynomial time, with $\log_2(1/\mu)$ and $\log_2 H$ polynomially bounded
in $s$, such that
\[
 |B_{ij}|\le H,\qquad
 \lambda\ne0\ \Longrightarrow\ |\lambda|\ge\mu
 \quad\text{for every eigenvalue $\lambda$ of $B$}.
\]
In particular, if $B$ is not positive semidefinite, it has a unit vector
${\boldsymbol{v}}$ with ${\boldsymbol{v}}^\top B{\boldsymbol{v}}\le-\mu$. No eigenvector needs to be computed to obtain
these bounds.
\end{fact}
Apply the same root bounds to a resultant containing all eigenvalues as roots. Appendix~\ref{app:eigenvalues} gives the construction and its encoding bounds.

The following proposition lets us replace an algebraic polynomial inequality by a rational one after bounding the integer variables. It combines algebraic separation with coefficient approximation; the positive shift is needed to preserve strict feasibility at zeros.

\begin{proposition}[Approximation on a bounded integer box]\label{prop:bounded-box-approximation}
Fix the dimension $m$, polynomial degree bound $d$, and coefficient-field degree bound $D$. Let $p\in K[x_1,\ldots,x_m]$ have degree at most $d$, where $K\subseteq\R$ is a common exactly encoded number field of degree at most $D$, and let $T\ge1$ be rational. In polynomial time in the total encoding length of $p$, $K$, and $T$, one can compute a positive dyadic number $\Delta$ and a rational polynomial $\widetilde p$ of degree at most $d$, both of polynomial encoding length, such that every $\boldsymbol{x}\in[-T,T]^m\cap\Z^m$ satisfies
\[
 p(\boldsymbol{x})=0\quad\text{or}\quad |p(\boldsymbol{x})|\ge\Delta,
 \qquad
 p(\boldsymbol{x})<0\quad\Longleftrightarrow\quad
 \widetilde p(\boldsymbol{x})+\Delta/2<0.
\]
More precisely, if $M\ge1$ bounds the number of monomials, it suffices to approximate each coefficient with error less than $\Delta/(4MT^d)$, keeping all other coefficients zero.
\end{proposition}
\begin{proof}
Fact~\ref{lem:separation} gives a uniform gap $\Delta$ because evaluation at an integer point in the box increases the coefficient encoding length by only a polynomial in $\log T$. The indicated coefficient errors give $|p(\boldsymbol{x})-\widetilde p(\boldsymbol{x})|<\Delta/4$ throughout the box. A negative integer-point value is at most $-\Delta$, whereas a nonnegative value becomes strictly positive after approximation and the shift by $\Delta/2$. The uniform gap construction and the polynomial-time approximation bounds are detailed in Appendix~\ref{app:sign-preservation}.
\end{proof}
For algebraic approximation algorithms see \cite[chapter ``Real Roots'']{BPR}. Related discrete sign-preservation results are due to Frank--Tardos \cite{FrankTardos} and, for rational polynomials on bounded integer boxes, Etscheid et al.\ \cite[Lemma~15 and Theorem~16]{EtscheidEtAl}. The proposition above uses algebraic separation to handle the algebraic coefficients and the positive shift to handle exact zeros.

Several arguments below obtain a radius or a positive margin by compactness. For the complexity claims, existence alone is insufficient: we need a bound on the number of bits required to specify it. The next fact provides this when the quantity has a description by a formula of bounded dimension and degree.

\begin{fact}[Definable constants; quantifier elimination {\cite[Chapter~14]{BPR}}]\label{oc:fact:definable}
Let $\gamma\in\R$ be the unique real number satisfying a first-order formula over the reals with a fixed number of variables, polynomials of fixed degree, and integer coefficients, and total formula encoding length at most $s$. Then $\gamma$ is algebraic of bounded degree, with a minimal polynomial whose coefficients have bit size $\operatorname{poly}(s)$; in particular $|\gamma|\le2^{\operatorname{poly}(s)}$, and $\gamma\ne0$ implies $|\gamma|\ge2^{-\operatorname{poly}(s)}$.
\end{fact}
This follows from quantifier elimination with bounds on degrees and coefficient magnitudes in fixed dimension \cite[Chapter~14]{BPR} and the Cauchy root bound (or Fact~\ref{lem:separation}).

The polynomial bounds depend on the fixed numbers of variables and degrees and on the total formula encoding length. In particular they bound any uniquely specified rational coordinate, since its primitive minimal polynomial is linear.

\paragraph{Effective scalar choices and containing radii.}
We also use two consequences of the same fixed-dimensional quantifier-elimination bounds. A nonempty set of admissible real scalars defined by such a formula has an algebraic sample of polynomial encoding length. If the set lies in $[0,\infty)$ and is closed under increasing its argument, the ceiling of that sample is an admissible integer of polynomial encoding length. The sample itself need not be rational. For a nonempty closed bounded semialgebraic set $E$ with a short fixed-dimensional description, the number
\[
 M_E=\max\{\|\boldsymbol{x}\|_2^2:\boldsymbol{x}\in E\}
\]
is uniquely specified by a first-order formula: some point attains $M_E$ and every point has squared norm at most $M_E$. Fact~\ref{oc:fact:definable} gives $M_E\le2^{\operatorname{poly}(s)}$, so a containing radius with polynomial binary length is effectively available. If $E$ is empty take radius zero. These bounds depend on the description of $E$, not on the size of an initially chosen feasible point.

\subsection{Standard integer-hull preprocessing}
Passing to the integer hull preserves the feasible integer points. The
following representation lets the unboundedness algorithm search over
finitely many short integer base points and directions in the recession cone.

\begin{lemma}[Integer-hull preprocessing {\cite{Schrijver,CHKM,Hartmann}}]\label{lem:hullalgorithm}
Fix $n$. Given a rational polyhedron $P\subseteq\R^n$, one can in
polynomial time either certify $P\cap\Z^n=\varnothing$, or compute a
rational inequality description and a representation
\[
 H=\conv(P\cap\Z^n)=\conv(B)+K,\qquad K=\rec(P),
\]
where $B\subseteq P\cap\Z^n$ is finite and nonempty. All output data
have polynomial total encoding length.
\end{lemma}
\begin{proof}
This combines standard integer-hull and polyhedral algorithms. The
Minkowski--Weyl representation and the flooring argument in
\cite[proof of Theorem~17.1]{Schrijver} give a bounded rational truncation
$P_0$ of polynomial encoding length with
$H=\conv(P_0\cap\Z^n)+K$; see also \cite[Lemma~2]{HOW} for the
mixed-integer version of this bounded reduction. Cook--Hartmann--Kannan--McDiarmid's
vertex-count bound \cite{CHKM} and Hartmann's enumeration algorithm
\cite{Hartmann} give the vertices $B$ of $\conv(P_0\cap\Z^n)$ in
polynomial time in fixed dimension, detecting integer infeasibility if
$B$ is empty. Standard fixed-dimensional conversion between generator
and inequality descriptions then gives the required description of $H$;
see \cite{Schrijver}, or use \cite[Theorem~5]{HOW} directly for the inequality description.
\end{proof}
Standard fixed-dimensional polyhedral algorithms also enumerate all
nonempty faces $G$ of $H$ and compute a short rational point
${\boldsymbol{p}}_G\in\relint(G)$ in polynomial total time, using face enumeration
and linear programming \cite{Schrijver}. We use this routine
postprocessing below. The defining inclusions give
$H\cap\Z^n=P\cap\Z^n$, and the representation gives $\rec(H)=K$.
Here $B$ comes from the bounded truncation's integer hull, not necessarily
from the vertices of $H$: $H$ may have lineality and no vertices.

% Part of repository-root main.tex. Stable labels are shared across these files.

% Part of repository-root main.tex. Stable labels preserved from the former preliminary subsection.
\section{Geometric and arithmetic lemmas}\label{sec:shared}

This section establishes two lemmas needed for the unboundedness algorithm and subsequent proofs. For fixed dimension and coefficient-field degree, Lemma~\ref{lem:quadratic} shows that a strict quadratic inequality with algebraic coefficients, if satisfied at an integer point of a rational polyhedron, is satisfied at one of polynomial encoding length. Lemma~\ref{lem:zero} describes the zeros of a nonnegative homogeneous polynomial of degree at most three on a polyhedral cone and constructs the resulting cones in polynomial time under the fixed-parameter assumptions stated there. Together, they let us search for integer starting points and describe candidate ray directions.

The proofs build on established results for integer quadratic programming and local minima of cubic polynomials. We give the arguments in the forms needed here, including the bounds on encoding length and the computations with algebraic coefficients.

\subsection{Short quadratic witnesses}

Fact~\ref{lem:separation} and the quadratic-witness lemma below separate the arithmetic issue from the geometry. A nonzero algebraic quantity cannot be too small relative to its representation; that separation bound lets us control a negative quadratic witness even when the quadratic is not convex.

For rational coefficients, short quadratic witnesses follow from \cite[Theorem~1]{DDM}: after clearing denominators, $q({\boldsymbol{x}})<0$ on integer points is equivalent to the resulting integral quadratic being at most $-1$. We need a fixed-dimensional extension of the pure-integer short-witness conclusion to coefficients in a bounded-degree real number field, because the selected ray directions can be irrational. The rational theorem in \cite{DDM} allows variable dimension and mixed-integer variables, whereas the lemma below fixes both dimension and field degree; it is not a generalization of that theorem in all these respects.

The proof adapts the dimension-reduction argument used in parameterized integer quadratic programming by Lokshtanov \cite[Section~2, Lemmas~2--3]{Lokshtanov}; see also Zemmer \cite[Chapter~5]{ZemmerThesis}. Integer displacements either continue along a recession direction or reach a blocking constraint and a lower-dimensional slice. Here the sign of the direction is chosen so that the quadratic decreases up to a boundary, while algebraic separation supplies short integer directions and quantitative bounds. The positive-semidefinite case is handled by convex semialgebraic integer feasibility. We use the boundary reduction to prove existence of a short witness, without enumerating all slice indices. The additional estimates control the encoding lengths when the quadratic coefficients are algebraic.

\begin{lemma}[Short witnesses for quadratic negativity]\label{lem:quadratic}
Fix $m,D$. Let $R\subseteq\R^m$ be a rational polyhedron and let
\[
 q(\boldsymbol{x})=\boldsymbol{x}^\top B \boldsymbol{x}+\boldsymbol{b}^\top \boldsymbol{x}+b_0,\qquad B=B^\top
\]
have coefficients in an encoded real number field of degree at most $D$. If $q({\boldsymbol{x}})<0$ at some ${\boldsymbol{x}}\in R\cap\Z^m$, it does so at a short such point. The bound is uniform in the input and effectively computable.
\end{lemma}
\begin{proof}
Induct on the number $d\le m$ of integer variables, the case $d=0$ being immediate. Clear denominators in the rational constraints and write $R=\{\boldsymbol{x}:A\boldsymbol{x}\le\boldsymbol{h}\}$ with integral data. Let $s$ be the current input length.

If $B\succeq0$, the set $R\cap\{q<0\}$ is convex. Theorem~\ref{thm:convex-integer}(a) and~(c), an application of Khachiyan--Porkolab \cite[Theorem~1.1]{KP}, supplies a short integer point. The algebraic coefficients cause no extension of that theorem: one may introduce a real variable $t$, impose its defining equation and isolating interval, and replace each coefficient by its coordinate polynomial in $t$. The projection is exactly $R\cap\{q<0\}$; the number of variables and degrees remain bounded.

Suppose $B$ is not positive semidefinite. Fact~\ref{fact:eigenvalue-separation} gives short dyadic bounds $H\ge1,\mu>0$ and a real unit vector $\boldsymbol{v}$ with $\boldsymbol{v}^\top B\boldsymbol{v}\le-\mu$. Choose the least integer $k\ge0$ with
\[
 d2^{-k}\le\epsilon:=\min\{1,\mu/(6dH)\},
\]
and round $\boldsymbol{v}$ to $\boldsymbol{w}\in2^{-k}\Z^d$. Then $\|\boldsymbol{w}-\boldsymbol{v}\|_2\le\epsilon$ and
\[
 |\boldsymbol{w}^\top B\boldsymbol{w}-\boldsymbol{v}^\top B\boldsymbol{v}|
 \le dH\epsilon(2+\epsilon)\le\mu/2.
\]
Here $k=O(1+\log d+\log(1/\epsilon))$ is polynomially bounded in $s$. Thus $\boldsymbol{u}=2^k\boldsymbol{w}$ is a nonzero short integer vector with $\boldsymbol{u}^\top B\boldsymbol{u}<0$. This is an existence argument; the eigenvector need not be computed or encoded.

Let $\boldsymbol{x}_*\in R\cap\Z^d$ satisfy $q(\boldsymbol{x}_*)<0$.
Replacing $\boldsymbol{u}$ by $-\boldsymbol{u}$ if necessary, assume that
$\nabla q(\boldsymbol{x}_*)^\top\boldsymbol{u}\le0$. Then, for every $t\ge0$,
\begin{equation}\label{eq:negative-translates}
 q(\boldsymbol{x}_*+t\boldsymbol{u})
 =q(\boldsymbol{x}_*)+t\nabla q(\boldsymbol{x}_*)^\top\boldsymbol{u}
   +t^2\boldsymbol{u}^\top B\boldsymbol{u}
 \le q(\boldsymbol{x}_*)<0.
\end{equation}
The choice of sign uses $\boldsymbol{x}_*$ only to prove existence of a short
witness; the algorithm need not know $\boldsymbol{x}_*$.

If $\boldsymbol{u}\in\rec(R)$, take a short feasible integer point
$\boldsymbol{x}_0$ \cite[Corollary~17.1b]{Schrijver}. Write
$q(\boldsymbol{x}_0+t\boldsymbol{u})=-at^2+\beta t+\gamma$, with $a>0$.
Separation gives short positive rationals $\eta,M$ with $a\ge\eta$ and
$M\ge\max\{1,|\beta|,|\gamma|\}$. An integer $t>\max\{1,2M/\eta\}$
of polynomial bit length gives a short negative point.

Otherwise, let $t_+$ be the largest nonnegative integer with
$\boldsymbol{x}_*+t_+\boldsymbol{u}\in R$, and set
$\boldsymbol{y}=\boldsymbol{x}_*+t_+\boldsymbol{u}$.
Such a largest integer exists because $\boldsymbol{u}\notin\rec(R)$.
Equation~\eqref{eq:negative-translates} gives $q(\boldsymbol{y})<0$.
Since $\boldsymbol{y}+\boldsymbol{u}\notin R$, some row $i$ satisfies
\[
 A_i\boldsymbol{y}\le h_i<A_i(\boldsymbol{y}+\boldsymbol{u}),
 \qquad h_i-A_i\boldsymbol{u}<k_i:=A_i\boldsymbol{y}\le h_i.
\]
In particular, $A_i\boldsymbol{u}>0$, and $k_i$ is an integer with
$|k_i|\le |h_i|+|A_i\boldsymbol{u}|$. Thus $k_i$ has polynomial encoding
length, independently of the size of $\boldsymbol{x}_*$.
This is the boundary-slice argument of \cite[Lemma~2]{Lokshtanov}.

The nonempty lattice slice $A_i\boldsymbol{x}=k_i$ has a parameterization
$\boldsymbol{x}=\boldsymbol{z}_0+U\boldsymbol{z}$, $\boldsymbol{z}\in\Z^{d-1}$, with short integral data, by Hermite normal form; see \cite[Section~3.5, Lemma~3.8]{HildebrandKoppe}. Explicitly, put $g=\gcd(A_i)>0$ (so $g\mid k_i$ because the slice contains an integer point), complete $A_i^\top/g$ to a unimodular matrix $W$, and set $V=W^{-\top}$, $\boldsymbol{z}_0=(k_i/g)V_1$, $U=[V_2,\ldots,V_d]$. Substitution gives
\[
 A U\boldsymbol{z}\le\boldsymbol{h}-A\boldsymbol{z}_0,\quad
 B'=U^\top BU,\quad
 \boldsymbol{b}'=U^\top(2B\boldsymbol{z}_0+\boldsymbol{b}),\quad
 b'_0=q(\boldsymbol{z}_0).
\]
The transformed coefficients remain in the same number field, with polynomial growth of bit length; the field degree does not grow. Induction gives a short integer vector $\boldsymbol{z}$ for the transformed problem. Substituting it into $\boldsymbol{x}=\boldsymbol{z}_0+U\boldsymbol{z}$ gives the required short point with $q(\boldsymbol{x})<0$.

For the encoding bound, it is useful to track the largest coefficient
bit length rather than the total description length. Let $\tau\ge1$
bound the bit lengths of the rational constraint entries, the rational
coordinates of the quadratic coefficients in the fixed power basis,
and the field's defining polynomial and isolating interval.
Appendix~\ref{app:linear-witness-bound} shows that one boundary reduction
replaces $\tau$ by at most $K_{m,D}(\tau+1)$, without changing the field.
The terminal cases have witness bit length at most $J_{m,D}(\tau+1)$.
Lifting through at most $m$ slices therefore gives
\[
 \log_2(1+\|\boldsymbol{x}\|_\infty)
 \le C_{m,D}(\tau+1),\qquad
 C_{m,D}\le(m+D+2)^{c(m+1)^4}
\]
for an effectively choosable absolute constant $c$.
In particular, a linear function $B_m(s)=C_{m,D}(s+1)$, after enlarging
$C_{m,D}$ to account for all coordinates, supplies the uniform witness
bound used below. The number of constraints and the number of possible
slice indices do not enter $C_{m,D}$.
\end{proof}

\subsection{Zeros of nonnegative homogeneous polynomials}

To describe the zeros in the relative interior of a face, we restrict the polynomial to the span of the face and compute the nullspace of its Hessian at one zero point. The geometric argument applies the results of Ahmadi and Zhang on local minima of cubic polynomials separately to each face \cite[Theorem~3.1 and Lemmas~4.2, 4.4]{AhmadiZhang}: directions in the nullspace of the Hessian at a local minimum give lines of critical points, and the difference between two local minima with the same value lies in that nullspace. Homogeneity makes the resulting affine space pass through the origin. We retain a self-contained proof and give the face enumeration, algebraic construction, and encoding bounds needed here. The conclusion concerns linear sections of faces of $C$; these sections can have arbitrary codimension, and no claim is made that the entire algebraic hypersurface $\{h=0\}$ is a union of hyperplanes. Figure~\ref{fig:zero-cone} gives an example in which the interior of $C$ and a boundary face contribute different cones, and it is used to illustrate the steps of the proof.

\begin{lemma}[Zero-cone decomposition]\label{lem:zero}
Fix the dimension $m$ and the coefficient-field degree. Let $C\subseteq\R^m$ be a polyhedral cone and let $h$ be a homogeneous polynomial, both over the given real number field, with
\[
 \deg h\in\{1,2,3\},\qquad h\ge0\text{ on }C.
\]
The case $h\equiv0$ is also allowed. Then
\[
 C\cap\{h=0\}=\bigcup_{i=1}^{N}C_i,
\]
where the $C_i$ are algebraic polyhedral cones satisfying:
\begin{enumerate}[label=(\roman*)]
\item Each $C_i$ has polynomial description length and bounded coefficient-field degree.
\item Inequality descriptions and finite generating sets for all $C_i$ can be computed in polynomial time.
\end{enumerate}
The construction samples at most one relative-interior zero per face of $C$. For each such zero, it restricts $h$ to the span of the face and computes the nullspace of the Hessian of this restricted polynomial at that zero.
\end{lemma}
\begin{proof}
We first identify the zeros on one face and then take the union over all faces. We next give the construction in (ii) and verify the encoding bounds in (i).

\medskip\noindent\textbf{Step 1: Restrict to one face.}
Let $G$ be a face of $C$ whose relative interior contains a zero ${\boldsymbol u}$ of
$h$. We first describe the zeros of $h$ in $\relint(G)$. To do so, we write $h$
in coordinates of the linear subspace $\spanof(G)$. Let $k$ be the dimension of
$\spanof(G)$, and let $V\in\R^{m\times k}$ be a matrix whose columns form a
basis of $\spanof(G)$. Then every point ${\boldsymbol x}\in\spanof(G)$ can be written as
${\boldsymbol x}=V{\boldsymbol y}$ for exactly one ${\boldsymbol y}\in\R^k$, and we define the polynomial
\[
  g({\boldsymbol y}) = h(V{\boldsymbol y}), \qquad {\boldsymbol y}\in\R^k.
\]
The polynomial $g$ is homogeneous of the same degree as $h$, unless it vanishes identically; in that case the kernel is the whole coordinate space and the claim below is immediate. Let $\bar {\boldsymbol u}\in\R^k$
be the point with ${\boldsymbol u}=V\bar {\boldsymbol u}$, and let
\[
 W=\nabla^2 g(\bar{\boldsymbol u})
   =V^\top\nabla^2h(\boldsymbol u)V
\]
be the Hessian of $g$ at $\bar{\boldsymbol u}$, a symmetric $k\times k$ matrix. The kernel of $W$ is a
linear subspace of the coordinate space $\R^k$. Its image under $V$ is the
linear subspace
\[
  L_G = \{V{\boldsymbol y} : {\boldsymbol y}\in\R^k,\ W{\boldsymbol y}=\boldsymbol0\} \subseteq \spanof(G)
\]
of $\R^m$. We claim that
\begin{equation}\label{eq:facezeros}
  \{{\boldsymbol x}\in\relint(G) : h({\boldsymbol x})=0\} = \relint(G)\cap L_G
  \qquad\text{and}\qquad
  h({\boldsymbol x})=0 \quad \text{for all } {\boldsymbol x}\in L_G.
\end{equation}

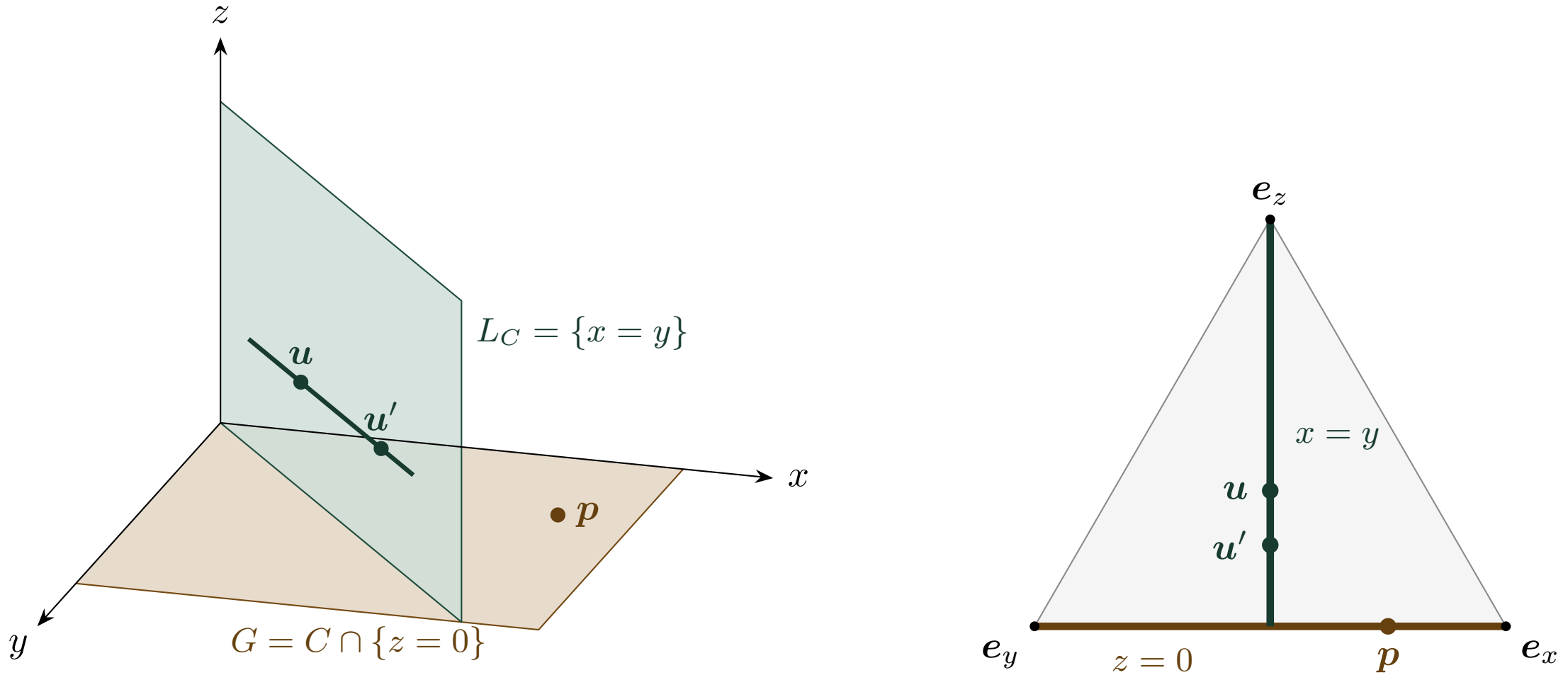
\begin{figure}[t]
\centering
\begin{tikzpicture}[font=\small,>=Stealth,line join=round]
% (a) truncated orthant
\begin{scope}[x={(1.2cm,-.12cm)},y={(-.45cm,-.5cm)},z={(0cm,1cm)}]
\fill[proofamber!22] (0,0,0)--(3.6,0,0)--(3.6,3,0)--(0,3,0)--cycle;
\draw[proofamber!80!black] (3.6,0,0)--(3.6,3,0)--(0,3,0);
\fill[proofgreen!22,fill opacity=.85] (0,0,0)--(3,3,0)--(3,3,3)--(0,0,3)--cycle;
\draw[proofgreen!70!black] (0,0,0)--(3,3,0)--(3,3,3)--(0,0,3);
\draw[->] (0,0,0)--(4.3,0,0) node[right] {$x$};
\draw[->] (0,0,0)--(0,3.8,0) node[below left=-2pt] {$y$};
\draw[->] (0,0,0)--(0,0,3.6) node[above] {$z$};
\draw[proofgreen!55!black,very thick] (.35,.35,1)--(2.4,2.4,1);
\fill[proofgreen!55!black] (1,1,1) circle (2pt) node[above=1pt] {$\boldsymbol u$};
\fill[proofgreen!55!black] (2,2,1) circle (2pt) node[above=1pt] {$\boldsymbol u'$};
\fill[proofamber!70!black] (3,1,0) circle (2pt) node[right=1pt] {$\boldsymbol p$};
\node[text=proofgreen!55!black,font=\footnotesize,anchor=west] at (3,3,2.7) {$L_C=\{x=y\}$};
\node[text=proofamber!70!black,font=\footnotesize,anchor=north] at (2.2,3,0) {$G=C\cap\{z=0\}$};
\end{scope}
\node[font=\footnotesize] at (1.3,-2.75) {(a) part of the orthant $C=\R^3_+$};
% (b) section by x+y+z=1
\begin{scope}[shift={(7.6,-1.9)}]
\coordinate (ey) at (0,0);
\coordinate (ex) at (4.4,0);
\coordinate (ez) at (2.2,3.8);
\fill[black!4] (ey)--(ex)--(ez)--cycle;
\draw[black!45] (ey)--(ez)--(ex);
\draw[proofamber!70!black,line width=2pt] (ey)--(ex);
\draw[proofgreen!55!black,line width=2pt] (ez)--(2.2,0);
\fill (ey) circle (1.3pt) node[below left] {$\boldsymbol e_y$};
\fill (ex) circle (1.3pt) node[below right] {$\boldsymbol e_x$};
\fill (ez) circle (1.3pt) node[above] {$\boldsymbol e_z$};
\fill[proofgreen!55!black] (2.2,1.267) circle (2.2pt) node[left=2pt] {$\boldsymbol u$};
\fill[proofgreen!55!black] (2.2,.76) circle (2.2pt) node[left=2pt] {$\boldsymbol u'$};
\fill[proofamber!70!black] (3.3,0) circle (2.2pt) node[below=2pt] {$\boldsymbol p$};
\node[text=proofgreen!55!black,font=\footnotesize,anchor=west] at (2.3,1.75) {$x=y$};
\node[text=proofamber!70!black,font=\footnotesize,anchor=north] at (1.1,-.08) {$z=0$};
\end{scope}
\node[font=\footnotesize] at (9.8,-2.75) {(b) section by the plane $x+y+z=1$};
\end{tikzpicture}
\caption{The example $C=\R^3_+$, $h(x,y,z)=z(x-y)^2$ for Lemma~\ref{lem:zero}.
In the section~(b), the faces of $C$ appear as the vertices, the edges, and the interior of a triangle; $\boldsymbol u$, $\boldsymbol u'$, $\boldsymbol p$ mark the rays through these points.
\emph{Interior (green).} At the zero $\boldsymbol u=(1,1,1)$, the Hessian
$\nabla^2h(\boldsymbol u)=2\left(\begin{smallmatrix}1&-1&0\\-1&1&0\\0&0&0\end{smallmatrix}\right)$
is positive semidefinite with nullspace $L_C=\{x=y\}$, and $h$ vanishes on the line through $\boldsymbol u$ and any other interior zero, such as $\boldsymbol u'=(2,2,1)$.
\emph{Boundary face $G=C\cap\{z=0\}$ (amber).} The restriction of $h$ to $\spanof(G)$ is identically zero, so $L_G=\spanof(G)$. At $\boldsymbol p=(3,1,0)\in\relint(G)$, however, $\nabla h(\boldsymbol p)=(0,0,4)$ and $\nabla^2h(\boldsymbol p)$ is indefinite: $\boldsymbol p$ is a local minimum only of the restriction.
The zero set is $(C\cap\{x=y\})\cup(C\cap\{z=0\})$, as in~\eqref{eq:decomposition}.}
\label{fig:zero-cone}
\end{figure}

\medskip\noindent\textbf{Step 2: Identify the zeros with the Hessian kernel.}
We prove~\eqref{eq:facezeros} in four short claims.

\medskip\noindent\emph{(a) The Hessian is positive semidefinite.}
Put
\[
 O=\{\boldsymbol y\in\R^k:V\boldsymbol y\in\relint(G)\}.
\]
Since $G$ is a cone, its affine hull is $\spanof(G)$. Thus $O$ is open in $\R^k$; it is also convex. On this set, $g\ge0$ and $g(\bar{\boldsymbol u})=0$. Hence $\bar{\boldsymbol u}$ is a local minimum, so
\[
 \nabla g(\bar{\boldsymbol u})=\boldsymbol0,\qquad W\succeq0.
\]
These conditions concern the restriction $g$, not $h$ itself: at the boundary zero $\boldsymbol p$ in Figure~\ref{fig:zero-cone}, the gradient of $h$ is nonzero and its Hessian is indefinite.
We will use the elementary consequence that
\[
 \boldsymbol v^\top W\boldsymbol v=0\quad\Longrightarrow\quad W\boldsymbol v=\boldsymbol0.
\]

\medskip\noindent\emph{(b) The sampled zero belongs to the nullspace.}
If $g\equiv0$, this is immediate. Otherwise, let $d$ be its degree. Homogeneity gives
\[
 g((1+t)\bar{\boldsymbol u})=(1+t)^d g(\bar{\boldsymbol u})=0.
\]
Differentiating twice at $t=0$ yields $\bar{\boldsymbol u}^\top W\bar{\boldsymbol u}=0$. By (a),
\[
 W\bar{\boldsymbol u}=\boldsymbol0.
\]
In particular, $\boldsymbol u=V\bar{\boldsymbol u}\in L_G$.

\medskip\noindent\emph{(c) Every point of $L_G$ is a zero of $h$.}
Take $\boldsymbol w\in\ker W$ and restrict $g$ to the line through $\bar{\boldsymbol u}$ in direction $\boldsymbol w$:
\[
 \chi(t)=g(\bar{\boldsymbol u}+t\boldsymbol w).
\]
The constant, linear, and quadratic coefficients vanish, because
\[
 \chi(0)=0,\qquad
 \chi'(0)=\nabla g(\bar{\boldsymbol u})^\top\boldsymbol w=0,\qquad
 \chi''(0)=\boldsymbol w^\top W\boldsymbol w=0.
\]
As $\deg\chi\le3$, only a cubic term can remain: $\chi(t)=at^3$.
For sufficiently small positive and negative $t$, the point $\bar{\boldsymbol u}+t\boldsymbol w$ lies in $O$, where $g\ge0$. A nonzero cubic term changes sign at zero, so $a=0$. Thus $g$ vanishes along the entire line.

Now take any $\boldsymbol y\in\ker W$. By (b), $\boldsymbol w=\boldsymbol y-\bar{\boldsymbol u}$ also lies in $\ker W$. Applying the preceding argument at $t=1$ gives
\[
 h(V\boldsymbol y)=g(\boldsymbol y)
 =g(\bar{\boldsymbol u}+\boldsymbol w)=0.
\]
This proves that $h$ vanishes on $L_G=V\ker W$.

\medskip\noindent\emph{(d) Every zero in $\relint(G)$ belongs to $L_G$.}
Let $\boldsymbol x=V\boldsymbol y\in\relint(G)$ satisfy $h(\boldsymbol x)=0$. On the line joining the two zeros, put
\[
 \psi(t)=g\bigl(\bar{\boldsymbol u}+t(\boldsymbol y-\bar{\boldsymbol u})\bigr).
\]
The set $O$ is open and convex and contains both endpoints. Therefore $\psi\ge0$ on an open interval containing $[0,1]$. Since $\psi(0)=\psi(1)=0$, both endpoints are local minima, and
\[
 \psi(0)=\psi'(0)=0,\qquad \psi(1)=\psi'(1)=0.
\]
A nonzero polynomial with these two double roots would have degree at least four. But $\deg\psi\le3$, so $\psi\equiv0$. In Figure~\ref{fig:zero-cone}, this is the line through the interior zeros $\boldsymbol u$ and $\boldsymbol u'$.

In particular,
\[
 0=\psi''(0)
   =(\boldsymbol y-\bar{\boldsymbol u})^\top W(\boldsymbol y-\bar{\boldsymbol u}).
\]
Part (a) gives $W(\boldsymbol y-\bar{\boldsymbol u})=\boldsymbol0$, and part (b) gives $W\bar{\boldsymbol u}=\boldsymbol0$. Hence $W\boldsymbol y=\boldsymbol0$, so $\boldsymbol x=V\boldsymbol y\in L_G$.

The last two claims prove~\eqref{eq:facezeros}.

\medskip\noindent\textbf{Step 3: Assemble the cones.}
Every point of $C$ lies in
the relative interior of exactly one face of
$C$~\cite[Theorem~18.2]{Rockafellar}, so~\eqref{eq:facezeros} implies that
\begin{equation}\label{eq:decomposition}
  \{{\boldsymbol x}\in C : h({\boldsymbol x})=0\}
  = \bigcup_{\substack{G\text{ a face of }C:\\\relint(G)\cap\{h=0\}\ne\varnothing}}
    (G\cap L_G).
\end{equation}
Each set $G\cap L_G$ is the intersection of a polyhedral cone with a linear
subspace and is therefore a polyhedral cone. In Figure~\ref{fig:zero-cone}, the face $G=C$ contributes $C\cap\{x=y\}$ and the face $C\cap\{z=0\}$ contributes itself; the remaining faces with a relative-interior zero are the three coordinate rays, which lie in these two cones.

\medskip\noindent\textbf{Step 4: Compute the descriptions and generators (ii).}
To compute this decomposition, write $C=\{{\boldsymbol x}\in\R^m : A\boldsymbol{x}\le \boldsymbol0\}$. Each face
$G$ is obtained by turning at most $m$ rows of $A\boldsymbol{x}\le \boldsymbol0$ into equalities, so
there are polynomially many faces. For each face $G$, we determine the rows of
$A$ that vanish on all of $G$, using Proposition~\ref{thm:algebraic-sampling}(a) and~(c) to test for
each row whether it is negative at some point of $G$. The subspace $\spanof(G)$
is the set of solutions of the corresponding equations, which gives the matrix
$V$, and $\relint(G)$ is the set of points of $G$ at which all other rows are
negative. Proposition~\ref{thm:algebraic-sampling}(a) and~(c) then decides whether $\relint(G)$
contains a zero of $h$ and, if so, returns such a point ${\boldsymbol u}$. The point $\bar {\boldsymbol u}$,
the matrix $W$, a basis of the kernel of $W$, and a system of linear equations
defining $L_G$ are obtained by linear algebra over the field that contains the
coordinates of ${\boldsymbol u}$. Adding these equations to the description of $G$ yields an
inequality description of $G\cap L_G$.

Finally, a polyhedral cone $E\subseteq\R^m$ defined by $r$ linear inequalities
is generated by the vertices of the polytope
$E\cap[-1,1]^m$~\cite[Corollary~7.1b]{Schrijver}. Each vertex is the unique
solution of $m$ linearly independent equations chosen from the $r+2m$
inequalities that define this polytope~\cite[Section~8.5]{Schrijver}. Solving
the at most $\binom{r+2m}{m}$ such systems and keeping the solutions that lie
in the polytope gives a finite generating set for $E$ in polynomial time.
The same vertex construction applies when $E$ has lineality or is
lower-dimensional; zero generators may be discarded.

\medskip\noindent\textbf{Step 5: Bound the encoding length and field degree (i).}
Proposition~\ref{thm:algebraic-sampling}(b)--(c) bounds each sampled point's encoding length and field degree. Thus each point has polynomial encoding length and bounded field degree. All subsequent linear algebra for that face is performed over the input field enlarged by the coordinates of this point. Since the dimension and field degree are fixed, the resulting equations and generators have polynomial encoding length. Fields from distinct faces are kept separate, so their degrees do not accumulate. There are polynomially many faces and candidate vertex systems, giving the polynomial total running time asserted in (ii).
\end{proof}

\section{Unboundedness}\label{sec:unboundedness-main}
We prove Theorem~\ref{thm:decision}, which decides whether a cubic objective is unbounded below on the integer points of a rational polyhedron. The algorithm searches for a decreasing ray by solving bounded rational IQPs in at most $n$ variables. Its correctness holds in every dimension, and its running time is polynomial in the input length for each fixed $n$; the proof gives the dependence on $n$ explicitly.

We first establish the quadratic search used by the algorithm, then prove Theorem~\ref{thm:decision}. A reverse reduction from quadratic threshold feasibility explains the connection to IQP and the limitations on the dependence on dimension. Finally, Theorem~\ref{thm:main} shows that an unbounded instance has a short feasible integer point below any prescribed rational value. This is a further conclusion: a decreasing algebraic ray need not itself contain integer points beyond its base. The size bound lets us construct such a point by bounded cubic optimization (Corollary~\ref{cor:constructthreshold}). The unboundedness algorithm does not depend on this last result.

% Part of repository-root main.tex. Stable labels are shared across these files.
\subsection{Quadratic searches using the preliminary tools}

The next lemma uses \emph{coefficient perturbation preserving integer
feasibility on a bounded box}. Its closest discrete precedents are the
sign-preserving coefficient reduction of Frank--Tardos \cite{FrankTardos}
and the polynomial version of Etscheid et al.\
\cite[Lemma~15 and Theorem~16]{EtscheidEtAl}. The latter preserves comparisons
between polynomial values on a bounded integer box and applies this to
polynomial feasibility thresholds. These results concern rational input
coefficients; they do not directly replace our argument for algebraic data.
Granot--Skorin-Kapov \cite{GranotSkorinKapov} give the related IQP application.

For an approximation-based precedent, \cite[Lemma~4.8]{DHWZ} approximates
an algebraic shear and removes a small cubic term while preserving
half-integer sublevel tests through integer-valuedness. The Lipschitz
estimate in \cite[Lemma~3.1]{BDH} gives related perturbation background.
Proposition~\ref{prop:bounded-box-approximation} supplies the perturbation
step using a uniform algebraic value gap and a positive shift for exact
zeros. The next lemma combines it with a bound on the integer variables
and bounded rational IQP; no stability of the topology of the real
semialgebraic feasible set is needed.

\begin{lemma}[Exact quadratic negativity search]\label{lem:quadsearch}
Fix $n$. Let $R\subseteq\R^n$ be a rational polyhedron and let
\[
  q({\boldsymbol{x}})={\boldsymbol{x}}^\top B{\boldsymbol{x}}+\boldsymbol{b}^\top {\boldsymbol{x}}+b_0,\qquad B=B^\top,
\]
where the coefficients of $q$ lie in a common exactly encoded real number field of fixed degree. There is a polynomial-time
algorithm, using one call to bounded rational integer quadratic programming
in $n$ variables, that determines whether
\[
  \exists {\boldsymbol{x}}\in R\cap\Z^n:\quad q({\boldsymbol{x}})<0,
\]
and returns such an integer point whenever one exists.
\end{lemma}
\begin{proof}
Let $s$ denote the input length. By Lemma~\ref{lem:quadratic}, there is an effectively
computable bound $T=2^{\lceil B_n(s)\rceil+1}$, with $T\geq1$, such that a
negative feasible integer point exists if and only if one exists in
\[
  R_T=R\cap[-T,T]^n.
\]
In particular, $T$ has polynomial binary encoding length.

Apply Proposition~\ref{prop:bounded-box-approximation} to $q$ on
$[-T,T]^n$. It computes a positive dyadic $\Delta$ and a rational quadratic
$\widetilde q$, both of polynomial encoding length, such that, with
\[
 \widehat q(\boldsymbol{x})=\widetilde q(\boldsymbol{x})+\Delta/2,
\]
every integer point in the box satisfies
\begin{equation}\label{eq:sign}
 \boxed{q(\boldsymbol{x})<0\quad\Longleftrightarrow\quad
 \widehat q(\boldsymbol{x})<0.}
\end{equation}
The positive shift handles exact zeros, so the equivalence also holds
when $q(\boldsymbol{x})=0$.

It therefore suffices to solve the bounded rational IQP
\[
  \min\{\widehat q({\boldsymbol{x}}):{\boldsymbol{x}}\in R_T\cap\Z^n\}.
\]
All its data have polynomial encoding length. If the problem is feasible
and its optimum is negative, return a minimizing integer point; by
\eqref{eq:sign}, it satisfies $q({\boldsymbol{x}})<0$. Otherwise, no negative integer
point exists in $R_T$, and hence none exists in $R$ by Lemma~\ref{lem:quadratic}.
The bounded rational IQP algorithm of \cite[Theorem~1.1]{AHHidden}
completes the proof. This finds a point with $q<0$; it does not assert
that the returned point minimizes the original algebraic quadratic.
\end{proof}

\subsection{Proof of Theorem~\ref{thm:decision}: at most $n$ integer variables}\label{sec:algorithm}

\begin{proposition}[Direct reduction to bounded IQP]\label{prop:directn}
For fixed $n$, cubic integer unboundedness can be decided, and a short algebraic descent ray returned when appropriate, using bounded rational IQP in at most $n$ variables and the preceding results.
\end{proposition}
\begin{proof}
Recall the ray coefficients in~\eqref{eq:ray}. For fixed ${\boldsymbol d}$, $b(\cdot,{\boldsymbol d})$ is affine and $\ell(\cdot,{\boldsymbol d})$ is quadratic; for fixed ${\boldsymbol z}$, $\ell({\boldsymbol z},\cdot)$ is linear.

By Theorem~\ref{thm:integer-ray}, $f$ is unbounded below on $P\cap\Z^n$ if and only
if there exist ${\boldsymbol z}\in P\cap\Z^n$ and a nonzero direction ${\boldsymbol d}\in K=\rec(P)$ such
that $\lim_{t\to+\infty} f({\boldsymbol z}+t{\boldsymbol d}) = -\infty$. By~\eqref{eq:ray}, a univariate
cubic polynomial in $t$ tends to $-\infty$ as $t\to+\infty$ if and only if its
leading nonzero coefficient is negative, which occurs in one of three cases:
\begin{enumerate}
\item[(1)] $F({\boldsymbol d}) < 0$;
\item[(2)] $F({\boldsymbol d}) = 0$ and $b({\boldsymbol z},{\boldsymbol d}) < 0$; or
\item[(3)] $F({\boldsymbol d}) = 0$, $b({\boldsymbol z},{\boldsymbol d}) = 0$, and $\ell({\boldsymbol z},{\boldsymbol d}) < 0$.
\end{enumerate}

We first apply Lemma~\ref{lem:hullalgorithm} to $P$. If $P\cap\Z^n$ is empty, we
terminate and report infeasibility. Otherwise, Lemma~\ref{lem:hullalgorithm}
returns the integer hull $H=\conv(P\cap\Z^n)$, a finite set $B\subseteq P\cap\Z^n$
such that $H=\conv(B)+K$, and the list of all nonempty faces $G$ of $H$ along
with a rational point ${\boldsymbol p}_G\in\relint(G)$ for each face.

\medskip
\noindent\textbf{Step 1: Testing for a negative cubic term.}
Using Proposition~\ref{thm:algebraic-sampling}(a), we test whether there exists a direction
${\boldsymbol d}\in\R^n$ satisfying
\[
  {\boldsymbol d}\in K,\qquad \|{\boldsymbol d}\|_2^2 = 1,\qquad F({\boldsymbol d}) < 0.
\]
If such a vector ${\boldsymbol d}$ exists, then for any integer point ${\boldsymbol z}\in B$, the ray ${\boldsymbol z}+t{\boldsymbol d}$
satisfies Case~(1), so we return $({\boldsymbol z},{\boldsymbol d})$. Otherwise, by homogeneity of $F$, we
have $F({\boldsymbol d})\ge 0$ for all ${\boldsymbol d}\in K$.

\medskip
\noindent\textbf{Step 2: Testing for a negative quadratic term.}
For each integer point ${\boldsymbol u}\in B$, we use Proposition~\ref{thm:algebraic-sampling}(a) to test
whether there exists ${\boldsymbol d}\in\R^n$ satisfying
\[
  {\boldsymbol d}\in K,\qquad \|{\boldsymbol d}\|_2^2 = 1,\qquad F({\boldsymbol d}) = 0,\qquad b({\boldsymbol u},{\boldsymbol d}) < 0.
\]
If this system is feasible for some ${\boldsymbol u}\in B$, its solution ${\boldsymbol d}$ together with
${\boldsymbol z}={\boldsymbol u}$ satisfies Case~(2), so we return $({\boldsymbol u},{\boldsymbol d})$.

Suppose that all tests in Steps~1 and~2 fail. We claim that
\begin{equation}\label{eq:nonnegativeb}
  b({\boldsymbol x},{\boldsymbol d}) \ge 0 \qquad \text{for all } {\boldsymbol x}\in H \text{ and all } {\boldsymbol d}\in K \text{ with } F({\boldsymbol d})=0.
\end{equation}
To see this, take any ${\boldsymbol d}\in K$ with $F({\boldsymbol d})=0$ and any ${\boldsymbol r}\in K$. Since $K$ is a
convex cone, ${\boldsymbol d}+s{\boldsymbol r}\in K$ for all $s\ge 0$. Because $F\ge 0$ on $K$ and $F({\boldsymbol d})=0$,
the function $s\mapsto F({\boldsymbol d}+s{\boldsymbol r})$ is nonnegative for $s\ge 0$ and vanishes at
$s=0$, so its right-hand derivative at $s=0$ is nonnegative:
\begin{equation}\label{eq:conenormal}
  \nabla F({\boldsymbol d})^\top {\boldsymbol r} \ge 0.
\end{equation}
Now let ${\boldsymbol x}\in H=\conv(B)+K$, and write ${\boldsymbol x}=\sum_{{\boldsymbol u}\in B}\lambda_{\boldsymbol u} {\boldsymbol u} + {\boldsymbol r}$ with
$\lambda_{\boldsymbol u}\ge 0$, $\sum_{{\boldsymbol u}\in B}\lambda_{\boldsymbol u} = 1$, and ${\boldsymbol r}\in K$. Because Step~2
failed, $b({\boldsymbol u},{\boldsymbol d})\ge 0$ for all ${\boldsymbol u}\in B$. Since ${\boldsymbol x}\mapsto b({\boldsymbol x},{\boldsymbol d})$ is affine with
linear part $\nabla F({\boldsymbol d})^\top {\boldsymbol x}$, we obtain
\[
  b({\boldsymbol x},{\boldsymbol d}) = \sum_{{\boldsymbol u}\in B}\lambda_{\boldsymbol u} b({\boldsymbol u},{\boldsymbol d}) + \nabla F({\boldsymbol d})^\top {\boldsymbol r} \ge 0,
\]
which establishes~\eqref{eq:nonnegativeb}.

\medskip
\noindent\textbf{Step 3: Testing for a negative linear term.}
When Steps~1 and~2 fail, a decreasing ray $({\boldsymbol z},{\boldsymbol d})$ can only come from Case~(3),
meaning $F({\boldsymbol d})=0$, $b({\boldsymbol z},{\boldsymbol d})=0$, and $\ell({\boldsymbol z},{\boldsymbol d})<0$.

Because $F\ge 0$ on $K$, Lemma~\ref{lem:zero} computes a decomposition of
$\{{\boldsymbol d}\in K : F({\boldsymbol d})=0\}$ into finitely many polyhedral cones. For each nonempty
face $G$ of $H$ and each cone $\Gamma$ in this decomposition, the homogeneous
quadratic polynomial ${\boldsymbol d}\mapsto b({\boldsymbol p}_G,{\boldsymbol d})$ is nonnegative on $\Gamma$
by~\eqref{eq:nonnegativeb}. Applying Lemma~\ref{lem:zero} a second time
decomposes $\{{\boldsymbol d}\in \Gamma : b({\boldsymbol p}_G,{\boldsymbol d})=0\}$ into finitely many polyhedral cones and
computes a finite generating set for each cone. Collecting all nonzero
generators of all cones obtained in this way, over all cones $\Gamma$ of the
first decomposition, for the face $G$ yields
a finite list of directions $E_G \subseteq K\setminus\{\boldsymbol0\}$ such that every
${\boldsymbol e}\in E_G$ satisfies
\[
  F({\boldsymbol e}) = 0 \qquad\text{and}\qquad b({\boldsymbol p}_G,{\boldsymbol e}) = 0.
\]

Now observe that if an affine function $\rho\colon\R^n\to\R$ is nonnegative
on a polyhedron $H$ and vanishes at a point in the relative interior of a face
$G$ of $H$, then $\rho$ vanishes on all of $G$~\cite[Section~18]{Rockafellar}
(indeed, for any ${\boldsymbol x}\in G$, choosing $s>0$ small enough that
$\boldsymbol y = {\boldsymbol p}_G + s({\boldsymbol p}_G - {\boldsymbol x})\in G$ gives $0 \le \rho(\boldsymbol y) = -s\rho({\boldsymbol x}) \le 0$). For
each ${\boldsymbol e}\in E_G$, the affine function ${\boldsymbol x}\mapsto b({\boldsymbol x},{\boldsymbol e})$ is nonnegative on $H$
by~\eqref{eq:nonnegativeb} and vanishes at ${\boldsymbol p}_G\in\relint(G)$, so $b({\boldsymbol x},{\boldsymbol e})=0$ for
all ${\boldsymbol x}\in G$.

Consequently, for each face $G$ of $H$ and each generator ${\boldsymbol e}\in E_G$, we apply
Lemma~\ref{lem:quadsearch} to test whether there exists an integer point
\begin{equation}\label{eq:search}
  {\boldsymbol z}\in G\cap\Z^n \qquad\text{such that}\qquad \ell({\boldsymbol z},{\boldsymbol e}) < 0.
\end{equation}
If Lemma~\ref{lem:quadsearch} finds such a point ${\boldsymbol z}$, then ${\boldsymbol z}\in G\cap\Z^n\subseteq P\cap\Z^n$
satisfies $F({\boldsymbol e})=0$, $b({\boldsymbol z},{\boldsymbol e})=0$, and $\ell({\boldsymbol z},{\boldsymbol e})<0$, so $({\boldsymbol z},{\boldsymbol e})$ is a decreasing ray
and we return $({\boldsymbol z},{\boldsymbol e})$. If~\eqref{eq:search} has no solution for any pair $(G,{\boldsymbol e})$,
we terminate and report that $f$ is bounded below on $P\cap\Z^n$.

\medskip
\noindent\textbf{Correctness and running time.}
Every pair $({\boldsymbol z},{\boldsymbol d})$ returned by the algorithm satisfies ${\boldsymbol z}\in P\cap\Z^n$,
${\boldsymbol d}\in K\setminus\{\boldsymbol0\}$, and $\lim_{t\to+\infty} f({\boldsymbol z}+t{\boldsymbol d}) = -\infty$, so $f$ is
unbounded below on $P\cap\Z^n$ by Theorem~\ref{thm:integer-ray}. Conversely,
suppose $f$ is unbounded below on $P\cap\Z^n$, so Theorem~\ref{thm:integer-ray}
gives ${\boldsymbol z}\in P\cap\Z^n$ and ${\boldsymbol d}\in K\setminus\{\boldsymbol0\}$ with
$\lim_{t\to+\infty} f({\boldsymbol z}+t{\boldsymbol d}) = -\infty$. If Steps~1 and~2 do not return a ray,
then $F({\boldsymbol d})\ge 0$ and~\eqref{eq:nonnegativeb} gives $b({\boldsymbol z},{\boldsymbol d})\ge 0$, so $({\boldsymbol z},{\boldsymbol d})$
must fall into Case~(3):
\[
  F({\boldsymbol d}) = 0,\qquad b({\boldsymbol z},{\boldsymbol d}) = 0,\qquad \ell({\boldsymbol z},{\boldsymbol d}) < 0.
\]
Let $G$ be the unique face of $H$ such that
${\boldsymbol z}\in\relint(G)$~\cite[Theorem~18.2]{Rockafellar}. Because the affine
function ${\boldsymbol x}\mapsto b({\boldsymbol x},{\boldsymbol d})$ is nonnegative on $H$ and vanishes at
${\boldsymbol z}\in\relint(G)$, it vanishes on all of $G$, and in particular $b({\boldsymbol p}_G,{\boldsymbol d})=0$.
Thus ${\boldsymbol d}$ belongs to $\{{\boldsymbol d}\in K : F({\boldsymbol d})=0,\ b({\boldsymbol p}_G,{\boldsymbol d})=0\}$. This set is the
union of the cones produced by the second application of Lemma~\ref{lem:zero},
taken over all cones $\Gamma$ of the first decomposition. Hence ${\boldsymbol d}$ lies in one
of these cones and is a nonnegative combination of its generators. Each of these
generators is either zero or belongs to $E_G$, so
\[
  {\boldsymbol d} = \sum_{{\boldsymbol e}\in E_G} \lambda_{\boldsymbol e} {\boldsymbol e},\qquad \lambda_{\boldsymbol e} \ge 0.
\]
By linearity of ${\boldsymbol d}\mapsto \ell({\boldsymbol z},{\boldsymbol d})$, we have
\[
  0 > \ell({\boldsymbol z},{\boldsymbol d}) = \sum_{{\boldsymbol e}\in E_G} \lambda_{\boldsymbol e} \ell({\boldsymbol z},{\boldsymbol e}),
\]
so $\ell({\boldsymbol z},{\boldsymbol e})<0$ for at least one generator ${\boldsymbol e}\in E_G$. Since ${\boldsymbol z}\in G\cap\Z^n$,
the search~\eqref{eq:search} for the pair $(G,{\boldsymbol e})$ is guaranteed to find an
integer point.

For each fixed dimension $n$, Lemma~\ref{lem:hullalgorithm}
produces polynomially many points in $B$ and faces $G$ of $H$, and the two
successive applications of Lemma~\ref{lem:zero} produce polynomially many
generators ${\boldsymbol e}\in E_G$, each defined over a real algebraic field of degree
bounded in terms of $n$ and of polynomial encoding length. The algorithm
therefore makes polynomially many calls to the polynomial-time subroutines of
Proposition~\ref{thm:algebraic-sampling}(a)--(c) and Lemmas~\ref{lem:quadsearch} and~\ref{lem:zero}, and
runs in polynomial time in the input length, with the polynomial depending on $n$. Moreover, in all three steps, the returned
integer point ${\boldsymbol z}\in P\cap\Z^n$ and direction ${\boldsymbol d}\in K\setminus\{\boldsymbol0\}$ have
polynomial encoding length, where ${\boldsymbol d}$ is represented as described in
Section~\ref{sec:preliminaries}.
Only two successive zero-cone decompositions occur along any branch.
Their coefficient fields therefore have degree bounded in terms of $n$, and independent
branches need not be combined into a common field. Each quadratic search
uses at most $n$ integer variables.
\end{proof}

\begin{proof}[Proof of Theorem~\ref{thm:decision}]
Apply Proposition~\ref{prop:directn} and supply its bounded rational IQP calls with \cite[Theorem~1.1]{AHHidden}. For fixed $n$, each call takes polynomial time. The proposition establishes the three outcomes, a polynomial bound on the number of calls and remaining computations, and polynomial-size algebraic descent-ray certificates. More explicitly, the implementation described in Appendix~\ref{app:runtime} runs in
\[
 2^{n^{O(1)}}(1+\varphi)^{O(n^3)}
\]
bit operations, with absolute, effectively choosable constants in the
exponents. This conservative bound includes integer-hull and face
enumeration, the algebraic constructions, and all IQP calls. We do not
optimize the degree of the polynomial in the exponent of the first factor.
\end{proof}

\subsection{Reverse reduction and dependence on dimension}

\label{sec:algtight}

The total-input IQP bound of \cite[Theorem~1.1]{AHHidden} is
$2^{O(n\log(n+1))}(1+\varphi)^{O(n)}$. Our bound has a larger exponent
because the reduction explicitly constructs the integer hull and its
faces before making the IQP calls. Thus the same number of integer
variables in each call does not give the same running time in the
original input length.

Theorem~\ref{thm:decision} relies on bounded IQP. The next reduction explains the role of this input: cubic unboundedness in dimension $n+1$ contains quadratic threshold feasibility in dimension $n$.

\begin{proposition}[Quadratic thresholds as cubic unboundedness]\label{prop:iqpreduction}
Let $R\subseteq\R^n$ be a rational polyhedron, $q$ a rational quadratic polynomial, and $\tau\in\Q$. Put $\widehat R=R\times[0,\infty)$ and $f({\boldsymbol{x}},t)=t\,(q({\boldsymbol{x}})-\tau)$. Then $f$ is a rational cubic, $\dim\rec(\widehat R)=\dim\rec(R)+1$, and $f$ is unbounded below on $\widehat R\cap\Z^{n+1}$ if and only if $q({\boldsymbol{x}})<\tau$ for some ${\boldsymbol{x}}\in R\cap\Z^n$.
\end{proposition}
\begin{proof}
If $q({\boldsymbol{x}})<\tau$ at an integer point ${\boldsymbol{x}}\in R$, then $f({\boldsymbol{x}},t)\to-\infty$ along integers $t\to\infty$. Otherwise $f\ge0$ on $\widehat R\cap\Z^{n+1}$.
\end{proof}

Consequently, a polynomial-time algorithm for cubic integer unboundedness in fixed dimension $n+1$ decides strict quadratic thresholds over the integer points of rational polyhedra in dimension $n$. Over polytopes, optimal values have a known denominator and numerators of polynomial encoding length, so binary search yields exact bounded IQP in dimension $n$. Theorem~\ref{thm:decision} uses the same-dimension forward reduction.

Lower bounds also transfer. Quadratic objectives have degree at most three, so the W[1]-hardness of IQP unboundedness parameterized by dimension \cite[Theorem~8.13]{AHHidden} also holds for cubic integer unboundedness. Consequently, unless $\mathrm{FPT}=\mathrm{W[1]}$, there is no algorithm with running time $g(n)\varphi^c$ for a constant $c$ independent of $n$.

Quantitative lower bounds depend on the precise satisfiability hypothesis assumed. Under the original Exponential Time Hypothesis (ETH), the cited result excludes running times $(m+\varphi)^{o(n)}$, where $m$ is the number of inequalities. This gives a conditional benchmark for the dependence on dimension. A weaker version of ETH would require a separate analysis of the reduction to obtain the corresponding lower bound; we make no claim of a matching bound under such a hypothesis. None of our algorithms, encoding-length bounds, or NP-completeness results depends on ETH.

\begin{remark}[Relation to the Ari--Hildebrand algorithms]
Ari--Hildebrand's quadratic algorithm \cite[Theorem~1.1]{AHHidden} supplies the solver in our unboundedness test; their bounded cubic algorithm \cite[Theorem~1.2]{AHHidden} supplies the solver in Corollary~\ref{cor:constructthreshold}. The additional step here is the reduction from cubic descent rays to finitely many quadratic searches. Unlike quadratic unboundedness certificates, cubic descent directions may have to be irrational \cite[Proposition~2]{DPnew}.
\end{remark}

% Part of repository-root main.tex.
\subsection{Integer points below a prescribed value}\label{sec:unboundedness}
We now pass from detecting unboundedness to finding a feasible integer point below a prescribed value. Theorem~\ref{thm:main} supplies a bound on the size of such a point; its proof is deferred to Appendix~\ref{app:threshold-witnesses}. We first give an orthant decomposition and a sign observation, which are also used in the optimizer-size arguments.

\begin{lemma}[Reduction to short orthant pieces; flooring argument {\cite[Theorem~17.1]{Schrijver}}]\label{lem:cover}
Every integer point of a rational polyhedron lies in one of finitely many short integer orthant pieces contained in that polyhedron. More precisely, let $P\subseteq\R^n$ have explicit encoding length $\varphi\ge n$. There is a finite collection of pairs $({\boldsymbol{p}},R)$ with ${\boldsymbol{p}}\in P\cap\Z^n$ and $R\in\Z^{n\times k}$ such that
\begin{enumerate}[label=(\roman*)]
\item $0\le k\le \dim\rec(P)$, the columns of $R$ are independent recession directions of $P$, and ${\boldsymbol{p}}+R\R_+^k\subseteq P$;
\item $P\cap\Z^n=\bigcup_{(\boldsymbol p,R)}({\boldsymbol{p}}+R\Z_+^k)$;
\item the encoding length of every individual $({\boldsymbol{p}},R)$ is bounded by a polynomial in $\varphi$, uniformly in $n$.
\end{enumerate}
No bound on the number of pieces is asserted here.
\end{lemma}
\begin{proof}
We use the standard flooring argument from \cite[Theorem~17.1, proof]{Schrijver}, before taking the convex hull of the integer points. Intersect $P$ with every closed coordinate orthant and discard empty intersections. Each resulting $P_\sigma$ is pointed: its recession cone cannot contain both ${\boldsymbol{v}}$ and $-{\boldsymbol{v}}$ unless ${\boldsymbol{v}}=\boldsymbol0$. Write
\[
 P_\sigma=\conv(V_\sigma)+\cone(W_\sigma),
\]
where $V_\sigma$ is its finite vertex set and $W_\sigma$ consists of integral multiples of its extreme rays. The standard rational polyhedral bounds give a polynomial bound in $\varphi$ on the bit length of every individual vertex and ray. These bounds apply even though there may be exponentially many of them.

For ${\boldsymbol{x}}\in P_\sigma\cap\Z^n$, write ${\boldsymbol{x}}={\boldsymbol{v}}+{\boldsymbol{r}}$ with ${\boldsymbol{v}}\in\conv(V_\sigma)$ and ${\boldsymbol{r}}\in\cone(W_\sigma)$. Conic Caratheodory gives
\[
 {\boldsymbol{r}}=\sum_{j=1}^{k}\lambda_j {\boldsymbol{w}}_j,\qquad \lambda_j\ge0,
\]
with linearly independent ${\boldsymbol{w}}_j\in W_\sigma$ and $k\le \dim\rec(P)$. Set $m_j=\lfloor\lambda_j\rfloor$ and
\[
 {\boldsymbol{p}}={\boldsymbol{x}}-\sum_{j=1}^{k}m_j{\boldsymbol{w}}_j
   ={\boldsymbol{v}}+\sum_{j=1}^{k}(\lambda_j-m_j){\boldsymbol{w}}_j.
\]
Then ${\boldsymbol{p}}$ is integral by the first expression and belongs to $P_\sigma$ by the second. Furthermore,
\[
 \|{\boldsymbol{p}}\|_\infty\le
 \max_{\boldsymbol{v}'\in V_\sigma}\|{\boldsymbol{v}}'\|_\infty
 +k\max_{\boldsymbol{w}\in W_\sigma}\|{\boldsymbol{w}}\|_\infty,
\]
where the ray term is zero if there are no rays. The right-hand side has polynomial binary length. Since $n\le \varphi$ and $k\le n$, writing all coordinates of ${\boldsymbol{p}}$ and the selected rays still takes polynomially many bits.

For each $\sigma$, take all independent subsets of $W_\sigma$ and all integer bases in $P_\sigma$ satisfying this bound. This is a finite collection. Each piece is contained in $P_\sigma$ because its columns are recession directions. The construction places every integer ${\boldsymbol{x}}$ in one such piece, and every integer point generated by a piece belongs to $P$. This proves both inclusions in (ii). No efficient enumeration of the collection is claimed.
\end{proof}

\begin{lemma}[Signs at an orthant zero]\label{lem:signs}
If $F\ge0$ on $\R_+^n$ and ${\boldsymbol{d}}\ge\boldsymbol0$ satisfies $F({\boldsymbol{d}})=0$, then
\[
 \gamma_i(\boldsymbol{d})\ge0\quad\hbox{for all }i,\qquad
 d_i>0\ \Longrightarrow\ \gamma_i(\boldsymbol{d})=0.
\]
\end{lemma}
\begin{proof}
The point $\boldsymbol{d}$ minimizes $F$ on the orthant. Moving in a positive coordinate direction is feasible, so the corresponding derivative is nonnegative. If $d_i>0$, a small move in the negative coordinate direction is also feasible, forcing that derivative to be zero.
\end{proof}

\begin{theorem}[Short integer points below a prescribed value]\label{thm:main}
For each fixed $n$, there is an effectively computable polynomial $p_n$ such that, if a rational cubic $f$ is unbounded below on $P\cap\Z^n$, then every $\tau\in\Q$ admits $\boldsymbol{x}\in P\cap\Z^n$ with
\[
 f(\boldsymbol{x})<\tau,\qquad
 \log_2(1+\norm{\boldsymbol{x}}_\infty)\le p_n(\varphi)+\size(\tau).
\]
\end{theorem}
\begin{proof}
The full proof is given in Appendix~\ref{app:threshold-witnesses}. It reduces to an orthant piece using Lemma~\ref{lem:cover}, selects a short algebraic decreasing ray using Theorem~\ref{thm:decision}, and applies simultaneous Dirichlet approximation while preserving the zero coordinates needed for descent. The resulting size bound is polynomial in the input length and additive in $\size(\tau)$.
\end{proof}

\begin{corollary}[Finding an integer point below a prescribed value]\label{cor:constructthreshold}
Assume also the bounded cubic optimization theorem \cite[Theorem~1.2]{AHHidden}. In fixed dimension, on an integer-unbounded instance and for any rational $\tau$, one can construct ${\boldsymbol{x}}\in P\cap\Z^n$ with $f({\boldsymbol{x}})<\tau$ in polynomial time in the input and threshold sizes.
\end{corollary}
\begin{proof}
First use Theorem~\ref{thm:decision} to establish unboundedness. The effective polynomial in Theorem~\ref{thm:main} supplies a radius {$R=2^{\lceil p_n(\varphi)\rceil+\size(\tau)+1}$} containing a strict threshold witness. Apply bounded cubic optimization to $P\cap[-R,R]^n$. Its returned minimum is below $\tau$. The box is supplied explicitly in binary; no enumeration of its integer points is performed.
\end{proof}

% Part of repository-root main.tex. Stable labels are shared across these files.
\section{Conditions for short optimizers}\label{sec:finiteoptima}

We now consider instances whose objective is bounded below on a nonempty integer feasible set. The following observation guarantees that an optimizer exists. The main question in this section is how many bits are needed to represent one.

\begin{attainmentobservation}[Discrete attainment]
Let $S\subseteq\Z^n$ be nonempty and let $f$ be a polynomial with integer coefficients. If $f$ is bounded below on $S$, then $f$ attains a finite minimum on $S$. The same holds for rational-coefficient polynomials.
\end{attainmentobservation}
\begin{proof}
The nonempty set $f(S)\subseteq\Z$ is bounded below, so it has a least element. For rational coefficients, first multiply $f$ by a positive common denominator.
\end{proof}

We give two types of sufficient conditions for an optimizer of polynomial encoding length. First, we use growth of the objective to bound the region containing improving integer points. We then prove that a short optimizer exists when the zero set of the cubic homogeneous part on the recession cone is a finite union of rational polyhedral cones. The latter result requires only the recession-cone dimension to be fixed. These conditions impose additional structure: boundedness below alone does not guarantee a short optimizer, as the examples in Section~\ref{sec:pell-long} show.

\subsection{Sufficient conditions for short optimizers}\label{sec:smalloptimizers}
Section~\ref{sec:unboundedness-main} used negative ray coefficients to detect unboundedness. Here positive growth along recession directions gives sufficient conditions for short optimizers. ``Short'' means polynomial binary length, not polynomial coordinate magnitude. We first state a general localization principle, then a directional condition, and finally conditions checked directly from a supplied algebraic decomposition.

\begin{proposition}[Bounded sublevels]\label{prop:smallsublevel}
Fix $n$, and let $f:\R^n\to\R$ be a rational polynomial of degree at most three. Let $R\subseteq\R^n$ be a rational polyhedron and let $\beta\in\Q$.
\begin{enumerate}[label=(\roman*)]
\item Whether $S(R,\beta)=\{\boldsymbol x\in R:f(\boldsymbol x)\le\beta\}$ is bounded can be tested in polynomial time. If it is bounded, one can compute a rational radius $B\ge0$ with $S(R,\beta)\subseteq[-B,B]^n$ whose encoding length is polynomial in the data of $f,R,\beta$. The threshold $\beta$ need not be attained in $R$.
\item Let $P\subseteq\R^n$ be a rational polyhedron with $P\cap\Z^n\ne\varnothing$. Choose a short $\boldsymbol z\in P\cap\Z^n$ and a positive integer $q_f$ of polynomial encoding length clearing the denominators of $f$. If $S(P,f(\boldsymbol z)-1/q_f)$ is bounded, a short global integer optimizer exists and can be computed in polynomial time. The same holds with $P$ replaced by its integer hull in the sublevel.
\end{enumerate}
\end{proposition}
\begin{proof}
(i) Fixed-dimensional quantifier elimination \cite[Chapter~14]{BPR} tests
\[
 \exists B\ge0\ \forall\boldsymbol x\in\R^n:\quad
 \boldsymbol x\in S(R,\beta)\ \Longrightarrow\ \|\boldsymbol x\|_2^2\le B^2.
\]
If the sublevel is nonempty and bounded, it is closed, and the containing-radius consequence of Fact~\ref{oc:fact:definable} supplies a radius of polynomial encoding length. If it is empty, take $B=0$.

(ii) A short $\boldsymbol z$ exists by the rational integer-polyhedral bounds. Since $q_ff$ is integer-valued on integer points, every integer point strictly improving on $\boldsymbol z$ belongs to $S(P,f(\boldsymbol z)-1/q_f)$. Apply (i) and enlarge the box to contain $\boldsymbol z$. Bounded cubic optimization \cite[Theorem~1.2]{AHHidden} on its intersection with $P$ gives a global optimizer: either $\boldsymbol z$ is optimal or every improving integer point is in the box. For the integer-hull version, use Lemma~\ref{lem:hullalgorithm} and $\conv(P\cap\Z^n)\cap\Z^n=P\cap\Z^n$.
\end{proof}

\begin{proposition}[Quadratic growth on cubic zero directions]\label{prop:smallgrowth}
Let $f$ be a rational polynomial of degree at most three and let $P\subseteq\R^n$ be a rational polyhedron with $P\cap\Z^n\ne\varnothing$. Let $H=\conv(B)+K$ be the integer-hull representation of Lemma~\ref{lem:hullalgorithm}. Suppose
\[
 F({\boldsymbol{d}})\ge0\quad({\boldsymbol{d}}\in K),\qquad
 b({\boldsymbol{u}},{\boldsymbol{d}})>0\quad({\boldsymbol{u}}\in B,\ \boldsymbol0\ne {\boldsymbol{d}}\in K,\ F({\boldsymbol{d}})=0).
\]
Then $f$ is coercive on $H$: its value tends to $+\infty$ along every sequence in $H$ whose norm tends to infinity. For each fixed $n$, a short optimizer exists and can be found in polynomial time, and the hypotheses can be tested in polynomial time.
\end{proposition}
\begin{proof}
If $K=\{\boldsymbol0\}$, $H$ is bounded. Otherwise normalize directions to the compact set $\mathcal D=K\cap\{\|{\boldsymbol{d}}\|=1\}$. Near its cubic zero set, compactness and finiteness of $B$ give a uniform positive lower bound on $b({\boldsymbol{u}},{\boldsymbol{d}})$, simultaneously for all ${\boldsymbol{u}}\in B$. Affinity extends the bound to ${\boldsymbol{u}}\in\conv(B)$. Outside such a neighborhood, $F$ has a positive minimum, unless this complement is empty. Every unbounded sequence of points can be written in the form ${\boldsymbol{x}}={\boldsymbol{u}}+t{\boldsymbol{d}}$ with ${\boldsymbol{u}}\in\conv(B)$, ${\boldsymbol{d}}\in\mathcal D$, and $t\to\infty$. In \eqref{eq:ray}, the constant and linear coefficients are uniformly bounded on this compact parameter set. Near the zero set a positive quadratic term forces growth; outside it the positive cubic term dominates all lower terms. This proves coercivity, and Proposition~\ref{prop:smallsublevel}(ii) applies. To test the hypotheses, use Proposition~\ref{thm:algebraic-sampling}(a) to search for ${\boldsymbol{d}}\in\mathcal D$ with $F({\boldsymbol{d}})<0$, and, for each ${\boldsymbol{u}}\in B$, for $F({\boldsymbol{d}})=0$ and $b({\boldsymbol{u}},{\boldsymbol{d}})\le0$.
\end{proof}

\begin{proposition}[A matrix certificate for short optimizers]\label{prop:smallmatrix}
Fix $n$. Let $P\subseteq\R_+^n$ be a rational polyhedron with $P\cap\Z^n\ne\varnothing$, and suppose a decomposition of the rational objective is supplied as
\begin{equation}\label{eq:weighted-squares}
 f({\boldsymbol{x}})=\sum_{j=1}^m({\boldsymbol{w}}_j^\top {\boldsymbol{x}})({\boldsymbol{v}}_j^\top {\boldsymbol{x}})^2+{\boldsymbol{x}}^\top B{\boldsymbol{x}}+{\boldsymbol{a}}^\top {\boldsymbol{x}}+c,
 \qquad B=B^\top.
\end{equation}
Assume every coordinate of every ${\boldsymbol{w}}_j$ is strictly positive, $B\succeq0$, and
\[
 M=\sum_{j=1}^m {\boldsymbol{v}}_j{\boldsymbol{v}}_j^\top+B\succ0.
\]
The decomposition may use coefficients in one encoded real number field of fixed degree. A short optimizer exists, with length polynomial in the input and decomposition lengths, and can be found in polynomial time. Checking the supplied identity and matrix conditions takes polynomial time and requires no polynomial optimization. If $B=C^\top C$, the matrix condition is equivalently
\[
 \operatorname{rank}\begin{pmatrix}V\\C\end{pmatrix}=n,
 \qquad V\text{ has rows }{\boldsymbol{v}}_j^\top.
\]
\end{proposition}
\begin{proof}
Choose positive rational lower bounds $\omega\le\min_{j,i}({\boldsymbol{w}}_j)_i$ and $\mu$ with $M\succeq\mu I$. When $m=0$, take $\omega=1$. Facts~\ref{lem:separation} and~\ref{fact:eigenvalue-separation} give such bounds of polynomial encoding length for $\omega$ and $\mu$, respectively. For ${\boldsymbol{x}}\ge\boldsymbol0$ and $t=\|{\boldsymbol{x}}\|_2\ge1$, we have ${\boldsymbol{w}}_j^\top {\boldsymbol{x}}\ge\omega t\ge\omega$. Consequently, with $\rho=\mu\min\{1,\omega\}>0$ and a short rational $A\ge\|{\boldsymbol{a}}\|_2$,
\[
 f({\boldsymbol{x}})\ge\min\{1,\omega\}{\boldsymbol{x}}^\top M{\boldsymbol{x}}+{\boldsymbol{a}}^\top {\boldsymbol{x}}+c
 \ge\rho t^2-At+c.
\]
Choose a short feasible integer ${\boldsymbol{z}}$, put $U=|c-f({\boldsymbol{z}})|$, and choose a rational upper bound if needed. For
\[
 t>R=\left\lceil1+\frac{A+U}{\rho}\right\rceil
\]
we have $f({\boldsymbol{x}})-f({\boldsymbol{z}})\ge\rho t^2-At-U\ge t(\rho t-A-U)>0$. Thus the sublevel at $f({\boldsymbol{z}})$ lies in $[-R,R]^n$. This explicit radius has polynomial binary length. In particular, the improving sublevel is bounded, so Proposition~\ref{prop:smallsublevel}(ii) supplies a short global optimizer and the algorithm. Polynomial identity checking and exact symmetric-matrix definiteness tests verify the hypotheses. Finally, $M=V^\top V+C^\top C$ is positive definite exactly when the stacked matrix has trivial kernel. This proves the rank characterization. Finding a suitable decomposition is a separate task; the proposition asserts efficient verification of one supplied with the instance.
\end{proof}

\paragraph{Function classes with immediate certificates.}
A single positive linear factor times a positive-semidefinite quadratic form is covered by the same argument: if $f({\boldsymbol{x}})=({\boldsymbol{w}}^\top {\boldsymbol{x}}){\boldsymbol{x}}^\top A {\boldsymbol{x}}+{\boldsymbol{x}}^\top B{\boldsymbol{x}}+{\boldsymbol{a}}^\top {\boldsymbol{x}}+c$, ${\boldsymbol{w}}>\boldsymbol0$ coordinatewise, $A,B\succeq0$, and $A+B\succ0$, the displayed quadratic lower bound applies. Two simpler classes need no factorization. If $F$ has nonnegative coefficients and $Q$ is positive definite, then $f({\boldsymbol{x}})\ge Q({\boldsymbol{x}})+{\boldsymbol{a}}^\top {\boldsymbol{x}}+c$ on the orthant. If $F({\boldsymbol{x}})=\sum_i a_ix_i^3$ with all $a_i>0$, then $F>0$ on every nonzero orthant direction, so Proposition~\ref{prop:smallgrowth} applies regardless of the lower-degree terms. Separable load costs with a positive cubic coefficient in each variable belong to this latter class. These statements also allow additional rational linear constraints coupling the variables.

\paragraph{Graph penalties: rank reduces to connectivity.}
For an undirected graph with edge set $E$, consider the illustrative model
\[
 f({\boldsymbol{x}})=\sum_{\{i,j\}\in E}({\boldsymbol{w}}_{ij}^\top {\boldsymbol{x}})(x_i-x_j)^2
       +\sum_{i\in S}\delta_i x_i^2+{\boldsymbol{a}}^\top {\boldsymbol{x}}+c,\qquad {\boldsymbol{x}}\ge\boldsymbol0,
\]
where each ${\boldsymbol{w}}_{ij}$ is strictly positive coordinatewise and $\delta_i>0$. The common kernel of the edge differences consists of vectors constant on each connected component. The coordinate penalties make the common kernel trivial exactly when every connected component meets $S$. This connectivity test therefore verifies Proposition~\ref{prop:smallmatrix}. This example illustrates how the matrix condition can be checked using the graph.

These conditions are sufficient, not necessary, and do not require convexity. For example $(x+y)(x-y)^2+\delta(x^2+y^2)$ satisfies the matrix criterion on $\R_+^2$, but its Hessian at $(t,0)$ is $t\left(\begin{smallmatrix}6&-2\\-2&-2\end{smallmatrix}\right)+2\delta I$, which has a negative eigenvalue for sufficiently large $t$. In contrast, binary domains and many fixed-budget application models already have polynomial-bit bounds independently of these criteria.

% Part of repository-root main.tex. Adapted from the October 19/20 rational-zero notes.
\subsection{Short optimizers from rational zero cones}\label{sec:rational-localization}
We use the finite orthant cover to prove a sufficient condition for polynomial-size optimal solutions. As in the IQP arguments of \cite{DDM,Lokshtanov}, fixing a bounded integer linear expression reduces the dimension. For cubics, a translation of the orthant allows us to obtain such a bound.

\begin{theorem}[Polynomial-size optimizers under the rational-zero hypothesis]\label{thm:rational-localization}
Fix $r$. Let $P\subseteq\R^n$ be rational, with $\dim\rec(P)\le r$, and let $f=F+Q+\boldsymbol{a}^\top\boldsymbol{x}+c$ be rational of degree at most three and bounded below on the nonempty set $P\cap\Z^n$. If
\[
 \{\boldsymbol{d}\in\rec(P):F(\boldsymbol{d})=0\}
\]
is a finite union of rational polyhedral cones, then $f$ has an integer optimizer of encoding length at most $a_r(\varphi)$ for an effectively computable polynomial $a_r$, independent of $n$. No rational decomposition of the zero set is required as input.
\end{theorem}

\begin{proof}
The case $k=0$ is a singleton. For $1\le k\le r$, first consider $P=\R_+^k$. Boundedness below implies $F\ge0$ on the orthant, by rational density and scaling a negative rational direction to an integer direction. Put
\[
 Z=\{\boldsymbol{d}\ge\boldsymbol0:F(\boldsymbol{d})=0\},\qquad
 S=\{\boldsymbol{d}\ge\boldsymbol0:\nabla F(\boldsymbol{d})=\boldsymbol0\},\qquad
 A=S\cap\{Q=0\}.
\]
We establish three facts needed for induction on $k$.

\emph{Rationality of the directions satisfying $\nabla F=\boldsymbol0$ and $Q=0$.}
If a rational quadratic form $q$ is nonnegative on a rational polyhedral cone $C$, its zero set on $C$ is a finite union of rational polyhedral cones. Indeed, on the relative interior of each face $G$, a zero is a local minimum relative to $\spanof G$, so lies in the nullspace of the Hessian of the quadratic form restricted to $\spanof G$. Conversely, this nullspace consists of zeros of the restricted quadratic form. Intersecting $G$ with the image of this rational nullspace in the original coordinates over all faces that contain a relative-interior zero gives the assertion.

By Lemma~\ref{lem:signs}, every coordinate of $\nabla F$ is nonnegative on $Z$. Hence, for the rational quadratic form $\sigma=\sum_i\partial_iF$,
$S=Z\cap\{\sigma=0\}$. Apply the preceding observation on each rational cone of $Z$ to see that $S$ is a finite union of rational cones. Moreover $Q\ge0$ on $S$: otherwise rational density in one such cone would give an integer $\boldsymbol{v}\in S$ with $Q(\boldsymbol{v})<0$, and $f(t\boldsymbol{v})\to-\infty$ along positive integers. Applying the observation again proves that $A$ is a finite union of rational cones.

\emph{A short direction when $A\ne\{\boldsymbol0\}$.}
Normalize by $\sum_i d_i=1$. The resulting section of $A$ is nonempty and compact. Its lexicographically least point $\boldsymbol{v}_0$ is rational: it belongs to one of finitely many rational polytopes in this section and is also the lexicographic minimum of that polytope. Successive coordinate minimization on a rational polytope yields a rational vertex.
The coordinates of $\boldsymbol{v}_0$ are uniquely specified by the equations defining $A$, the normalization, and the assertion that no point in that section is lexicographically smaller. This is a first-order formula with a fixed number of variables, bounded degree, and coefficients from $f$. Fact~\ref{oc:fact:definable} therefore bounds the encoding lengths of these rational coordinates polynomially, without using a description of the initially assumed rational cones. Clearing denominators gives a short nonzero $\boldsymbol{v}\in A\cap\Z_+^k$.

\emph{An inward shift when $A=\{\boldsymbol0\}$.}
Here $Q>0$ on $S\setminus\{\boldsymbol0\}$. On the compact set $Z\cap\{\|\boldsymbol{d}\|=1\}$, the function $\sigma$ is nonnegative, vanishes exactly on $S$, and $Q$ is positive on that zero set. Compactness therefore gives $\tau\ge0$ with
\[
 Q(\boldsymbol{d})+\tau\sigma(\boldsymbol{d})>0
 \quad\text{for all unit }\boldsymbol{d}\in Z.
\]
If the set of unit zeros is empty take $\tau=0$. Otherwise, the admissible values of $\tau$ form a nonempty set closed under increasing $\tau$, because $\sigma\ge0$ on $Z$. The effective scalar-choice consequence of Fact~\ref{oc:fact:definable} therefore gives an admissible nonnegative integer $\tau$ of polynomial encoding length. The quadratic part of $f(\tau\boldsymbol{1}+\boldsymbol{y})$ is precisely $Q(\boldsymbol{y})+\tau\sigma(\boldsymbol{y})$. Its cubic part is $F$. The argument on normalized recession directions in Proposition~\ref{prop:smallgrowth} shows that $f(\boldsymbol{x})\to+\infty$ whenever $\boldsymbol{x}\in \tau\boldsymbol{1}+\R_+^k$ and $\|\boldsymbol{x}\|\to\infty$. The sublevel there at $f(\boldsymbol{0})$ is bounded. Proposition~\ref{prop:smallsublevel}(i), applied with $R=\tau\boldsymbol{1}+\R_+^k$ and $\beta=f(\boldsymbol{0})$, gives a containing radius of polynomial encoding length, even though $\boldsymbol{0}$ need not lie in $R$. If the sublevel is empty it contains no optimizer. No integer hull is needed.

We now induct. If $A\ne\{\boldsymbol0\}$, choose the short integer $\boldsymbol{v}$ above. Since $\nabla F(\boldsymbol{v})=\boldsymbol0$ and $Q(\boldsymbol{v})=0$, the ray expansion makes $f$ affine on every line parallel to $\boldsymbol{v}$. Boundedness below implies a nonnegative slope on each integer-based forward ray in the orthant. Starting at any optimizer, subtract the largest feasible integer multiple of $\boldsymbol{v}$. Writing $\boldsymbol{x}'=\boldsymbol{x}^*-h\boldsymbol{v}$ for the resulting point, the affine-line identity gives
\[
 f(\boldsymbol{x}')=f(\boldsymbol{x}^*)-h\ell(\boldsymbol{x}^*,\boldsymbol{v})
 \le f(\boldsymbol{x}^*).
\]
Feasibility and optimality of $\boldsymbol{x}^*$ force equality. Maximality of $h$ then gives $0\le x_i<v_i$ for some $i$ with $v_i>0$. Thus it lies on a slice $x_i=b$ with short nonnegative integer $b$.

If $A=\{\boldsymbol0\}$, an optimizer in $\tau\boldsymbol{1}+\R_+^k$ is already short, since its value is at most $f(\boldsymbol{0})$. Any optimizer outside this shifted orthant lies on a slice $x_i=b$ with $0\le b<\tau$, again short. On either slice, substitution gives a short rational cubic in $k-1$ variables. Its leading form is the restriction of $F$ to $d_i=0$, whose zero set is still a finite union of rational cones. The restricted problem is bounded below and contains an optimizer. Induction applies, starting from $k=0$. More explicitly, choose an effective monotone polynomial $W\ge\mathrm{id}$ dominating the direction and shift lengths, slice-data lengths, terminal radii in binary, and the cost $W(s+t)$ of lifting a witness of length $t$ from an input of length $s$, in every dimension at most $r$. Then
\[
 C_0(s)=W(s),\qquad C_j(s)=W\bigl(s+C_{j-1}(W(s))\bigr)
\]
gives a uniform bound. Since the depth is at most the fixed number $r$, $C_r$ remains polynomial. The construction of $W$ uses the original polynomial equations, not a supplied decomposition of $Z$. We do not enumerate the slices.

Finally take a global optimizer on $P$ and an orthant piece $\boldsymbol{p}+R\Z_+^k$ containing it from Lemma~\ref{lem:cover}. Each piece has polynomial description length uniformly in $n$, and $k\le r$. The polynomial $g(\boldsymbol{u})=f(\boldsymbol{p}+R\boldsymbol{u})$ has short coefficients and the same minimum as the original problem. Its cubic zero set is the preimage under $R$ of the original zero set, intersected with the orthant, hence a finite union of rational cones. The orthant result supplies a short minimizer $\boldsymbol{u}$; the point $\boldsymbol{p}+R\boldsymbol{u}$ is then a short minimizer of the original problem. The size of each piece, rather than their number, controls this argument.
\end{proof}

\begin{corollary}[Optimization under the rational-zero hypothesis]\label{cor:rational-localization-algorithm}
In every fixed ambient dimension, instances satisfying the zero-cone hypothesis of Theorem~\ref{thm:rational-localization} can be optimized in polynomial time, with reports of infeasibility or unboundedness when appropriate.
\end{corollary}
\begin{proof}
Run Theorem~\ref{thm:decision}. In the feasible bounded-below case, the effective uniform bound $a_n(\varphi)$ gives the explicit box $[-R,R]^n$ with $R=2^{\lceil a_n(\varphi)\rceil+1}$ containing an optimizer. Apply bounded cubic optimization \cite[Theorem~1.2]{AHHidden}. The box has polynomial encoding length. The algorithm assumes the rational-zero hypothesis; we do not claim that it tests this hypothesis.
\end{proof}

% Elementary large-optimizer construction; ordinary inputs relative to the root.
\section{Exponentially long optimizers via cubic Pell equations}\label{sec:pell-long}

We now prove Theorem~\ref{thm:largeoptimizers}. The preceding section gave conditions ensuring a short optimizer; here we construct three-variable instances for which every optimizer requires exponentially many bits. We introduce the cubic Pell form, then use an elementary descent and a congruence to force all optimal solutions to be large. The matrix representation also provides the starting point for Section~\ref{adp:sec:prelim}.

% Shared Pell definition for the elementary construction and arithmetic analysis.
\subsection{Cubic Pell forms and their matrix representation}\label{adp:sec:pellforms}

The construction below and the dimension-three results use the same matrix representation of cubic Pell equations. We introduce it here once. For the family used here, we verify the needed identities directly. The descent proof needs no theory of units or number fields.

A cubic Pell form is the determinant of a matrix built from the companion matrix of an irreducible cubic with one real root. Recall that the discriminant $\operatorname{disc}h$ of a monic cubic polynomial $h$ is the product of the squared differences of its roots \cite[Definition~22.6]{StewartGalois}. It is an integer polynomial in the coefficients of $h$ \cite[Section~22.3]{StewartGalois}. It is negative if and only if $h$ has one real root and two nonreal roots, because for roots $\theta_0\in\R$ and $\theta_1,\bar\theta_1\notin\R$ it equals $|\theta_0-\theta_1|^4(\theta_1-\bar\theta_1)^2<0$, and it is nonnegative when all roots are real.

\begin{definition}[Cubic Pell form]\label{adp:def:pellform}
Let $h(\lambda)=\lambda^3-h_2\lambda^2-h_1\lambda-h_0\in\Z[\lambda]$ be irreducible over $\Q$ with negative discriminant, and let
\[
 T:=\begin{pmatrix}0&0&h_0\\1&0&h_1\\0&1&h_2\end{pmatrix},\qquad
 M(\boldsymbol y):=y_0I+y_1T+y_2T^2,\qquad
 N(\boldsymbol y):=\det M(\boldsymbol y)\qquad(\boldsymbol y\in\R^3).
\]
The matrix $T$ is the \emph{companion matrix} of $h$, and the cubic form $N$ is the \emph{cubic Pell form} of $h$.
\end{definition}

For a specified $h$, the associated \emph{cubic Pell equation} is
\begin{equation}\label{eq:pell-general}
 N(\boldsymbol y)=\det(y_0I+y_1T+y_2T^2)=1,
 \qquad \boldsymbol y\in\Z^3.
\end{equation}
When distinguishing different choices of $h$, we write $N_h$ for the associated form. Within a fixed family we abbreviate $N_h$ to $N$; the matrix $T$ is always the companion matrix of that same $h$. We use two particular families: the descent family
\eqref{eq:pell-descent} for long optimizers, and the two-parameter cubic Pell family~\eqref{eq:pell-hardness}
used in Section~\ref{sec:optimization-three} for the complexity reduction. These are different
specializations of~\eqref{eq:pell-general}, not two coordinate
representations of the same equation.

\subsection{Exponentially long optimizers: an elementary cubic Pell descent}\label{sec:exp}
We prove Theorem~\ref{thm:largeoptimizers} by selecting large solutions
of a cubic Pell equation with a congruence. Lemma~\ref{lem:elementary-pell-descent}
provides their existence and size bounds. We then encode the congruence
in a three-variable integer program whose optimizers are exactly these
Pell solutions, expressed in different coordinates.

Fix an integer $t\ge2$ and set $r=t^3+1$. We specialize
Definition~\ref{adp:def:pellform} to $h(\lambda)=\lambda^3-r$ and write $N=N_h$ for this family.
We check the two hypotheses in that definition separately. A rational root of a monic integer polynomial must be an integer. Since $t^3<r<(t+1)^3$, no integer has cube $r$, so $h$ has no rational root. A cubic is reducible over $\Q$ if and only if it has a rational root; hence $h$ is irreducible. Its discriminant is $-27r^2<0$, which means that it has one real root and two nonreal complex-conjugate roots, all distinct. This second check identifies the root configuration; it does not establish irreducibility. Thus
\[
 T=\begin{pmatrix}0&0&r\\1&0&0\\0&1&0\end{pmatrix},\qquad
 N(\boldsymbol y)=\det M(\boldsymbol y)
 =y_0^3+ry_1^3+r^2y_2^3-3ry_0y_1y_2.
\]
Set $\theta_0=\sqrt[3]{r}$ and
$s(\boldsymbol y):=y_0+\theta_0y_1+\theta_0^2y_2$.
We call
\begin{equation}\label{eq:pell-descent}
 y_0^3+ry_1^3+r^2y_2^3-3ry_0y_1y_2=1,
 \qquad \boldsymbol y\in\Z^3,\quad r=t^3+1,
\end{equation}
the \emph{descent family of cubic Pell equations}. We use its positive
integer solutions to construct the long optimizers; the congruence
introduced later selects which of these solutions correspond to feasible
optimization points. Throughout this subsection, $N$ denotes the
polynomial on the left of~\eqref{eq:pell-descent}.

We select the positive Pell solutions satisfying
\begin{equation}\label{elem:eq:congruence}
 y_0+y_1+y_2\equiv1\pmod{t^2}.
\end{equation}
Lemma~\ref{lem:elementary-pell-descent} will show that such solutions
exist and that all of them have coordinate sum at least $t^{2t}$.

\begin{figure}[t]
\centering
\begin{tikzpicture}[x=1cm,y=1cm,font=\small,>=Stealth]
 % t=2, r=9: s_m=(theta_0-t)^{-m}, rho_m=sqrt(2/s_m), theta_0-t=0.08008382305.
 % Horizontal: logarithmic, position 1.1+2.5m. Vertical: linear, 2.8cm per unit of rho.
 \draw[->] (0,0)--(12.4,0) node[below left=2pt and 0pt] {$s(\boldsymbol y)$};
 \draw[->] (0,0)--(0,4.7) node[above] {$\rho(\boldsymbol y)$};
 \draw[proofgreen!70!black,very thick] (0,0)--(12.1,0);
 \foreach \m/\lab in {0/1,1/12.5,2/156,3/1947,4/24312}
   {\draw (1.1+2.5*\m,0)--(1.1+2.5*\m,-.08) node[below,font=\footnotesize] {$\lab$};}
 \foreach \v/\lab in {0/0,1.4/0.5,2.8/1,3.96/1.41}
   {\draw (0,\v)--(-.08,\v) node[left,font=\footnotesize] {$\lab$};}
 \draw[proofblue,thick,domain=-0.12:4.25,samples=120]
   plot ({1.1+2.5*\x},{3.96*pow(0.08008382305,\x/2)});
  \fill[black!55] (1.02,3.88) rectangle (1.18,4.04);
 \node[anchor=west,font=\footnotesize] at (1.3,4.05) {$\boldsymbol e_0=(1,0,0)$};
 \draw[proofblue,thick,fill=white] (3.6,1.121) circle (2.6pt);
 \node[anchor=south west,font=\footnotesize] at (3.7,1.2) {$U^{-1}\boldsymbol e_0=(4,2,1)$};
 \fill[proofblue] (6.1,.317) circle (2.8pt);
 \draw[black!50,thin] (6.1,.44)--(6.1,.72);
 \node[anchor=south,font=\footnotesize] at (6.1,.7) {$U^{-2}\boldsymbol e_0=(52,25,12)$};
 \draw[proofblue,thick,fill=white] (8.6,.09) circle (2.6pt);
 \draw[black!50,thin] (8.6,.2)--(8.6,1.55);
 \node[anchor=south,font=\footnotesize] at (8.6,1.53) {$U^{-3}\boldsymbol e_0=(649,312,150)$};
 \fill[proofblue] (11.1,.025) circle (2.8pt);
 \draw[black!50,thin] (11.1,.15)--(11.1,.75);
 \node[anchor=south west,font=\footnotesize] at (8.85,.73) {$U^{-4}\boldsymbol e_0=(8104,3896,1873)$};
 \draw[->,proofamber!85!black,thick] (1.55,3.75) to[bend left=14]
   node[pos=.3,right=2pt,font=\footnotesize] {$U^{-1}$: outward} (3.5,1.55);
 \draw[->,proofgreen!70!black,thick] (3.1,1.0) to[bend left=14]
   node[pos=.5,below left=-2pt,font=\footnotesize] {$U$: inward} (.95,3.3);
 \node[proofgreen!60!black,font=\footnotesize,anchor=north] at (4.85,-.42) {zero ray $\R_+(\theta_0^2,\theta_0,1)$: $\rho=0$};
 \begin{scope}[shift={(8.3,2.9)},font=\footnotesize]
  \draw[proofblue,thick] (-.2,1.35)--(.2,1.35); \node[anchor=west] at (.3,1.35) {level set $N=1$:\ \ $s\rho^2=2$};
  \fill[proofblue] (0,.9) circle (2.8pt); \node[anchor=west] at (.3,.9) {sum $\equiv1\pmod 4$: optimizer};
  \draw[proofblue,thick,fill=white] (0,.45) circle (2.6pt); \node[anchor=west] at (.3,.45) {sum $\equiv3\pmod 4$};
  \fill[black!55] (-.08,-.08) rectangle (.08,.08); \node[anchor=west] at (.3,0) {not positive};
 \end{scope}
\end{tikzpicture}
\caption{The orbit $U^{-m}\boldsymbol e_0$, $0\le m\le4$, for $t=2$ and $r=9$, in the coordinates $s(\boldsymbol y)$ and
$\rho(\boldsymbol y):=\bigl((y_0-\theta_0y_1)^2+(\theta_0y_1-\theta_0^2y_2)^2+
(\theta_0^2y_2-y_0)^2\bigr)^{1/2}$, with $s$ on a logarithmic scale. Here $U^{-1}$ is the map~\eqref{elem:eq:inverse} with $t=2$: it sends $(a,b,c)$ to $(y_0,y_1,y_2)$, where $y_2=a+2b+4c$, $y_1=c+2y_2$, and $y_0=b+2y_1$. By~\eqref{elem:eq:factorization}, the level set $N=1$ is the curve $s\rho^2=2$.
An outward step $U^{-1}$ multiplies $s$ by $(\theta_0-t)^{-1}\approx12.5$ and divides $\rho$ by the square root of this factor, so the points approach the zero ray $\R_+(\theta_0^2,\theta_0,1)$, on which $\rho=0$. The descent $U$ reverses these steps until it reaches $\boldsymbol e_0$.
The filled points satisfy the congruence~\eqref{elem:eq:congruence} modulo $t^2=4$ and are the optimizers of~\eqref{elem:eq:optimization}; the first is $\boldsymbol y=(52,25,12)$, that is, $\boldsymbol x=(22,25,12)$.
The same inward and outward geometry is used for the Pell orbits in Sections~\ref{adp:sec:prelim} and~\ref{sec:optimization-three}.}\label{fig:elementary-descent}\label{fig:pellorbit}
\end{figure}
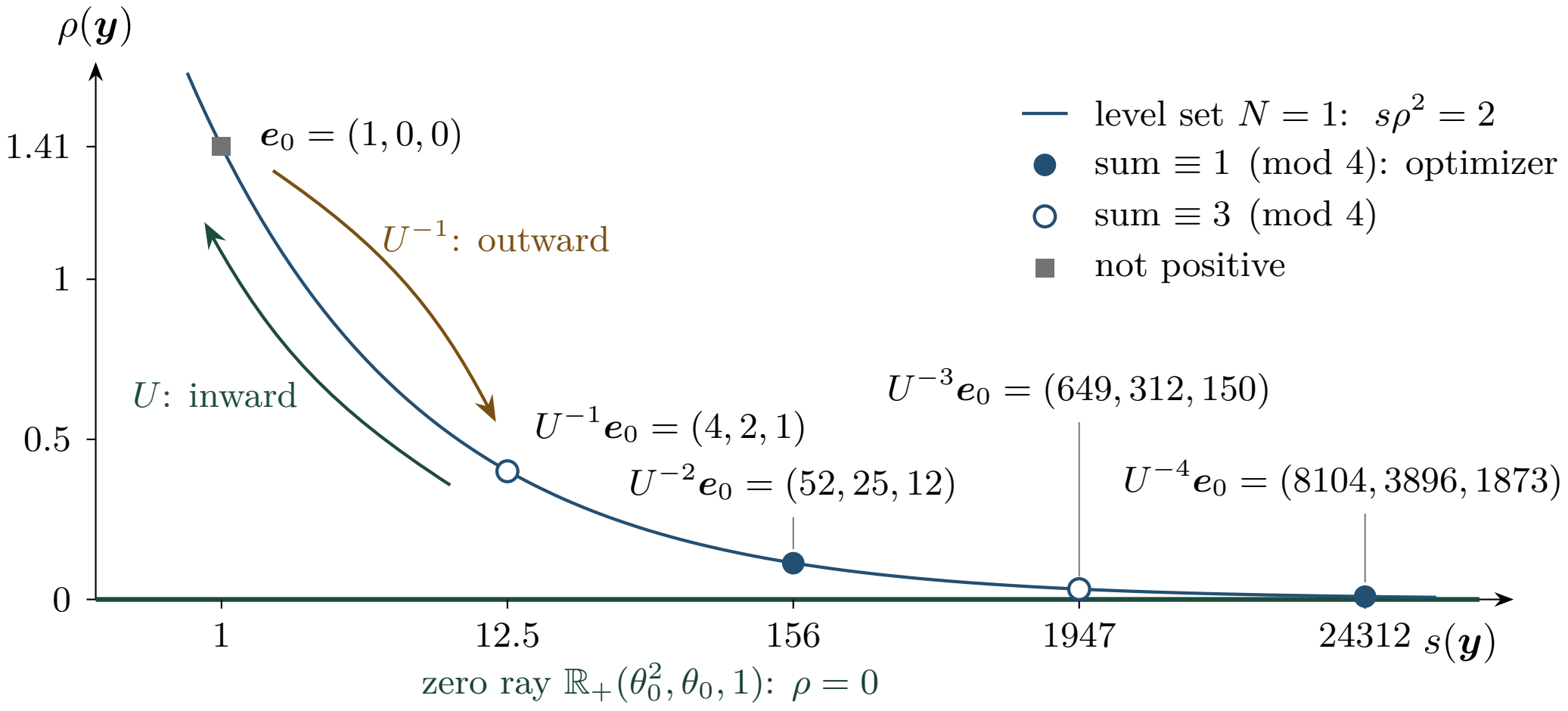

\paragraph{From the congruence to an integer program.}
The natural construction minimizes $N(\boldsymbol y)$ over positive
integer triples satisfying~\eqref{elem:eq:congruence}. To express this
as an ordinary integer program over a rational polyhedron, write the
congruence as $y_0+y_1+y_2=1+t^2k$ with $k\in\Z$. Keeping $k$ and
all three $y$-coordinates would give four variables. Instead, eliminate
$y_0$ and set $x_1=k$, $x_2=y_1$, and $x_3=y_2$. This gives
\begin{equation}\label{elem:eq:change}
 y_0=1+t^2x_1-x_2-x_3,\qquad y_1=x_2,\qquad y_2=x_3,
\end{equation}
and the three-variable problem
\begin{equation}\label{elem:eq:optimization}
 \begin{aligned}
  \min_{\boldsymbol x\in\Z^3}\quad
    &F_t(\boldsymbol x):=N(1+t^2x_1-x_2-x_3,x_2,x_3)\\
  \text{subject to}\quad
    &x_2\ge1,\qquad x_3\ge1,\\
    &t^2x_1\ge x_2+x_3.
 \end{aligned}
\end{equation}
Write $P_t$ for its continuous feasible region. The last inequality is
exactly $y_0\ge1$, and the inverse substitution is
\[
 x_1=\frac{y_0+y_1+y_2-1}{t^2},\qquad x_2=y_1,\qquad x_3=y_2.
\]
Thus~\eqref{elem:eq:change} is a bijection between $P_t\cap\Z^3$
and the positive integer triples satisfying~\eqref{elem:eq:congruence}.
Its purpose is to enforce the congruence while keeping dimension three.
Once the Pell lemma is proved, it will follow that the minimum
in~\eqref{elem:eq:optimization} is $1$ and every optimizer is large.

\paragraph{The descent transformation.}
The idea of the descent is geometric. The factorization
\eqref{elem:eq:factorization} below shows that a positive point with $N=1$
satisfies $y_0\approx\theta_0y_1\approx\theta_0^2y_2$; the errors decrease as
$s(\boldsymbol y)$ increases. Thus these points lie increasingly close to
the ray $\R_+(\theta_0^2,\theta_0,1)$. The integer linear map $U=T-tI$,
written explicitly as
\begin{equation}\label{elem:eq:reduction}
 U\boldsymbol y=\begin{pmatrix}-t&0&r\\1&-t&0\\0&1&-t\end{pmatrix}
 \begin{pmatrix}y_0\\y_1\\y_2\end{pmatrix}
 =\begin{pmatrix}ry_2-ty_0\\y_0-ty_1\\y_1-ty_2\end{pmatrix}
\end{equation}
preserves $N$ and decreases $s$. The main point is that it also preserves
nonnegativity at positive integer points of value one. Figure~\ref{fig:elementary-descent}
illustrates the inward and outward steps.

\begin{lemma}[Descent for positive cubic Pell solutions]\label{lem:elementary-pell-descent}
Let $\boldsymbol e_0=(1,0,0)$ and let $U$ be defined by~\eqref{elem:eq:reduction}.
\begin{enumerate}[label=(\roman*)]
\item The matrix $U$ is unimodular, with $\det U=1$. In particular, both $U$ and $U^{-1}$ have integer entries. For every $\boldsymbol y\in\R^3$,
\[
 N(U\boldsymbol y)=N(\boldsymbol y),\qquad
 s(U\boldsymbol y)=(\theta_0-t)s(\boldsymbol y),\qquad 0<\theta_0-t<1.
\]
\item Every positive integer triple has $N(\boldsymbol y)\ge1$.
For every such triple with $N(\boldsymbol y)=1$, the vector $U\boldsymbol y$ is nonnegative.
\item The positive integer solutions of $N(\boldsymbol y)=1$ are exactly
$U^{-m}\boldsymbol e_0$, $m\in\Z_{\ge1}$. Each inverse step from a nonzero
nonnegative vector increases its coordinate sum by at least a factor $t^2$.
In particular, if $\boldsymbol y=U^{-m}\boldsymbol e_0$, then
$y_0+y_1+y_2\ge t^{2m}$.
\item Write $S_m$ for the coordinate sum of $U^{-m}\boldsymbol e_0$.
For $m\ge0$,
\[
 S_m\equiv1+mt\pmod{t^2}.
\]
The positive Pell solutions satisfying~\eqref{elem:eq:congruence} are
therefore exactly $U^{-jt}\boldsymbol e_0$, $j\in\Z_{\ge1}$.
In particular, they exist, and every such solution satisfies
\[
 y_0+y_1+y_2\ge t^{2t},\qquad
 \frac{y_0+y_1+y_2-1}{t^2}\ge t^{2t-2}.
\]
\end{enumerate}
\end{lemma}

\begin{proof}
\emph{(i) Unimodularity, preservation, and the integer inverse.}
Expanding the determinant along the first row gives
\[
 \det U=(-t)t^2+r=r-t^3=1.
\]
Thus $U$ is unimodular and maps $\Z^3$ bijectively onto itself.
Since $t^3<r<(t+1)^3$, we have $0<\theta_0-t<1$.
Direct substitution, using $\theta_0^3=r$ and $r-t^3=1$, gives
\begin{equation}\label{elem:eq:preservation}
 N(U\boldsymbol y)=(r-t^3)N(\boldsymbol y)=N(\boldsymbol y),\qquad
 s(U\boldsymbol y)=(\theta_0-t)s(\boldsymbol y).
\end{equation}
Solving $U\boldsymbol y=(a,b,c)$ gives the inverse formulas
\begin{equation}\label{elem:eq:inverse}
 \boxed{\quad
 y_2=a+tb+t^2c,\qquad
 y_1=c+ty_2,\qquad
 y_0=b+ty_1.
 \quad}
\end{equation}
These formulas show that $U^{-1}$ sends every nonzero nonnegative integer triple to a positive integer
triple and, by~\eqref{elem:eq:preservation}, also preserves $N$.

\medskip
\noindent\emph{(ii) Closeness to the ray and nonnegativity.}
We have $t<\theta_0<t+1$. The number $\theta_0$ is irrational by the irreducibility of $h$.
The elementary identity
\begin{equation}\label{elem:eq:factorization}
 N(\boldsymbol y)=\frac{s(\boldsymbol y)}{2}
 \bigl((y_0-\theta_0 y_1)^2+(\theta_0 y_1-\theta_0^2y_2)^2
       +(\theta_0^2y_2-y_0)^2\bigr)
\end{equation}
shows that $N$ is strictly positive on positive integer triples.
For if the sum of squares vanished, then $y_0=\theta_0 y_1$, contradicting
the irrationality of $\theta_0$. Since $N$ has integer coefficients,
its value at every such triple is at least $1$.

Now suppose that $N(\boldsymbol y)=1$, with $y_0,y_1,y_2$ positive integers.
We have $s(\boldsymbol y)>2$, so each difference in~\eqref{elem:eq:factorization} has
absolute value less than $1$. In particular,
\[
 y_0>\theta_0 y_1-1>ty_1-1,
 \qquad
 y_1>\theta_0 y_2-\frac1{\theta_0}>ty_2-1.
\]
The quantities $y_0-ty_1$ and $y_1-ty_2$ are integers. Hence
\begin{equation}\label{elem:eq:cone}
 y_0\ge ty_1,\qquad y_1\ge ty_2.
\end{equation}
It follows that $y_0\ge t^2y_2$ and
\[
 s(\boldsymbol y)>y_0+\theta_0^2y_2>2t^2,
\]
where we used $y_2\ge1$. Applying~\eqref{elem:eq:factorization} again gives
$|y_0-\theta_0^2y_2|<1/t$. Therefore
\[
 ty_0<t\theta_0^2y_2+1<ry_2+1.
\]
Both $ty_0$ and $ry_2$ are integers, so $ty_0\le ry_2$.

These three inequalities say precisely that $U\boldsymbol y\ge\boldsymbol0$.
The use of integrality is essential: the strict estimates with errors
smaller than one yield nonnegative integer coordinates.

\medskip
\noindent\emph{(iii) Termination and growth.}
The inverse formulas~\eqref{elem:eq:inverse} also show how much one reduction decreases the
coordinate sum. Write
\[
 S=y_0+y_1+y_2,\qquad S'=a+b+c.
\]
When $a,b,c\ge0$, formula~\eqref{elem:eq:inverse} gives
\[
 y_2\ge a+b+c=S',\qquad y_0\ge ty_1\ge t^2y_2.
\]
Consequently,
\begin{equation}\label{elem:eq:contraction}
 S\ge t^2S'.
\end{equation}

Starting at a positive integer triple with $N=1$, apply $U$ as long as
all coordinates are positive. Each step preserves $N=1$ and gives a
nonnegative integer triple. Its positive integer coordinate sum
decreases by a factor of at least $t^2$, so this process must reach a
triple with a zero coordinate. At such a triple the product term in $N$
vanishes, and
\[
 y_0^3+ry_1^3+r^2y_2^3=1.
\]
Because the coordinates are nonnegative integers and $r>1$, the only
possibility is
\[
 \boldsymbol e_0=(1,0,0).
\]
If the reduction takes $m$ steps, the final sum is $1$.
Repeated use of~\eqref{elem:eq:contraction} therefore gives
\begin{equation}\label{elem:eq:size-from-steps}
 y_0+y_1+y_2\ge t^{2m}.
\end{equation}

Conversely, part~(i) shows that every $U^{-m}\boldsymbol e_0$, $m\ge1$,
is a positive integer solution of $N=1$. This proves the orbit description.

\medskip
\noindent\emph{(iv) The congruence and the size of its solutions.}
By part~(iii), every positive Pell solution is $U^{-m}\boldsymbol e_0$
for some $m\ge1$.
We track the coordinate sum along
these steps. If $S=y_0+y_1+y_2$ and $S'$ is the sum after one inward
step, adding the coordinates in~\eqref{elem:eq:reduction} gives
\begin{equation}\label{elem:eq:sum}
 S'=(1-t)S+t^3y_2.
\end{equation}
Modulo $t$, this is $S'\equiv S$. Hence the sum is unchanged modulo $t$
in either direction. Since $\boldsymbol e_0$ has sum $1$, every point
obtained by outward steps has sum $1$ modulo $t$.

Now reduce~\eqref{elem:eq:sum} modulo $t^2$. Using $S\equiv1\pmod t$,
we obtain
\[
 S'\equiv S-tS\equiv S-t\pmod{t^2}.
\]
An inward step therefore subtracts $t$ from the sum modulo $t^2$;
an outward step adds $t$. Let $S_m$ be the coordinate sum of
$U^{-m}\boldsymbol e_0$. Starting from $S_0=1$, we have
\[
 S_m\equiv1+mt\pmod{t^2}.
\]
The required congruence holds exactly when
\[
 S_m\equiv1\pmod{t^2}
 \quad\Longleftrightarrow\quad t^2\mid mt
 \quad\Longleftrightarrow\quad t\mid m.
\]
The point at $m=0$ has zero coordinates and is excluded by positivity.
Thus the positive solutions satisfying the congruence are exactly
$U^{-jt}\boldsymbol e_0$, $j\ge1$, and the first occurs at $m=t$.

Taking $m=t$ gives a positive Pell solution by part~(iii), and
$S_t\equiv1+t\cdot t\equiv1\pmod{t^2}$. This proves existence.
For every positive solution satisfying the congruence, $m\ge t$, so
part~(iii) gives $S_m\ge t^{2m}\ge t^{2t}$.
Moreover, $(S_m-1)/t^2$ is an integer and is at least
$t^{2t-2}-1/t^2$; rounding up gives the second asserted bound.
\end{proof}

\begin{proof}[Proof of Theorem~\ref{thm:largeoptimizers}]
Consider~\eqref{elem:eq:optimization}. By the bijection
\eqref{elem:eq:change}, its feasible points correspond to positive
integer triples satisfying~\eqref{elem:eq:congruence}, with objective
value $N(\boldsymbol y)$. Lemma~\ref{lem:elementary-pell-descent}(ii)
shows that all these values are at least one, and part~(iv) supplies
a Pell solution satisfying the congruence. Hence the minimum is one,
and the optimizers correspond exactly to the positive solutions of
\eqref{eq:pell-descent} satisfying~\eqref{elem:eq:congruence}.
By part~(iv), every optimizer satisfies
\begin{equation}\label{elem:eq:u-bound}
 x_1=\frac{y_0+y_1+y_2-1}{t^2}\ge t^{2t-2}.
\end{equation}
For $t=2$, the optimizer with the smallest coordinates is $\boldsymbol x=(22,25,12)$, which corresponds to the point $U^{-2}\boldsymbol e_0=(52,25,12)$ in Figure~\ref{fig:elementary-descent}.

The dimension, number of polynomial terms, and number of inequalities
are fixed. Every coefficient of the expanded polynomial $F_t$ is an
integer of magnitude $O(t^6)$, and the coefficient of $x_1^3$ is exactly
$t^6$. The coefficients describing $P_t$ have magnitude at most $t^2$.
Thus the binary input length is $\varphi_t=\Theta(\log t)$.

On the other hand, every minimizer requires at least
\[
 \log_2 x_1\ge(2t-2)\log_2 t
\]
bits for its $x_1$ coordinate. This is $2^{\Omega(\varphi_t)}$, as claimed.
\end{proof}

\paragraph{Relation to classical cubic Pell results.}
The descent equation~\eqref{eq:pell-descent} is a cubic Pell equation
\cite{DuttoMurru}. Its orbit description also follows from classical
results \cite[Theorem~1.1 and Corollary~4.6]{ConradUnits}; the descent above
proves it directly for this family. The congruence and growth estimates
then give the lower bound on the encoding length of every optimizer.
For related uses of Pell equations and congruences to force large
solutions, see \cite[Proposition~1.5]{DHWZ} and
\cite[Section~1.1]{LagariasSuccinct}.

% Part of repository-root main.tex. Stable labels are shared across these files.
\section{Pell orbits and multiplicative lattices}\label{adp:sec:prelim}

We use the cubic Pell forms of Definition~\ref{adp:def:pellform}, with the same notation $h,T,M,N$. Subsection~\ref{sec:exp} treated one family by direct calculations. Here we collect the algebraic and lattice facts used in both the hardness reduction of Section~\ref{sec:optimization-three} and the certificate arguments of Section~\ref{sec:certificates-three}. Most are standard results expressed in companion-matrix coordinates. We include proofs of the identities and quantitative consequences needed below, particularly the encoding bounds and the preservation of lattice cosets.

\subsection{Matrix identities and notation}

For a fixed $h$ as in Definition~\ref{adp:def:pellform}, let $\theta_0\in\R$ and $\theta_1,\bar\theta_1\in\C$ be its roots, where the bar denotes complex conjugation. We use the row vectors $\boldsymbol w_j=(1,\theta_j,\theta_j^2)$, the functions
\[
 s(\boldsymbol y):=\boldsymbol w_0\boldsymbol y=y_0+y_1\theta_0+y_2\theta_0^2\in\R,\qquad z(\boldsymbol y):=\boldsymbol w_1\boldsymbol y\in\C,
\]
the coordinate vectors $\boldsymbol e_0=(1,0,0)$, $\boldsymbol e_1=(0,1,0)$, $\boldsymbol e_2=(0,0,1)$, and, for $\boldsymbol u,\boldsymbol v\in\R^3$, the product $\boldsymbol u\ast\boldsymbol v:=M(\boldsymbol u)\boldsymbol v$. If $N(\boldsymbol y)\ne0$, we define the multiplicative inverse $\boldsymbol y^{-1}:=M(\boldsymbol y)^{-1}\boldsymbol e_0$. This is an inverse for the product $\ast$, not a coordinatewise reciprocal. Integer powers $\boldsymbol y^j$ below are taken with this product, with $\boldsymbol y^0=\boldsymbol e_0$ and negative powers defined using $\boldsymbol y^{-1}$. Finally, let
\[
 \boldsymbol y^\star:=\frac{1}{h'(\theta_0)}\bigl(\theta_0^2-h_2\theta_0-h_1,\ \theta_0-h_2,\ 1\bigr).
\]
We call $\boldsymbol y^\star$ the \emph{zero direction} of $N$. By Lemma~\ref{adp:lem:basic}(iv) below, it spans the real line on which $z$ vanishes, so $N$ vanishes on this line.

The next lemma records the companion-matrix identities used below. They follow from the Cayley--Hamilton theorem and Vandermonde interpolation; see \cite[Theorem~2.4.3.2 and \S0.9.11]{HornJohnson}. We give the proof to make their application to our coordinates explicit. In particular, the functions $s$ and $z$ will let us track the size and value of a point under multiplication.

\begin{lemma}[Basic properties]\label{adp:lem:basic}
\begin{enumerate}[label=(\roman*)]
\item \textit{Multiplication.} Every polynomial $p(T)$ in $T$ with real coefficients equals $M(p(T)\boldsymbol e_0)$. The matrices $M(\boldsymbol y)$ commute and satisfy $M(\boldsymbol y)\boldsymbol e_0=\boldsymbol y$ and $M(\boldsymbol u)M(\boldsymbol v)=M(\boldsymbol u\ast\boldsymbol v)$. The product $\ast$ is bilinear and commutative, the product of two integer vectors is an integer vector, and $N(\boldsymbol u\ast\boldsymbol v)=N(\boldsymbol u)N(\boldsymbol v)$.
\item \textit{Eigenvalues.} The eigenvalues of $M(\boldsymbol y)$ are $s(\boldsymbol y)$, $z(\boldsymbol y)$ and $\bar z(\boldsymbol y)$, so $N(\boldsymbol y)=s(\boldsymbol y)|z(\boldsymbol y)|^2$. Moreover, $s(\boldsymbol u\ast\boldsymbol v)=s(\boldsymbol u)s(\boldsymbol v)$ and $z(\boldsymbol u\ast\boldsymbol v)=z(\boldsymbol u)z(\boldsymbol v)$, and the map $\boldsymbol y\mapsto(s(\boldsymbol y),z(\boldsymbol y))$ is a real linear bijection from $\R^3$ to $\R\times\C$.
\item \textit{Inverses.} If $\boldsymbol y\in\Q^3$ is nonzero, then $s(\boldsymbol y)\ne0$, $z(\boldsymbol y)\ne0$ and $N(\boldsymbol y)\ne0$. Moreover, $\boldsymbol y^{-1}$ is a rational vector with $M(\boldsymbol y^{-1})=M(\boldsymbol y)^{-1}$.
\item \textit{The zero direction.} We have $s(\boldsymbol y^\star)=1$ and $z(\boldsymbol y^\star)=0$. The vector $\boldsymbol y^\star$ spans the set of real vectors $\boldsymbol y$ with $z(\boldsymbol y)=0$.
\end{enumerate}
\end{lemma}

\begin{proof}
(i) Since $h$ is the characteristic polynomial of $T$, the Cayley--Hamilton theorem \cite[Theorem~2.4.3.2]{HornJohnson} gives $T^3=h_2T^2+h_1T+h_0I$. So every polynomial in $T$ equals $M(\boldsymbol a)$ for some $\boldsymbol a$, and $\boldsymbol a=M(\boldsymbol a)\boldsymbol e_0$ because $T\boldsymbol e_0$ and $T^2\boldsymbol e_0$ are the second and third unit vectors. Applied to $M(\boldsymbol u)M(\boldsymbol v)$, this gives the product formula. The matrices commute because they are polynomials in $T$, and the remaining claims follow since $T$ is an integer matrix and the determinant is multiplicative.

(ii) The row vectors satisfy $\boldsymbol w_jT=\theta_j\boldsymbol w_j$, hence $\boldsymbol w_jM(\boldsymbol y)=(\boldsymbol w_j\boldsymbol y)\,\boldsymbol w_j$. So $s(\boldsymbol y)$, $z(\boldsymbol y)$ and $\bar z(\boldsymbol y)$ are eigenvalues of $M(\boldsymbol y)$, with linearly independent left eigenvectors, because $\boldsymbol w_0,\boldsymbol w_1,\bar{\boldsymbol w}_1$ form a Vandermonde matrix with the distinct nodes $\theta_0,\theta_1,\bar\theta_1$, which is invertible \cite[\S0.9.11]{HornJohnson}. Since $\boldsymbol w_jM(\boldsymbol u)\boldsymbol v=(\boldsymbol w_j\boldsymbol u)(\boldsymbol w_j\boldsymbol v)$, the functions $s$ and $z$ turn the product $\ast$ into the product of numbers. A real $\boldsymbol y$ with $s(\boldsymbol y)=z(\boldsymbol y)=0$ also has $\bar z(\boldsymbol y)=0$, so $\boldsymbol y=\boldsymbol0$. Thus the real linear map $\boldsymbol y\mapsto(s(\boldsymbol y),z(\boldsymbol y))$ is injective, and it is a bijection because both spaces have real dimension three.

(iii) Since $h$ is irreducible, neither $\theta_0$ nor $\theta_1$ is a root of a nonzero rational polynomial of degree at most two. So $s(\boldsymbol y)\ne0$ and $z(\boldsymbol y)\ne0$, and $N(\boldsymbol y)\ne0$ by (ii). The inverse $M(\boldsymbol y)^{-1}$ is a rational matrix, and it is a polynomial in $M(\boldsymbol y)$ by the Cayley--Hamilton theorem, hence a polynomial in $T$. By (i), it equals $M(M(\boldsymbol y)^{-1}\boldsymbol e_0)=M(\boldsymbol y^{-1})$.

(iv) Dividing $h(\lambda)$ by $\lambda-\theta_0$ gives $q(\lambda)=(\lambda-\theta_1)(\lambda-\bar\theta_1)=\lambda^2+(\theta_0-h_2)\lambda+(\theta_0^2-h_2\theta_0-h_1)$, and $h'(\theta_0)=q(\theta_0)=|\theta_0-\theta_1|^2>0$. The vector $\boldsymbol y^\star$ lists the coefficients of $q/h'(\theta_0)$ by increasing degree. So $s(\boldsymbol y^\star)=q(\theta_0)/h'(\theta_0)=1$ and $z(\boldsymbol y^\star)=q(\theta_1)/h'(\theta_0)=0$. By (ii), the real vectors with $z=0$ form a line, which is spanned by $\boldsymbol y^\star$.
\end{proof}

For $N(\boldsymbol y)\ne0$, write $\Log\boldsymbol y:=(\log|s(\boldsymbol y)|,\log|z(\boldsymbol y)|)$. This notation records the two sizes that change under the Pell transformations.

\paragraph{Cubic Pell forms in rational coordinates.}
Subsection~\ref{sec:classification} shows that, in dimension three, every feasible bounded-below instance without a short optimizer is of the following form.

\begin{definition}[Cubic Pell form in rational coordinates]\label{adp:def:rational}
A \emph{cubic Pell form in rational coordinates} is a function
\[
 f(\boldsymbol x)=c_N\,N(C\boldsymbol x-\boldsymbol\xi)+c_0,\qquad C\in\Q^{3\times3}\text{ invertible},\ \boldsymbol\xi\in\Q^3,\ c_N\in\Q_{>0},\ c_0\in\Q,
\]
where $N$ is the cubic Pell form of some $h$ as in Definition~\ref{adp:def:pellform}. Its \emph{zero direction} is $\boldsymbol d^\star=C^{-1}\boldsymbol y^\star$.
\end{definition}

\subsection{Multiplicative lattices}\label{adp:sec:multlattices}

For a cubic Pell form in rational coordinates, the relevant points $C\boldsymbol x-\boldsymbol\xi$ with $\boldsymbol x\in\Z^3$ form the lattice coset $C\Z^3-\boldsymbol\xi$, not $\Z^3$. Here a \emph{lattice coset} is a translate $\boldsymbol y+\Lambda$ of a lattice $\Lambda$. The vectors $\boldsymbol\varepsilon$ with $N(\boldsymbol\varepsilon)=1$ whose matrices $M(\boldsymbol\varepsilon)$ preserve this lattice coset lie in a smaller lattice that is closed under the product $\ast$ (Subsection~\ref{adp:sec:pellsolutions}).

\begin{definition}[Multiplicative lattice]\label{adp:def:multlattice}
For lattices $\Lambda,\Lambda'\subseteq\Q^3$, let $\Lambda\ast\Lambda'$ be the lattice generated by all products $\boldsymbol\lambda\ast\boldsymbol\lambda'$ with $\boldsymbol\lambda\in\Lambda$ and $\boldsymbol\lambda'\in\Lambda'$. Since $\ast$ is bilinear, it is generated by the nine products of a basis vector of $\Lambda$ with a basis vector of $\Lambda'$. A lattice $\mathcal O\subseteq\Q^3$ of rank three is \emph{multiplicative} if $\boldsymbol e_0\in\mathcal O$ and $\mathcal O\ast\mathcal O\subseteq\mathcal O$.
\end{definition}

In the standard terminology, these lattices are \emph{orders} in vector coordinates: the map $\boldsymbol y\mapsto s(\boldsymbol y)$ identifies $\mathcal O$ with a full lattice in $\Q(\theta_0)$ that contains $1$ and is closed under multiplication. See \cite[\S10.1 and Definition~10.2.1]{Voight}. We retain the lattice description to work with bases and integer matrices.

For full lattices $\Lambda'\subseteq\Lambda$, the index $[\Lambda:\Lambda']$ is the number of cosets of $\Lambda'$ in $\Lambda$. For example, $\Z^3$ is multiplicative by Lemma~\ref{adp:lem:basic}(i). For a lattice $\Lambda\subseteq\Q^3$ and $\boldsymbol u,\boldsymbol v\in\Q^3$, we write $\boldsymbol u\equiv\boldsymbol v\pmod\Lambda$ if $\boldsymbol u-\boldsymbol v\in\Lambda$. For integer vectors and an integer $\nu\ge1$, congruences modulo $\nu$ are taken coordinatewise, that is, modulo $\nu\Z^3$.

The adjugate matrix $\operatorname{adj}A$, the transpose of the cofactor matrix of $A$ \cite[\S0.8.2]{HornJohnson}, satisfies $A\operatorname{adj}A=(\det A)\,I$. We write $\operatorname{tr}A$ for the sum of the diagonal entries of $A$. The adjugate gives integral inverses up to the factor $N$. For $\boldsymbol y\in\R^3$, let $\boldsymbol y^\#:=\operatorname{adj}M(\boldsymbol y)\,\boldsymbol e_0$, a vector whose entries are quadratic forms in $\boldsymbol y$ with integer coefficients. The symbol $\boldsymbol y^\#$ depends on $\boldsymbol y$ and should be distinguished from the fixed zero direction $\boldsymbol y^\star$.

For a multiplicative lattice $\mathcal O$ with basis vectors $\boldsymbol b_1,\boldsymbol b_2,\boldsymbol b_3$ and basis matrix $B$, its \emph{discriminant} is
\[
 \operatorname{disc}(\mathcal O)
 :=\det\bigl(\operatorname{tr}(M(\boldsymbol b_i)M(\boldsymbol b_j))\bigr)_{i,j=1}^3
 =(\det B)^2\operatorname{disc}h.
\]
This does not depend on the choice of lattice basis. Under the identification with an order in $\Q(\theta_0)$, it is the usual order discriminant. In particular, the order $\Z[\theta_0]$, whose coordinate lattice is $\Z^3$, has discriminant $\operatorname{disc}h$.

The next lemma gives the determinant--index formula and the adjugate identities in these coordinates. Its last part constructs an order acting on a prescribed lattice. The general existence of such an order is standard: the elements whose multiplication preserves a lattice form its multiplier order \cite[Lemma~10.2.7]{Voight}. We retain the explicit construction because it controls the denominators used later.

\begin{lemma}[Multiplicative lattices]\label{adp:lem:multlattice}
Let $\mathcal O$ be a multiplicative lattice.
\begin{enumerate}[label=(\roman*)]
\item For every nonzero $\boldsymbol\gamma\in\mathcal O$, the index $[\mathcal O:\boldsymbol\gamma\ast\mathcal O]$ equals the absolute value of its norm:
\begin{equation}\label{adp:eq:index}
 [\mathcal O:\boldsymbol\gamma\ast\mathcal O]=|N(\boldsymbol\gamma)|,\qquad N(\boldsymbol\gamma)\in\Z\setminus\{0\}.
\end{equation}
\item For every $\boldsymbol y\in\R^3$, $\operatorname{adj}M(\boldsymbol y)=M(\boldsymbol y^\#)$, $s(\boldsymbol y^\#)=|z(\boldsymbol y)|^2$ and $z(\boldsymbol y^\#)=s(\boldsymbol y)\bar z(\boldsymbol y)$. Moreover,
\begin{equation}\label{adp:eq:adjugate}
 \boldsymbol\gamma^\#=N(\boldsymbol\gamma)\,\boldsymbol\gamma^{-1}\ \in\ \mathcal O\qquad(\boldsymbol 0\ne\boldsymbol\gamma\in\mathcal O).
\end{equation}
\item Let $\mathcal M\subseteq\Q^3$ be a lattice of rank three, and let $q_0$ be a positive integer with $q_0(\mathcal M\ast\mathcal M)\subseteq\mathcal M$. Then $\Z\boldsymbol e_0+q_0\mathcal M$ is a multiplicative lattice $\mathcal O'$ with $\mathcal O'\ast\mathcal M\subseteq\mathcal M$.
\end{enumerate}
\end{lemma}

\begin{proof}
(i) In a basis of $\mathcal O$, multiplication by $\boldsymbol\gamma$ is given by an integer matrix similar to $M(\boldsymbol\gamma)$, so its determinant is $N(\boldsymbol\gamma)$. The index $[\mathcal O:\boldsymbol\gamma\ast\mathcal O]$, the number of cosets of $\boldsymbol\gamma\ast\mathcal O$ in $\mathcal O$, is the absolute determinant of this matrix \cite[Chapter~4]{Schrijver}. The image of $\mathcal O$ is $\boldsymbol\gamma\ast\mathcal O$, and $N(\boldsymbol\gamma)\ne0$ by Lemma~\ref{adp:lem:basic}(iii).

(ii) By the Cayley--Hamilton theorem, $\operatorname{adj}A=A^2-(\operatorname{tr}A)A+\frac12\bigl((\operatorname{tr}A)^2-\operatorname{tr}A^2\bigr)I$ is a polynomial in $A$. So $\operatorname{adj}M(\boldsymbol y)$ is a polynomial in $T$, and it equals $M(\operatorname{adj}M(\boldsymbol y)\,\boldsymbol e_0)=M(\boldsymbol y^\#)$ by Lemma~\ref{adp:lem:basic}(i). If $N(\boldsymbol y)\ne0$, then $\operatorname{adj}M(\boldsymbol y)=N(\boldsymbol y)M(\boldsymbol y)^{-1}$, so $\boldsymbol y^\#=N(\boldsymbol y)\,\boldsymbol y^{-1}$. Since $\boldsymbol y\ast\boldsymbol y^{-1}=\boldsymbol e_0$ and $s(\boldsymbol e_0)=z(\boldsymbol e_0)=1$, Lemma~\ref{adp:lem:basic}(ii) gives $s(\boldsymbol y^{-1})=1/s(\boldsymbol y)$ and $z(\boldsymbol y^{-1})=1/z(\boldsymbol y)$. Hence $s(\boldsymbol y^\#)=N(\boldsymbol y)/s(\boldsymbol y)=|z(\boldsymbol y)|^2$ and $z(\boldsymbol y^\#)=N(\boldsymbol y)/z(\boldsymbol y)=s(\boldsymbol y)\bar z(\boldsymbol y)$. Both identities are polynomial in $\boldsymbol y$ and hold on the dense set where $N(\boldsymbol y)\ne0$, so they hold for all $\boldsymbol y\in\R^3$. For nonzero $\boldsymbol\gamma\in\mathcal O$, we have $N(\boldsymbol\gamma)\ne0$ by Lemma~\ref{adp:lem:basic}(iii), so $\boldsymbol\gamma^\#=N(\boldsymbol\gamma)\,\boldsymbol\gamma^{-1}$. Finally, the matrix of multiplication by $\boldsymbol\gamma$ in a basis of $\mathcal O$ is an integer matrix similar to $M(\boldsymbol\gamma)$. So the coefficients $\operatorname{tr}M(\boldsymbol\gamma)$ and $\frac12\bigl((\operatorname{tr}M(\boldsymbol\gamma))^2-\operatorname{tr}M(\boldsymbol\gamma)^2\bigr)$ of the polynomial above are integers, and $\boldsymbol\gamma^\#=\boldsymbol\gamma\ast\boldsymbol\gamma-(\operatorname{tr}M(\boldsymbol\gamma))\boldsymbol\gamma+c\,\boldsymbol e_0\in\mathcal O$ for an integer $c$.

(iii) The set $\mathcal O'$ is a finitely generated subgroup of $\Q^3$ that contains the lattice $q_0\mathcal M$ of rank three, so it is a lattice of rank three, and $\boldsymbol e_0\in\mathcal O'$. Since $\boldsymbol e_0\ast\boldsymbol y=\boldsymbol y$, we get $\mathcal O'\ast\mathcal M\subseteq\mathcal M+q_0(\mathcal M\ast\mathcal M)\subseteq\mathcal M$ and $\mathcal O'\ast\mathcal O'\subseteq\Z\boldsymbol e_0+q_0\mathcal M+q_0^2(\mathcal M\ast\mathcal M)\subseteq\mathcal O'$.
\end{proof}

To bound Pell solutions (Subsection~\ref{adp:sec:pellsolutions}) and certificates (Subsection~\ref{adp:sec:compact}), we need short lattice vectors with prescribed sizes of $s$ and $z$. We apply Minkowski's convex body theorem \cite[Theorem~22.1]{Gruber} to a cylinder in the coordinates $(s,\Re z,\Im z)$. The calculation below records the constants and encoding bounds needed here. In the repeated-squaring construction, these vectors will approximate half the logarithmic size of a given vector. For a multiplicative lattice $\mathcal O$ with basis matrix $B$, put $M_{\mathcal O}=\frac2\pi\sqrt{|\operatorname{disc}h|}\,|\det B|$. Write $\boldsymbol w_1=\boldsymbol f_1+i\boldsymbol f_2$ with real row vectors $\boldsymbol f_1,\boldsymbol f_2$, and let $E$ be the real $3\times3$ matrix with rows $\boldsymbol w_0,\boldsymbol f_1,\boldsymbol f_2$. Thus $E$ is the matrix of the map $\boldsymbol y\mapsto(s(\boldsymbol y),z(\boldsymbol y))$ when $\C$ is identified with $\R^2$.

\begin{lemma}[Minkowski cylinders]\label{adp:lem:minkowski}
Let $\mathcal O$ be a multiplicative lattice, and let $\sigma$ be the total encoding length of $h$ and of a basis matrix $B$ of $\mathcal O$. Then $|\det E|=\frac12\sqrt{|\operatorname{disc}h|}$, $M_{\mathcal O}\ge1$ and $\log M_{\mathcal O}\le\operatorname{poly}(\sigma)$. Moreover, for all real $t_0,t_1$ there is a nonzero $\boldsymbol\gamma\in\mathcal O$ with $|s(\boldsymbol\gamma)|\le Ae^{t_0}$ and $|z(\boldsymbol\gamma)|\le Ae^{t_1}$, where $A^3e^{t_0+2t_1}=M_{\mathcal O}$. In particular, $1\le|N(\boldsymbol\gamma)|\le M_{\mathcal O}$ and
\[
 \bigl|\log|s(\boldsymbol\gamma)|-t_0\bigr|,\ \bigl|\log|z(\boldsymbol\gamma)|-t_1\bigr|\ \le\ 2\log M_{\mathcal O}+2|t_0+2t_1| .
\]
\end{lemma}

\begin{proof}
We first compute $|\det E|$. Since $\bar{\boldsymbol w}_1=\boldsymbol f_1-i\boldsymbol f_2$, row operations give $|\det(\boldsymbol w_0;\boldsymbol w_1;\bar{\boldsymbol w}_1)|=2|\det E|$. The left side is the absolute value of the Vandermonde determinant in $\theta_0,\theta_1,\bar\theta_1$, which is $\sqrt{|\operatorname{disc}h|}$. So $|\det E|=\frac12\sqrt{|\operatorname{disc}h|}$.

Next, we find $\boldsymbol\gamma$. In the coordinates $E\boldsymbol y$, the cylinder $\{|s|\le X,\ |z|\le Y\}$ is a solid circular cylinder of volume $2\pi XY^2$. So it is convex and symmetric, with volume $4\pi XY^2/\sqrt{|\operatorname{disc}h|}$ in the original coordinates. By Minkowski's theorem \cite[Theorem~22.1]{Gruber}, it contains a nonzero vector of $\mathcal O$ whenever this volume is at least $8|\det B|$, that is, whenever $XY^2\ge M_{\mathcal O}$. Take $X=Ae^{t_0}$ and $Y=Ae^{t_1}$, so that $XY^2=M_{\mathcal O}$. Then $|N(\boldsymbol\gamma)|\le XY^2=M_{\mathcal O}$, and $|N(\boldsymbol\gamma)|\ge1$ by \eqref{adp:eq:index}.

It remains to prove the bounds on $M_{\mathcal O}$ and on the logarithms. Since $1\le|N(\boldsymbol\gamma)|\le M_{\mathcal O}$, we have $M_{\mathcal O}\ge1$. With $\ell_0=\log|s(\boldsymbol\gamma)|-t_0$, $\ell_1=\log|z(\boldsymbol\gamma)|-t_1$ and $w=t_0+2t_1$, we have $\ell_0,\ell_1\le\log A=(\log M_{\mathcal O}-w)/3$ and $\ell_0+2\ell_1\ge-w$, which gives the bound. Finally, the absolute discriminant $|\operatorname{disc}h|$ and the absolute determinant $|\det B|$ have encoding length polynomial in $\sigma$, so $\log M_{\mathcal O}\le\operatorname{poly}(\sigma)$.
\end{proof}

\subsection{Pell solutions and their orbits}\label{adp:sec:pellsolutions}

Let $\mathcal O$ be a multiplicative lattice. We also use the
\emph{Pell equation on a multiplicative lattice},
\begin{equation}\label{eq:pell-lattice}
 N(\boldsymbol\varepsilon)=1,\qquad
 \boldsymbol\varepsilon\in\mathcal O.
\end{equation}
Its solutions are called the \emph{Pell solutions} of $\mathcal O$.
Here $N$ is still the form determined by $h$; only the lattice of
allowed vectors changes. Taking $\mathcal O=\Z^3$ recovers
\eqref{eq:pell-general}. Other multiplicative lattices provide the
transformations that preserve the lattice cosets arising from rational
changes of optimization coordinates. These transformations preserve
all levels $N(\boldsymbol y)=c$, not just the level $c=1$. The following theorem is the cubic analog of the fact that all solutions of the Pell equation are powers of a single one.

\begin{theorem}[Dirichlet's unit theorem {\cite[Chapter~I, (7.4) and (12.12)]{Neukirch}}]\label{adp:thm:dirichlet}
Let $\mathcal O$ be a multiplicative lattice. There is a Pell solution $\boldsymbol\varepsilon_0\in\mathcal O$ with $s(\boldsymbol\varepsilon_0)>1$ such that the Pell solutions of $\mathcal O$ are exactly the powers $\boldsymbol\varepsilon_0^{j}$, $j\in\Z$, taken with the product $\ast$.
\end{theorem}

Neukirch states this theorem in the language of number fields (see also \cite[Theorem~1.1]{ConradUnits}, which treats arbitrary orders directly). To translate, identify $\boldsymbol y\in\Q^3$ with the real number $s(\boldsymbol y)=y_0+y_1\theta_0+y_2\theta_0^2$ of the field $\Q(\theta_0)$. Then $\ast$ becomes multiplication, $N$ becomes the field norm, multiplicative lattices become orders, and Pell solutions become units of norm one. The field norm $N_{\Q(\theta_0)/\Q}(a)$ is the product of the three conjugates of $a$, one for each embedding of $\Q(\theta_0)$ into $\C$; in our coordinates this is $s(\boldsymbol y)|z(\boldsymbol y)|^2$. Since $\Q(\theta_0)\subseteq\R$ contains only the roots of unity $\pm1$, and $N(-\boldsymbol e_0)=-1$, the units of norm one form an infinite cyclic group.

\paragraph{The elementary descent as multiplication.}
For the family in Subsection~\ref{sec:exp}, fix an integer $t\ge2$, set $r=t^3+1$, and put
$\theta_0=\sqrt[3]{t^3+1}$ and $\mathcal O=\Z[\theta_0]$. Here $\mathcal O$
is the ring of integer linear combinations of $1,\theta_0,\theta_0^2$, an
order in the cubic field $\Q(\theta_0)$. We have
\[
 N(\boldsymbol y)=N_{\Q(\theta_0)/\Q}(y_0+\theta_0 y_1+\theta_0^2y_2),
 \qquad
 \varepsilon:=\theta_0^2+t\theta_0+t^2=(\theta_0-t)^{-1}.
\]
Thus $\varepsilon$ is a unit of norm one, and multiplication by
$\varepsilon$ is exactly the inverse map~\eqref{elem:eq:inverse}.
The choice $r-t^3=1$ gives both this integer inverse and preservation of
$N$ by the descent.

Artin's criterion gives the orbit description directly. The field has
one real embedding, and
$|\operatorname{disc}(\mathcal O)|=27(t^3+1)^2$.
For $t\ge2$, we have $1<\varepsilon<3(t+1)^2<9t^2$, whence
\[
 4\varepsilon^{3/2}+24<108t^3+24<27(t^3+1)^2.
\]
By \cite[Corollary~4.6]{ConradUnits}, $\varepsilon$ is a fundamental
unit of $\mathcal O$: every unit is $\pm\varepsilon^m$ for some
$m\in\Z$. A norm-one element is a unit, since its multiplication matrix
has integer entries and determinant one. Since the field norms of
$\varepsilon$ and $-1$ are $1$ and $-1$, respectively, every norm-one
element is $\varepsilon^m$.
For positive $y_0,y_1,y_2$, its real value $y_0+\theta_0 y_1+\theta_0^2y_2$ exceeds one,
so $m\ge1$. This is precisely the orbit description proved by descent
in Subsection~\ref{sec:exp}. The criterion applies to the order $\Z[\theta_0]$; no square-free
assumption on $t^3+1$, or identification of the full ring of integers,
is needed.

\paragraph{Bounds and congruences.}
We also need a bound on the size of a Pell solution that satisfies a congruence, and its action on lattice cosets. The congruence preserves the integer-coordinate condition after a rational change of variables; the size bound will control the length of a certificate.

\begin{lemma}[Pell solutions]\label{adp:lem:regulator}\label{oc:lem:unit-orbit}
Let $\mathcal O$ be a multiplicative lattice and $m\ge1$ an integer. Let $\sigma$ be the total encoding length of $h$ and of a basis of $\mathcal O$.
\begin{enumerate}[label=(\roman*)]
\item There is a Pell solution $\boldsymbol\varepsilon\in\mathcal O$ with
\[
 s(\boldsymbol\varepsilon)>1,\qquad \boldsymbol\varepsilon\equiv\boldsymbol e_0\pmod{m\mathcal O},\qquad \log s(\boldsymbol\varepsilon)\le m^3\,2^{\operatorname{poly}(\sigma)}.
\]
\item Let $\boldsymbol\varepsilon$ be as in (i), let $\mathcal M$ be a lattice of rank three with $\mathcal O\ast\mathcal M\subseteq\mathcal M$, and let $\boldsymbol\xi\in\Q^3$ with $m\boldsymbol\xi\in\mathcal M$. Then, for every $j\in\Z$, multiplication by $M(\boldsymbol\varepsilon)^j$ maps $\Gamma=\mathcal M-\boldsymbol\xi$ into itself and preserves $N$. It multiplies $s$ by $s(\boldsymbol\varepsilon)^j$ and $|z|$ by $s(\boldsymbol\varepsilon)^{-j/2}$.
\end{enumerate}
\end{lemma}

\begin{proof}
(i) We first bound $\log s(\boldsymbol\varepsilon_0)$, for the Pell solution $\boldsymbol\varepsilon_0$ of Theorem~\ref{adp:thm:dirichlet}. Let $c=\lceil2\log M_{\mathcal O}\rceil+1$. For $t=0,1,2,\dots$, apply Lemma~\ref{adp:lem:minkowski} with $(t_0,t_1)=(3ct,-3ct/2)$. This gives $\boldsymbol\gamma_t\in\mathcal O$ with $|N(\boldsymbol\gamma_t)|\le M_{\mathcal O}$ and $\bigl|\log|s(\boldsymbol\gamma_t)|-3ct\bigr|\le2\log M_{\mathcal O}$. By \eqref{adp:eq:index}, the lattices $\boldsymbol\gamma_t\ast\mathcal O$ have index at most $M_{\mathcal O}$ in $\mathcal O$. A sublattice of $\mathcal O$ of index $d$ contains $d\mathcal O$ and is generated by three vectors, so it is determined by their residues modulo $d\mathcal O$. Hence $\mathcal O$ has at most $d^9$ sublattices of index $d$, and at most $n_0=(\lceil M_{\mathcal O}\rceil+1)^{10}$ sublattices of index at most $M_{\mathcal O}$. By pigeonhole, $\boldsymbol\gamma_t\ast\mathcal O=\boldsymbol\gamma_{t'}\ast\mathcal O$ for some $0\le t<t'\le n_0$. Then $\boldsymbol u=\boldsymbol\gamma_{t'}\ast\boldsymbol\gamma_t^{-1}$ and $\boldsymbol u^{-1}$ lie in $\mathcal O$, so $N(\boldsymbol u)$ and $N(\boldsymbol u)^{-1}$ are integers. Hence $N(\boldsymbol u)=\pm1$, and $\pm\boldsymbol u$ is a Pell solution. Moreover, $\bigl|\log|s(\boldsymbol u)|-3c(t'-t)\bigr|\le4\log M_{\mathcal O}<3c(t'-t)$. By Theorem~\ref{adp:thm:dirichlet}, $\pm\boldsymbol u=\boldsymbol\varepsilon_0^j$ with $j\ne0$, and $\log s(\boldsymbol\varepsilon_0)\le|\log|s(\boldsymbol u)||\le3cn_0+4\log M_{\mathcal O}=2^{\operatorname{poly}(\sigma)}$ by Lemma~\ref{adp:lem:minkowski}.

Next, a power of $\boldsymbol\varepsilon_0$ satisfies the congruence. The quotient ring $\mathcal O/m\mathcal O$, consisting of the cosets modulo $m\mathcal O$ with multiplication induced by $\ast$, has $m^3$ elements. The class of $\boldsymbol\varepsilon_0$ is invertible in it, because $\boldsymbol\varepsilon_0^{-1}=\boldsymbol\varepsilon_0^\#\in\mathcal O$ by \eqref{adp:eq:adjugate}. Hence $\boldsymbol\varepsilon=\boldsymbol\varepsilon_0^e\equiv\boldsymbol e_0\pmod{m\mathcal O}$ for some $1\le e\le m^3$, and $\boldsymbol\varepsilon$ has the required properties.

(ii) For $\boldsymbol\beta\in\mathcal M$, we have $M(\boldsymbol\varepsilon)^j(\boldsymbol\beta-\boldsymbol\xi)=\bigl(M(\boldsymbol\varepsilon)^j\boldsymbol\beta-(\boldsymbol\varepsilon^j-\boldsymbol e_0)\ast\boldsymbol\xi\bigr)-\boldsymbol\xi$. Here $M(\boldsymbol\varepsilon)^j\boldsymbol\beta\in\mathcal M$. Moreover, $\boldsymbol\varepsilon^j-\boldsymbol e_0\in m\mathcal O$ for every $j\in\Z$. Indeed, $\boldsymbol\varepsilon^{-1}=\boldsymbol\varepsilon^\#\in\mathcal O$ by \eqref{adp:eq:adjugate}, so $\boldsymbol\alpha=\boldsymbol\varepsilon^{\pm1}$ satisfies $\boldsymbol\alpha\in\mathcal O$ and $\boldsymbol\alpha-\boldsymbol e_0\in m\mathcal O$ (for $\boldsymbol\alpha=\boldsymbol\varepsilon^{-1}$, since $\boldsymbol\varepsilon^{-1}-\boldsymbol e_0=\boldsymbol\varepsilon^{-1}\ast(\boldsymbol e_0-\boldsymbol\varepsilon)$), and $\boldsymbol\alpha^n-\boldsymbol e_0=(\boldsymbol\alpha-\boldsymbol e_0)\ast(\boldsymbol\alpha^{n-1}+\dots+\boldsymbol e_0)\in m\mathcal O$ for $n\ge1$. Since also $m\boldsymbol\xi\in\mathcal M$, we get $(\boldsymbol\varepsilon^j-\boldsymbol e_0)\ast\boldsymbol\xi\in\mathcal O\ast\mathcal M\subseteq\mathcal M$. The remaining claims follow from Lemma~\ref{adp:lem:basic}(ii), since $|z(\boldsymbol\varepsilon)|^2=1/s(\boldsymbol\varepsilon)$.
\end{proof}

The next lemma proves the general orbit property illustrated by Figure~\ref{fig:pellorbit}: powers of a Pell solution move every point of positive norm into any cone around the zero direction, without changing the objective value.

\begin{lemma}[Pell orbits]\label{adp:lem:orbit}
Let $f(\boldsymbol x)=c_N N(C\boldsymbol x-\boldsymbol\xi)+c_0$ be a cubic Pell form in rational coordinates with zero direction $\boldsymbol d^\star$, and let $\Gamma=C\Z^3-\boldsymbol\xi$. Let $\boldsymbol\eta\in\Gamma$ with $s(\boldsymbol\eta)>0$. Then there are vectors $\boldsymbol\eta_j\in\Gamma$, $j\ge0$, with $N(\boldsymbol\eta_j)=N(\boldsymbol\eta)$, $s(\boldsymbol\eta_j)\to\infty$ and $z(\boldsymbol\eta_j)\to0$. The points $\boldsymbol x_j=C^{-1}(\boldsymbol\eta_j+\boldsymbol\xi)$ are integer vectors with $f(\boldsymbol x_j)=c_N N(\boldsymbol\eta)+c_0$. If $P\subseteq\R^3$ is a nonempty polyhedron with $\boldsymbol d^\star\in\intr\rec(P)$, then $\boldsymbol x_j\in P$ for all large $j$.
\end{lemma}

\begin{proof}
We first construct the vectors $\boldsymbol\eta_j$. Let $\mathcal M=C\Z^3$, so that $\Gamma=\mathcal M-\boldsymbol\xi$. The lattice $\mathcal M\ast\mathcal M$ is generated by finitely many rational vectors, so there is an integer $q_0\ge1$ with $q_0(\mathcal M\ast\mathcal M)\subseteq\mathcal M$. By Lemma~\ref{adp:lem:multlattice}(iii), $\mathcal O=\Z\boldsymbol e_0+q_0\mathcal M$ is a multiplicative lattice with $\mathcal O\ast\mathcal M\subseteq\mathcal M$. Let $m\ge1$ be an integer with $m\boldsymbol\xi\in\mathcal M$, let $\boldsymbol\varepsilon$ be the Pell solution of Lemma~\ref{adp:lem:regulator}(i) for $\mathcal O$ and $m$, and put $\boldsymbol\eta_j=M(\boldsymbol\varepsilon)^j\boldsymbol\eta$. By Lemma~\ref{adp:lem:regulator}(ii), $\boldsymbol\eta_j\in\Gamma$, $N(\boldsymbol\eta_j)=N(\boldsymbol\eta)$, $s(\boldsymbol\eta_j)=s(\boldsymbol\varepsilon)^js(\boldsymbol\eta)$ and $|z(\boldsymbol\eta_j)|=s(\boldsymbol\varepsilon)^{-j/2}|z(\boldsymbol\eta)|$. Since $s(\boldsymbol\varepsilon)>1$, we get $s(\boldsymbol\eta_j)\to\infty$ and $z(\boldsymbol\eta_j)\to0$. Moreover, $\boldsymbol x_j\in C^{-1}\mathcal M=\Z^3$ and $f(\boldsymbol x_j)=c_N N(\boldsymbol\eta_j)+c_0=c_N N(\boldsymbol\eta)+c_0$.

It remains to show that $\boldsymbol x_j\in P$ for all large $j$. Write
\[
 \boldsymbol x_j=C^{-1}\boldsymbol\xi+s(\boldsymbol\eta_j)\,\boldsymbol d^\star+\boldsymbol r_j,\qquad \boldsymbol r_j=C^{-1}\bigl(\boldsymbol\eta_j-s(\boldsymbol\eta_j)\boldsymbol y^\star\bigr).
\]
By Lemma~\ref{adp:lem:basic}(iv), the vector $\boldsymbol\eta_j-s(\boldsymbol\eta_j)\boldsymbol y^\star$ has $s=0$ and $z=z(\boldsymbol\eta_j)\to0$. Since $\boldsymbol y\mapsto(s(\boldsymbol y),z(\boldsymbol y))$ is a linear bijection by Lemma~\ref{adp:lem:basic}(ii), we get $\boldsymbol r_j\to0$. Write $P=\{\boldsymbol x:A\boldsymbol x\le\boldsymbol b\}$. Then $\rec(P)=\{\boldsymbol d:A\boldsymbol d\le\boldsymbol0\}$, and $A_i\boldsymbol d^\star<0$ for every nonzero row $A_i$ of $A$, since $\boldsymbol d^\star$ is an interior point of $\rec(P)$. Hence $A_i\boldsymbol x_j\to-\infty$ for every nonzero row. The zero rows give $0\le b_i$, since $P\ne\varnothing$. So $\boldsymbol x_j\in P$ for all large $j$.
\end{proof}

\section{Hardness of approximation in dimension three}\label{sec:optimization-three}

This section proves part~(ii) of Theorem~\ref{thm:optimization}, using the arithmetic tools of Section~\ref{adp:sec:prelim}. The reduction passes through three problems. It starts from positive 1-in-3-SAT, which is NP-complete \cite{Schaefer}. The second problem asks whether the orbit $T^m\boldsymbol e_0$, $m\in\Z$, of a companion matrix $T$ meets a prescribed lattice coset. The third is the cubic minimization problem~\eqref{eq:hardness-optimization} in three integer variables. Its objective is the cubic Pell form of the same matrix $T$, and its feasible points correspond to the nonnegative vectors of the coset. For the instances produced by the reduction, its minimum is one exactly when the orbit meets the coset. We state the first two problems here. Subsection~\ref{adp:sec:nphard} sets up the third, states the reduction, and derives Theorem~\ref{thm:optimization}(ii) from it; the remaining subsections prove the reduction.

\begin{center}
\setlength{\fboxsep}{8pt}
\fbox{\begin{minipage}{\dimexpr\linewidth-2\fboxsep-2\fboxrule\relax}
\textbf{Positive 1-in-3-SAT}\par\smallskip
\emph{Input:} A formula $\psi$ with variables $1,\dots,n_v$ and clauses $C=(i_1,i_2,i_3)$, each containing three distinct, unnegated variables.

\noindent\emph{Question:} Is there a truth assignment $\boldsymbol\chi\in\{0,1\}^{n_v}$ with exactly one true variable in every clause, that is,
\[
 \chi_{i_1}+\chi_{i_2}+\chi_{i_3}=1
 \qquad\text{for every clause }C=(i_1,i_2,i_3)?
\]
\end{minipage}}
\end{center}

\begin{center}
\setlength{\fboxsep}{8pt}
\fbox{\begin{minipage}{\dimexpr\linewidth-2\fboxsep-2\fboxrule\relax}
\textbf{Pell orbit congruence problem}\par\smallskip
\emph{Input:} Integers $a\ge4$ and $b\ge0$ with $b^2\le a$, a vector $\boldsymbol y_0\in\Z^3$, and a matrix $V\in\Z^{3\times3}$ with $\det V\ne0$. Set $\Lambda:=V\Z^3$, and let $T$ be the companion matrix of $\lambda^3-a\lambda^2-b\lambda-1$.

\noindent\emph{Question:} Does the orbit of $\boldsymbol e_0=(1,0,0)$ meet the lattice coset $\boldsymbol y_0+\Lambda$? Equivalently, does there exist $m\in\Z$ such that
\[
 T^m\boldsymbol e_0\in\boldsymbol y_0+\Lambda?
\]
\end{minipage}}
\end{center}

% Part of repository-root main.tex. Stable labels are shared across these files.
\subsection{The cubic Pell family and the quantitative reduction}\label{adp:sec:nphard}

We now prove Theorem~\ref{thm:optimization}(ii) using the quantitative reduction in Lemma~\ref{adp:thm:nphard}. We first specify the cubic Pell family and the optimization problem used in the reduction.

We reduce from positive 1-in-3-SAT, as formulated at the start of this section, and may assume that there is at least one clause. We write $|\psi|$ for the encoding length of $\psi$.

\paragraph{The two-parameter cubic Pell family.}
We use the following \emph{two-parameter cubic Pell family}. The difficulty will come from requiring a solution to belong to a prescribed lattice coset. For integers $a\ge4$ and $b\ge0$ with $b^2\le a$, let $h_{a,b}(\lambda):=\lambda^3-a\lambda^2-b\lambda-1$ and $N_{a,b}:=N_{h_{a,b}}$. For fixed $a,b$, we abbreviate these to $h$ and $N$, and let $T$ be the companion matrix of $h$. By Lemma~\ref{adp:lem:unit}(i), $h$ is irreducible with negative discriminant, and
\[
 T=\begin{pmatrix}0&0&1\\1&0&b\\0&1&a\end{pmatrix}.
\]
Here $N=N_h$ is associated with this choice of $h$, so it differs from the form associated with $\lambda^3-r$ in Section~\ref{sec:pell-long}. The corresponding family of cubic Pell equations is
\begin{equation}\label{eq:pell-hardness}
 N_{a,b}(\boldsymbol y)=\det(y_0I+y_1T+y_2T^2)=1,\qquad \boldsymbol y\in\Z^3,
 \quad h=h_{a,b}.
\end{equation}
Its solution orbits allow the reduction to encode truth assignments
through congruences on the exponent. In this family the orbit is
 generated by $T$ itself; in the descent family the outward map is
$(T-tI)^{-1}$.

Since $\det T=1$ and $M(T^m\boldsymbol e_0)=T^m$, the integer vectors $T^m\boldsymbol e_0$ satisfy $N(T^m\boldsymbol e_0)=1$ for all $m\in\Z$. Since $T$ has nonnegative entries, $T^m\boldsymbol e_0\in\Z^3_+$ for $m\ge0$. For $(a,b)=(4,0)$,
\[
 T\boldsymbol e_0=(0,1,0),\quad T^3\boldsymbol e_0=(1,0,4),\quad T^4\boldsymbol e_0=(4,1,16),\quad T^6\boldsymbol e_0=(65,16,264),\ \dots
\]
These vectors grow like $\theta_0^m$, where $\theta_0\approx4.06$ is the real eigenvalue of $T$. Allowing all integer exponents $m\in\Z$, the vectors $T^m\boldsymbol e_0$ are exactly the integer solutions of $N(\boldsymbol y)=1$, by Lemma~\ref{adp:lem:unit}(ii).

The geometry of these solutions is the same as in the elementary descent construction. Multiplication by $T$ acts by $(s,z)\mapsto(\theta_0s,\theta_1z)$, and $|\theta_1|^2=1/\theta_0$. So multiplication by $T$ expands $s$, contracts $|z|$, and preserves $N=s|z|^2$. Thus the orbit of every point with $N>0$ approaches the zero direction $\boldsymbol y^\star$ (Figure~\ref{fig:pellorbit}). In this example $\boldsymbol y^\star>\boldsymbol0$, and $s>0$ on $\R^3_+\setminus\{\boldsymbol0\}$ (Lemma~\ref{adp:lem:unit}(iii)).

This is the same expansion and contraction shown in Figure~\ref{fig:elementary-descent}: $T$ plays the role of the outward map $U^{-1}$. For the descent family, the sum-of-squares identity~\eqref{elem:eq:factorization} gives $\rho(\boldsymbol y)=\sqrt2\,|z(\boldsymbol y)|$, so the two descriptions differ only by a constant vertical scale. The families and their step sizes differ, but both preserve $N$ while approaching the zero ray. In particular, every cone containing the zero direction in its interior eventually contains the orbit; Lemma~\ref{adp:lem:orbit} proves the version needed for the feasible polyhedron.

\paragraph{The optimization problem.}
For $h=h_{a,b}$ and $N=N_{a,b}$ as above, given $\boldsymbol y_0\in\Z^3_+$ and $V\in\Z^{3\times3}$ with $\det V\ne0$, consider
\begin{equation}\label{eq:hardness-optimization}
 \begin{aligned}
  \min_{\boldsymbol u\in\Z^3}\quad
    &f(\boldsymbol u):=N_{a,b}(\boldsymbol y_0+V\boldsymbol u)\\
  \text{subject to}\quad
    &\boldsymbol y_0+V\boldsymbol u\ge\boldsymbol0.
 \end{aligned}
\end{equation}
Write $P:=\{\boldsymbol u\in\R^3:\boldsymbol y_0+V\boldsymbol u\ge\boldsymbol0\}$ and write $v^*$ for the optimal value when a finite minimum exists. The integer variables enforce membership in the lattice coset $\boldsymbol y_0+V\Z^3$, and the inequalities impose nonnegativity.

\begin{lemma}[Quantitative reduction]\label{adp:thm:nphard}
Given a positive 1-in-3-SAT formula $\psi$ and an integer $k\ge1$ in unary, a deterministic polynomial-time algorithm constructs data $a,b,\boldsymbol y_0,V$ for~\eqref{eq:hardness-optimization} such that:
\begin{enumerate}[label=(\roman*)]
\item $\boldsymbol 0\in P$ and $f(\boldsymbol{u})\ge1$ for all $\boldsymbol{u}\in P\cap\Z^3$;
\item if $\psi$ is satisfiable, then $v^*=1$;
\item if $\psi$ is not satisfiable, then $v^*\ge5^k+1$;
\item $f$ and $P$ have encoding length at most $K_0k+\Phi_0(|\psi|)$, where $K_0$ is an absolute constant and $\Phi_0$ is a polynomial.
\end{enumerate}
\end{lemma}

\begin{proof}[Proof of Theorem~\ref{thm:optimization}(ii)]
By Lemma~\ref{adp:thm:nphard}(iv), $\varphi\le K_0k+\Phi_0(|\psi|)$ for an absolute constant $K_0$ and a polynomial $\Phi_0$. Fix $c>0$ with $c(K_0+1)<\log_25$, and take $k=\max\{1,\Phi_0(|\psi|)\}$. Then $2^{c\cdot\varphi}<5^k$. By Lemma~\ref{adp:thm:nphard}, the optimal value is $1$ if $\psi$ is satisfiable, and at least $5^k+1>2^{c\cdot\varphi}$ otherwise. The objective and constraints have integer coefficients by construction. This proves the first claim. An approximation $\widehat v$ within the factor $2^{c\cdot\varphi}$ distinguishes the two cases, because $\widehat v\le2^{c\cdot\varphi}$ in the first case and $\widehat v\ge5^k+1$ in the second. A two-sided estimate $2^{-c\cdot\varphi}v^*\le\widehat v\le2^{c\cdot\varphi}v^*$ is excluded in the same way after decreasing $c$.
\end{proof}

\paragraph{Connecting the three problems.}
The reduction proceeds from positive 1-in-3-SAT to the Pell orbit congruence problem and then to~\eqref{eq:hardness-optimization}. The exponent $m$ encodes a truth assignment through its residues modulo one prime per variable; congruences on $T^m\boldsymbol e_0$ test the clauses and specify a lattice coset. Theorem~\ref{adp:thm:orbitcong} establishes this first step. For the chosen family, the integer points with $N_h(\boldsymbol y)=1$ are exactly the orbit points $T^m\boldsymbol e_0$ (Lemma~\ref{adp:lem:unit}). Thus the second step turns orbit membership into the question whether the minimum is one. The proof of Lemma~\ref{adp:thm:nphard} handles nonnegativity and uses an additional congruence modulo $5^k$ to obtain the gap.

Encoding an assignment by the residues of an exponent modulo distinct primes, and testing it with roots of unity, goes back to Plaisted's NP-hardness results for sparse polynomials \cite{Plaisted77}.

\begin{remark}[Comparison with classical encodings]
Over bounded polyhedra, cubic minimization is polynomial in fixed dimension \cite[Theorem~1.2]{AHHidden}. So, unless $\mathrm P=\mathrm{NP}$, hard instances must have unbounded feasible regions. Classical encodings, such as the quadratic congruences with a size bound of Manders and Adleman \cite{MandersAdleman}, rely on bounds on the variables, which multiplication by Pell solutions erases. Here the exponent $m$ of a Pell solution carries the assignment instead, much as in NP-hardness results for linear recurrences \cite{Plaisted84,BlondelPortier,AkshayEtAl}.
\end{remark}

\subsection{Properties of the two-parameter cubic Pell family}\label{adp:sec:cubics}

The following lemma collects the properties of the two-parameter cubic Pell family~\eqref{eq:pell-hardness} needed for the reduction. Part~(ii), that the only integer vectors with $N(\boldsymbol x)=1$ are the vectors $T^m\boldsymbol e_0$, gives the converse direction of the reduction.

\begin{lemma}[Properties of the two-parameter family]\label{adp:lem:unit}
Let $a,b$ be integers with $a\ge4$, $b\ge0$ and $b^2\le a$. Let $h=h_{a,b}$, let $T$ be its companion matrix, and let $N=N_{a,b}$. Then:
\begin{enumerate}[label=(\roman*)]
\item $h$ is irreducible with negative discriminant, and its real root $\theta_0$ lies in $(a,a+1)$;
\item every $\boldsymbol x\in\Z^3$ with $N(\boldsymbol x)=1$ is of the form $T^m\boldsymbol e_0$ with $m\in\Z$;
\item $\boldsymbol y^\star>\boldsymbol0$, and $s(\boldsymbol y)>0$ for every $\boldsymbol y\in\R^3_+\setminus\{\boldsymbol0\}$.
\end{enumerate}
\end{lemma}

\begin{proof}
(i) A rational root of $h$ would be $\pm1$, but $h(1)=-a-b\ne0$ and $h(-1)=-2-a+b\ne0$. By the formula for the discriminant of a cubic \cite[Section~22.3]{StewartGalois}, $\operatorname{disc}h=a^2b^2+4b^3-4a^3-27-18ab$. Since $a^2b^2\le a^3$ and $4b^3\le4a^{3/2}$, the discriminant is at most $-3a^3+4a^{3/2}-27<0$, and its absolute value is at least $3a^3-4a^{3/2}$. Finally, $h(a)=-ab-1<0<h(a+1)$.

(ii) Since $T$ is an integer matrix, $\Z^3$ is a multiplicative lattice, and the vectors $\boldsymbol x\in\Z^3$ with $N(\boldsymbol x)=1$ are its Pell solutions. By Dirichlet's unit theorem (Theorem~\ref{adp:thm:dirichlet}), they are the powers of a Pell solution $\boldsymbol\varepsilon_0$ with $s(\boldsymbol\varepsilon_0)>1$. The vector $T\boldsymbol e_0$ is a Pell solution with $s(T\boldsymbol e_0)=\theta_0>1$. So $T=M(T\boldsymbol e_0)=M(\boldsymbol\varepsilon_0)^j$ for some $j\ge1$, and it remains to show that $j=1$. By (i),
\[
 4\theta_0^{3/2}+24<4(a+1)^{3/2}+24<3a^3-4a^{3/2}\le|\operatorname{disc}h|\qquad(a\ge4).
\]
By Conrad's form of Artin's criterion \cite[Corollary~4.6]{ConradUnits}, a Pell solution $\boldsymbol u$ with $s(\boldsymbol u)>1$ and $4s(\boldsymbol u)^{3/2}+24<|\operatorname{disc}h|$ is not a proper power of another Pell solution, that is, $\boldsymbol u\ne\boldsymbol v^j$ for all Pell solutions $\boldsymbol v$ and all integers $j$ with $|j|\ge2$. (Conrad states the criterion for the order $\Z[\theta_0]$, which corresponds to $\Z^3$ under the identification after Theorem~\ref{adp:thm:dirichlet}, and whose discriminant is $\operatorname{disc}h$.) Hence $j=1$, and the Pell solutions are the vectors $T^m\boldsymbol e_0$.

(iii) As shown in the proof of Lemma~\ref{adp:lem:basic}(iv), $h'(\theta_0)=|\theta_0-\theta_1|^2>0$. By the definition of $\boldsymbol y^\star$, the vector $h'(\theta_0)\boldsymbol y^\star$ equals $(\theta_0^2-a\theta_0-b,\ \theta_0-a,\ 1)$. Since $h(\theta_0)=0$, we have $\theta_0^2-a\theta_0-b=1/\theta_0$, and $\theta_0>a\ge4$ by (i). So all three entries are positive. Finally, $s(\boldsymbol y)=y_0+y_1\theta_0+y_2\theta_0^2>0$ for $\boldsymbol y\in\R^3_+\setminus\{\boldsymbol0\}$, since $\theta_0>0$.
\end{proof}

For a prime $\ell$, we write $\F_\ell=\Z/\ell\Z$ for the field with $\ell$ elements and $\F_\ell^\times=\F_\ell\setminus\{0\}$ for its multiplicative group. The \emph{order} of $\zeta\in\F_\ell^\times$ is the least positive integer $q$ such that $\zeta^q=1$. Similarly, the order of an invertible matrix $T$ modulo an integer $a\ge2$ is the least positive integer $q$ such that $T^q\equiv I\pmod a$. For every divisor $d$ of $\ell-1$, the group $\F_\ell^\times$ contains elements of order $d$ \cite[Theorem~110]{HardyWright}. The reduction reads $T^m\boldsymbol e_0$ modulo several primes and modulo a power of $5$, using the following lemma.

\begin{lemma}[Reading $T^m\boldsymbol e_0$]\label{adp:lem:reading}
Let $h(\lambda)=\lambda^3-a\lambda^2-b\lambda-1$ with $a,b\in\Z$, let $T$ be its companion matrix, and let $m\in\Z$.
\begin{enumerate}[label=(\roman*)]
\item Let $\ell$ be a prime, and let $\vartheta_1,\vartheta_2,\vartheta_3\in\F_\ell$ with $h(\lambda)\equiv(\lambda-\vartheta_1)(\lambda-\vartheta_2)(\lambda-\vartheta_3)\pmod\ell$. Then $(1,\vartheta_j,\vartheta_j^2)\,T^m\boldsymbol e_0\equiv\vartheta_j^m\pmod\ell$ for $j=1,2,3$.
\item Suppose that $h(\lambda)\equiv(\lambda-1)^3\pmod5$, and let $k\ge1$. Then the order of $T$ modulo $5^k$ is a power $5^{k'}$ of $5$, and $T^m\boldsymbol e_0\equiv\boldsymbol e_0\pmod{5^k}$ if and only if $5^{k'}\mid m$.
\item Let $p$ be an odd prime with $h(\lambda)\equiv(\lambda-1)^3\pmod p$. Then the last coordinate of $T^m\boldsymbol e_0$ is congruent to $m(m-1)/2$ modulo $p$. In particular, it is divisible by $p$ if and only if $m\bmod p\in\{0,1\}$.
\end{enumerate}
\end{lemma}

\begin{proof}
(i) Let $\boldsymbol v_j=(1,\vartheta_j,\vartheta_j^2)$. The companion-matrix identity in the proof of Lemma~\ref{adp:lem:basic}(ii) holds over $\F_\ell$ as well: since $h(\vartheta_j)\equiv0$, we have $\boldsymbol v_jT\equiv\vartheta_j\boldsymbol v_j\pmod\ell$. Comparing constant terms gives $\vartheta_1\vartheta_2\vartheta_3\equiv1$, so $\vartheta_j\ne0$. Since moreover $\det T=1$, we get $\boldsymbol v_jT^m\equiv\vartheta_j^m\boldsymbol v_j$ for all $m\in\Z$, and $\boldsymbol v_jT^m\boldsymbol e_0\equiv\vartheta_j^m\boldsymbol v_j\boldsymbol e_0=\vartheta_j^m$.

(ii) Since $h\equiv(\lambda-1)^3\pmod5$, the Cayley--Hamilton theorem gives $(T-I)^3\equiv0\pmod5$. So $T^5=(I+(T-I))^5\equiv I\pmod5$, as $5$ divides $\binom51$ and $\binom52$. If $A\equiv I\pmod{5^i}$ with $i\ge1$, then $A^5\equiv I\pmod{5^{i+1}}$ by the binomial theorem. By induction, $T^{5^k}\equiv I\pmod{5^k}$. So the order of $T$ modulo $5^k$ divides $5^k$, and it is a power $5^{k'}$ of $5$. Since $T^m=M(T^m\boldsymbol e_0)$, we have $T^m\boldsymbol e_0\equiv\boldsymbol e_0\pmod{5^k}$ if and only if $T^m\equiv I\pmod{5^k}$, that is, if and only if $5^{k'}\mid m$.

(iii) By the polynomial reduction in Lemma~\ref{adp:lem:basic}(i), the coordinates of $T^m\boldsymbol e_0$, for $m\ge0$, are the coefficients of the remainder of $\lambda^m$ modulo $h$, by increasing degree. Modulo $p$, we have $h\equiv(\lambda-1)^3$, and the binomial theorem gives $\lambda^m\equiv1+m(\lambda-1)+\binom m2(\lambda-1)^2$ modulo $(\lambda-1)^3$. The coefficient of $\lambda^2$ in this remainder is $\binom m2=m(m-1)/2$. Both sides of the claim depend only on $m\bmod p$: the right side since $p$ is odd, and the left side since $(T-I)^3\equiv0\pmod p$ by the Cayley--Hamilton theorem, so that $T^p=(I+(T-I))^p\equiv I\pmod p$, as $p$ divides $p$ and $\binom p2$. So the claim holds for all $m\in\Z$. Finally, $m(m-1)/2\equiv0\pmod p$ if and only if $m\equiv0$ or $m\equiv1\pmod p$.
\end{proof}

\subsection{Pell orbit congruences}\label{adp:sec:orbitcong}

The following theorem establishes the complexity of the Pell orbit congruence problem formulated at the start of this section.

\begin{theorem}[Pell orbit congruences]\label{adp:thm:orbitcong}
The Pell orbit congruence problem is NP-complete. Moreover, there is a deterministic polynomial-time algorithm that, given a positive 1-in-3-SAT formula $\psi$ and an integer $k\ge1$ in unary, outputs an instance that is a yes-instance if and only if $\psi$ is satisfiable. This instance satisfies $\boldsymbol y_0\ge\boldsymbol0$ and $\boldsymbol y_0+\Lambda\subseteq\boldsymbol e_0+5^k\Z^3$, and has encoding length at most $K_0k+\Phi_0(|\psi|)$, where $K_0$ is an absolute constant and $\Phi_0$ is a polynomial.
\end{theorem}

For the hardness, each variable gets its own prime, and each clause is tested modulo one further prime by the following lemma. The elements $\vartheta_1,\vartheta_2,\vartheta_3$ of the lemma are chosen so that, once the values of the variables are restricted to $0$ and $1$, the test becomes a quadratic equation in a single root of unity, with prescribed roots.

\begin{lemma}[Clause test]\label{adp:lem:clausetest}
Let $q_1,q_2,q_3$ be distinct primes, let $\ell$ be a prime, and let $\zeta_1,\zeta_2,\zeta_3\in\F_\ell$ have orders $q_1,q_2,q_3$. Put
\[
 \vartheta_1=\zeta_1\zeta_2,\qquad\vartheta_2=\zeta_3,\qquad\vartheta_3=(\zeta_1\zeta_2\zeta_3)^{-1},
\]
and let $\gamma_0,\gamma_2\in\F_\ell$ be the solution of $\gamma_0-\gamma_2=\zeta_1+\zeta_2$ and $\gamma_0-\gamma_2\zeta_3=1+\zeta_1\zeta_2\zeta_3^{-1}$. Let $m\in\Z$ with $m\bmod q_j\in\{0,1\}$ for $j=1,2,3$. Then
\begin{equation}\label{adp:eq:clausetest}
 \vartheta_1^m+\gamma_2\vartheta_2^m+\zeta_1\zeta_2\,\vartheta_3^m=\gamma_0
\end{equation}
if and only if exactly one of $m\bmod q_1$, $m\bmod q_2$ and $m\bmod q_3$ equals $1$.
\end{lemma}

\begin{proof}
The system for $\gamma_0,\gamma_2$ has a unique solution, because $\zeta_3\ne1$. Let $\chi_j=m\bmod q_j$. Since $\zeta_j$ has order $q_j$, we have $\zeta_j^m=\zeta_j^{\chi_j}$. Put $\omega=(\zeta_1\zeta_2)^m=\zeta_1^{\chi_1}\zeta_2^{\chi_2}$ and $r=\zeta_3^m=\zeta_3^{\chi_3}$. Then $\vartheta_3^m=(\omega r)^{-1}$, and multiplying \eqref{adp:eq:clausetest} by $\omega$ gives
\[
 \omega^2-(\gamma_0-\gamma_2r)\,\omega+\zeta_1\zeta_2r^{-1}=0 .
\]
If $\chi_3=0$, then $r=1$, and this equation reads $(\omega-\zeta_1)(\omega-\zeta_2)=0$. If $\chi_3=1$, then $r=\zeta_3$, and it reads $(\omega-1)(\omega-\zeta_1\zeta_2\zeta_3^{-1})=0$. The four possible values $1,\zeta_1,\zeta_2,\zeta_1\zeta_2$ of $\omega$ are pairwise distinct and lie in the subgroup of order $q_1q_2$ generated by $\zeta_1$ and $\zeta_2$, which does not contain $\zeta_1\zeta_2\zeta_3^{-1}$, since the order of $\zeta_3$ is coprime to $q_1q_2$. Hence, for $\chi_3=0$, \eqref{adp:eq:clausetest} holds if and only if $\omega\in\{\zeta_1,\zeta_2\}$, that is, $(\chi_1,\chi_2)\in\{(1,0),(0,1)\}$. For $\chi_3=1$, it holds if and only if $\omega=1$, that is, $\chi_1=\chi_2=0$.
\end{proof}

The primes for the clauses come from Linnik's theorem on primes in arithmetic progressions \cite[Chapter~18]{IK}.

\begin{lemma}[Clause primes]\label{adp:lem:findprimes}
Given integers $Q\ge2$ and $r\ge1$, one can find, in time polynomial in $Q$ and $r$, distinct primes $\ell_1,\dots,\ell_r\equiv1\pmod Q$, each of size $(Qr)^{O(1)}$.
\end{lemma}

\begin{proof}
Choose a prime $p_*>Q+r+1$ of size polynomial in $Q+r$, so that $p_*\nmid Q$. For each $j=1,\ldots,p_*-1$, the conditions $\ell\equiv1\pmod Q$ and $\ell\equiv j\pmod{p_*}$ define a residue class modulo $Qp_*$ of integers coprime to $Qp_*$. Linnik's theorem \cite[Chapter~18]{IK} supplies, in each class, a prime of size $(Qp_*)^{O(1)}$. These primes are distinct, so more than $r$ primes $\ell\equiv1\pmod Q$ lie below a bound polynomial in $Q$ and $r$. Scanning the progression $1+Q,1+2Q,\dots$ and testing each number for primality by trial division finds the first $r$ of them in polynomial time. The algorithm does not need to know the constants in Linnik's theorem.
\end{proof}

\begin{proof}[Proof of Theorem~\ref{adp:thm:orbitcong}]
\emph{Membership in NP.} We first show that the problem is in NP. Let $q_\Lambda=|\det V|$, so that $q_\Lambda\Z^3\subseteq\Lambda$, and whether $T^m\boldsymbol e_0\in\boldsymbol y_0+\Lambda$ depends only on $T^m\boldsymbol e_0$ modulo $q_\Lambda$. Since $\det T=1$, the residues of $T^m$ modulo $q_\Lambda$ are periodic in $m$, with a period that divides the order of the group of invertible $3\times3$ matrices modulo $q_\Lambda$, which is at most $q_\Lambda^9$. So a yes-instance has a certificate $0\le m<q_\Lambda^9$, of polynomial encoding length. The verifier computes a residue representative $\boldsymbol r\equiv T^m\boldsymbol e_0\pmod{q_\Lambda}$ by repeated squaring and tests whether $V^{-1}(\boldsymbol r-\boldsymbol y_0)$ is integral. This is equivalent to the required membership test because $q_\Lambda\Z^3\subseteq\Lambda$; the full vector $T^m\boldsymbol e_0$ is never expanded.

\emph{Choosing the primes.} We now show NP-hardness, and first choose the primes and the elements of Lemma~\ref{adp:lem:clausetest}. Let $\psi$ have variables $1,\dots,n_v$ and clauses $C_1,\dots,C_{n_c}$, and let $q_1<\dots<q_{n_v}$ be the first $n_v$ primes larger than $5$. A truth assignment $\boldsymbol\chi\in\{0,1\}^{n_v}$ is encoded by any integer $m$ with $m\equiv\chi_i\pmod{q_i}$ for all $i$. For a clause $C=(i_1,i_2,i_3)$, let $Q_C=q_{i_1}q_{i_2}q_{i_3}$. By Lemma~\ref{adp:lem:findprimes} with $Q=Q_C$ and $r=n_c+n_v$, choose for each clause a prime $\ell_C\equiv1\pmod{Q_C}$ that differs from $q_1,\dots,q_{n_v}$ and from the primes chosen for earlier clauses. This is possible, because at most $n_v+n_c-1$ of the $n_c+n_v$ primes are excluded. Since $\ell_C>Q_C>5$, also $\ell_C\ne5$. Since $Q_C$ divides $\ell_C-1$, the group $\F_{\ell_C}^\times$ contains elements $\zeta_{C,1},\zeta_{C,2},\zeta_{C,3}$ of orders $q_{i_1},q_{i_2},q_{i_3}$. They are found by brute force, since $\ell_C$ has polynomial size. Let $\vartheta_{C,1},\vartheta_{C,2},\vartheta_{C,3}$ and $\gamma_{C,0},\gamma_{C,2}$ be the elements of Lemma~\ref{adp:lem:clausetest} for these $\zeta_{C,j}$. The $\vartheta_{C,j}$ are pairwise distinct, because their orders $q_{i_1}q_{i_2}$, $q_{i_3}$ and $Q_C$ are distinct, and their product is $1$.

\emph{Choosing the cubic.} Next, we choose the cubic. Let $\Pi=5\prod_iq_i\prod_C\ell_C$. By the Chinese remainder theorem, choose $a_0,b_0\in[0,\Pi)$ with
\[
 \lambda^3-a_0\lambda^2-b_0\lambda-1\equiv\begin{cases}\prod_{j=1}^3(\lambda-\vartheta_{C,j})\pmod{\ell_C}&\text{for every clause }C,\\(\lambda-1)^3\pmod p&\text{for }p=5\text{ and }p=q_1,\dots,q_{n_v}.\end{cases}
\]
The constant terms agree because $\prod_j\vartheta_{C,j}=1$. Let $a=a_0+\Pi^2$ and $b=b_0$. Then $a\ge4$ and $b^2<\Pi^2\le a$, so Lemma~\ref{adp:lem:unit} applies to $h=h_{a,b}$.

\emph{Constructing the lattice coset.} We now define the lattice coset. For a clause $C$, let $\boldsymbol w_{C,j}=(1,\vartheta_{C,j},\vartheta_{C,j}^2)$ and
\[
 \boldsymbol v_C=\boldsymbol w_{C,1}+\gamma_{C,2}\boldsymbol w_{C,2}+\zeta_{C,1}\zeta_{C,2}\boldsymbol w_{C,3},
\]
a nonzero row vector over $\F_{\ell_C}$, since the $\boldsymbol w_{C,j}$ form an invertible Vandermonde matrix. Represent its entries and $\gamma_{C,0}$ by integers. Let
\[
 \Gamma=\Bigl\{\boldsymbol x\in\Z^3:\ x_2\equiv0\ (\mathrm{mod}\ q_i)\ \forall i,\quad \boldsymbol v_C\boldsymbol x\equiv \gamma_{C,0}\ (\mathrm{mod}\ \ell_C)\ \forall C,\quad \boldsymbol x\equiv\boldsymbol e_0\ (\mathrm{mod}\ 5^k)\Bigr\}.
\]

We claim that $\Gamma=\boldsymbol y_0+\Lambda$ for a lattice $\Lambda$ with $\Pi_k\Z^3\subseteq\Lambda\subseteq5^k\Z^3$, where $\Pi_k=5^k\prod_iq_i\prod_C\ell_C$, and that $\boldsymbol y_0$ and a basis matrix $V$ of $\Lambda$ are computed in polynomial time and have encoding length at most $K_0k+\Phi_0(|\psi|)$. Each condition in $\Gamma$ is a solvable congruence modulo a prime or modulo $5^k$, since $\boldsymbol v_C\ne\boldsymbol0$, and these moduli are pairwise coprime. This gives the first claim. To compute them, we solve each condition separately, by linear algebra modulo a prime or modulo $5^k$. The Chinese remainder theorem combines particular solutions into $\boldsymbol y_0$. It also shows that $\Lambda$ is generated by $\Pi_k\Z^3$ and the vectors $(\Pi_k/\mu)\boldsymbol w$, where $\mu$ runs over the moduli and $\boldsymbol w$ over generators of the solutions of the homogeneous condition modulo $\mu$. The basis matrix $V$ is the Hermite normal form of these generators \cite{KannanBachem}, and we reduce $\boldsymbol y_0$ coordinatewise modulo $\Pi_k$, so that $0\le\boldsymbol y_0<\Pi_k$. The diagonal entries of the Hermite normal form $V$ have product $[\Z^3:\Lambda]\le\Pi_k^3$, and every other entry is nonnegative and smaller than the diagonal entry in its row. So all entries of $V$ and $\boldsymbol y_0$ are at most $\Pi_k^3$. Since $a$, $b$ and $\Pi$ do not depend on $k$, and $\log\Pi_k=k\log5+\log(\Pi/5)$, this gives the bound on the encoding length. Finally, $\Gamma\subseteq\boldsymbol e_0+5^k\Z^3$ by the definition of $\Gamma$.

\emph{Correctness of the reduction.} It remains to show that the instance is a yes-instance if and only if $\psi$ is satisfiable. Let $m\in\Z$. We apply Lemma~\ref{adp:lem:reading}(iii) with $p=q_i$, Lemma~\ref{adp:lem:reading}(i) with $\ell=\ell_C$ and $\vartheta_j=\vartheta_{C,j}$, and Lemma~\ref{adp:lem:reading}(ii). They show that $T^m\boldsymbol e_0\in\Gamma$ if and only if the following three conditions hold:
\begin{enumerate}[label=(\arabic*)]
\item $m\bmod q_i\in\{0,1\}$ for every variable $i$;
\item \eqref{adp:eq:clausetest} holds in $\F_{\ell_C}$ for the elements of every clause $C$;
\item $5^{k'}\mid m$, where $5^{k'}$ is the order of $T$ modulo $5^k$.
\end{enumerate}
If $\boldsymbol\chi$ satisfies $\psi$, choose $m$ with $m\equiv\chi_i\pmod{q_i}$ for all $i$ and $m\equiv0\pmod{5^{k'}}$. Then (1) and (3) hold, and (2) holds by Lemma~\ref{adp:lem:clausetest}. Conversely, if $T^m\boldsymbol e_0\in\Gamma$, then $\chi_i=m\bmod q_i$ defines $\boldsymbol\chi\in\{0,1\}^{n_v}$ by (1), and Lemma~\ref{adp:lem:clausetest} and (2) show that every clause has exactly one true variable.
\end{proof}

\subsection{Proof of Lemma~\ref{adp:thm:nphard}}\label{adp:sec:proofnphard}

We use the algorithm of Theorem~\ref{adp:thm:orbitcong}, and show that its output has the required properties. Let $a,b,\boldsymbol y_0,V$ be its output, and let $\Gamma=\boldsymbol y_0+V\Z^3$. By Lemma~\ref{adp:lem:unit}(i), $h$ is irreducible with negative discriminant. Moreover, $\det V\ne0$, so $\rec(P)=V^{-1}\R^3_+$ is three-dimensional.

We first prove (i). For $\boldsymbol{u}\in\Z^3$, the vector $\boldsymbol{x}=\boldsymbol{y}_0+V\boldsymbol{u}$ lies in $\Gamma\subseteq\boldsymbol e_0+5^k\Z^3$. So $N(\boldsymbol{x})\equiv N(\boldsymbol e_0)=1\pmod{5^k}$. Since $\boldsymbol y_0\ge\boldsymbol0$, we have $\boldsymbol 0\in P$. If moreover $\boldsymbol{u}\in P$, then $\boldsymbol{x}\in\Z^3_+$, and $\boldsymbol x\ne\boldsymbol0$ because $\boldsymbol x\equiv\boldsymbol e_0\pmod{5^k}$. By Lemma~\ref{adp:lem:unit}(iii), $s(\boldsymbol{x})>0$, and $z(\boldsymbol{x})\ne0$ by Lemma~\ref{adp:lem:basic}(iii). Hence $N(\boldsymbol{x})=s(\boldsymbol x)|z(\boldsymbol x)|^2$ is a positive integer.

We now prove (ii) and (iii). The points of $P\cap\Z^3$ with $f=1$ correspond to the vectors $\boldsymbol{x}\in\Gamma\cap\Z^3_+$ with $N(\boldsymbol{x})=1$. By Lemma~\ref{adp:lem:unit}, these vectors are of the form $T^m\boldsymbol e_0$. Conversely, $T^m\boldsymbol e_0\in\Z^3_+$ for $m\ge0$, since $T$ has nonnegative entries. Moreover, $|\det V|\,\Z^3\subseteq V\Z^3$, so whether $T^m\boldsymbol e_0\in\Gamma$ depends only on $T^m$ modulo $|\det V|$, which is periodic in $m$ since $\det T=1$. So $\min_{P\cap\Z^3}f=1$ if and only if $T^m\boldsymbol e_0\in\Gamma$ for some $m\in\Z$, that is, by Theorem~\ref{adp:thm:orbitcong}, if and only if $\psi$ is satisfiable. This proves (ii). If $\psi$ is not satisfiable, then $f\ne1$ on $P\cap\Z^3$. Since $f\ge1$ there and $f\equiv1\pmod{5^k}$ on $\Z^3$, we get $f\ge5^k+1$ on $P\cap\Z^3$. This proves (iii).

Finally, we prove (iv). By Theorem~\ref{adp:thm:orbitcong}, the integers $a,b$, the vector $\boldsymbol y_0$ and the matrix $V$ have encoding length at most $K_0k+\Phi_0(|\psi|)$. The coefficients of $N$ are integer polynomials in $a$ and $b$. So the coefficients of $f(\boldsymbol u)=N(\boldsymbol y_0+V\boldsymbol u)$ and the data of $P$ are integer polynomials of degree at most three in the entries of $\boldsymbol y_0$ and $V$, with coefficients polynomial in $a$ and $b$. This gives (iv) after enlarging $K_0$ and $\Phi_0$. \qed

The function $f$ is a cubic Pell form in rational coordinates, as in Definition~\ref{adp:def:rational} with $V$ and $-\boldsymbol y_0$ in place of $C$ and $\boldsymbol\xi$. Since $\boldsymbol y^\star>\boldsymbol0$ by Lemma~\ref{adp:lem:unit}(iii), its zero direction $V^{-1}\boldsymbol y^\star$ lies in the interior of $\rec(P)=V^{-1}\R^3_+$. So the instances have the form that Subsection~\ref{sec:classification} identifies as the only obstruction to short optimizers (Corollary~\ref{oc:cor:dim3P}).

\subsection{Consequences}\label{adp:sec:consequences}

The reduction also extends to every fixed dimension at least three and gives hardness for quartic unboundedness in dimension four.

\begin{corollary}[Higher-dimensional hardness and quartic unboundedness]\label{adp:cor:consequences}
\begin{enumerate}[label=(\roman*)]
\item For every fixed $n\ge3$, the conclusion of Theorem~\ref{thm:optimization}(ii) holds for rational cubics on rational polyhedra $P\subseteq\R^n$, with $\Z^n$ in place of $\Z^3$ and a constant $c>0$ depending on $n$, even when $\dim\rec(P)=n$.
\item Integer unboundedness of quartic polynomials is NP-hard in dimension four.
\end{enumerate}
\end{corollary}

\begin{proof}
(i) Replace $f$ by $f(\boldsymbol{u})+\sum_{i=4}^nx_i$ and $P$ by $P\times\R^{n-3}_+$, in the variables $(\boldsymbol u,x_4,\dots,x_n)$. The optimal value does not change, and the encoding length grows by at most a constant depending on $n$, so the conclusion follows from Theorem~\ref{thm:optimization}(ii) after decreasing $c$.

(ii) The quartic $g(\boldsymbol{u},t)=t\,(2f(\boldsymbol{u})-3)$ on $P\times\R_+$ is unbounded below if $\min f=1$. Otherwise $f\ge2$ on $P\cap\Z^3$, so $g\ge t\ge0$ there.
\end{proof}

\subsection{Comparison with related reductions}

\begin{remark}[Independent work of Wei]\label{adp:rem:wei}
Wei \cite{Wei26b} independently proves NP-hardness of deciding whether an integer cubic takes a value at most one on $\Z^3_+$. The introduction compares the main results; here we compare the reductions. His feasible set is exactly $\Z^3_+$, whereas ours is a translate of a rational simplicial cone, so our gap result does not imply his theorem as stated.

The two reductions are similar. Like ours, his reduction starts from positive 1-in-3-SAT, uses the cubics $h_{a,b}$, and encodes the truth assignment in the exponent $m$ of $T^m\boldsymbol e_0$. The last point is natural. Instances with a minimizer of encoding length at most $\Phi'(\varphi)$ are solved in polynomial time, by adding the bounds $|x_i|\le2^{\Phi'(\varphi)}$ and applying \cite[Theorem~1.2]{AHHidden}. So a hard family must contain instances without short minimizers. By Corollary~\ref{oc:cor:dim3P}, these are cubic Pell forms in rational coordinates, and by Theorem~\ref{adp:thm:dirichlet} the Pell solutions of a multiplicative lattice are the powers of a single one. The main differences between the reductions are the following.
\begin{itemize}
\item Wei tests each clause with a quintic, using eigenvalues $g$, $g^2$ and $g^{-3}$ of $T$ modulo a prime, and tests the variables at further primes. Our clause test (Lemma~\ref{adp:lem:clausetest}) uses eigenvalues built from roots of unity of coprime orders and is quadratic in each case. Our variables are tested modulo their own primes $q_i$, at which $h\equiv(\lambda-1)^3$.
\item Wei proves the analog of Lemma~\ref{adp:lem:unit}(ii) directly for his family of cubics. We use Artin's criterion.
\item Wei absorbs the congruence class into the objective by a change of variables. Our feasible set $P$ is a translate of a rational simplicial cone.
\item Wei separates the optimum $1$ from an optimum of at least $2$. Our additional congruence modulo $5^k$ gives the gap between $1$ and $2^{c\cdot\varphi}$ in Theorem~\ref{thm:optimization}(ii).
\end{itemize}
\end{remark}

\section{Certificates and optimization in dimension three}\label{sec:certificates-three}

This section proves parts~(i) and~(iii) of Theorem~\ref{thm:optimization}: threshold feasibility is in NP, and exact optimal values and compact representations of optimizers are computable in $\mathrm{FP}^{\mathrm{NP}}$. We use the arithmetic tools of Section~\ref{adp:sec:prelim}, independently of the hardness reduction. Subsection~\ref{sec:classification} classifies instances without short optimizers, Subsection~\ref{adp:sec:compact} constructs and verifies short repeated-squaring programs, and Subsection~\ref{adp:sec:np} applies them to threshold feasibility and optimization.

Large optimizers do not prevent short certificates. The classification shows that either a short optimizer exists or the objective has cubic Pell structure. In the latter case, repeated squaring gives a compact representation, and lattice computations allow us to check it without expanding its coordinates. We first use these certificates to decide threshold feasibility, then add the checks needed to represent a particular feasible optimizer.

% Part of repository-root main.tex. Stable labels are shared across these files.
\subsection{Cubic Pell forms are the only obstruction}\label{sec:classification}\label{oc:sec:dim3}\label{sec:localization}

This subsection shows that, in dimension three, cubic Pell forms in rational coordinates are the only obstruction to short optimizers. Section~\ref{sec:optimization-three} used one particular family to prove hardness; here the defining cubic $h$ is arbitrary, subject to Definition~\ref{adp:def:pellform}. Theorem~\ref{thm:rational-localization} covers the case where the zeros of the cubic form on the recession cone form finitely many rational cones. The remaining case is an irrational zero ray, which forces the cubic form to be $c_N N(C\boldsymbol u)$. We work on the orthant pieces of Lemma~\ref{lem:cover}, so the recession cone is $\R^3_+$.

\begin{theorem}[Cubic minimization on the three-dimensional orthant]\label{oc:thm:dim3}
Let $g=G+Q+\boldsymbol a^\top\boldsymbol u+c$ be a rational cubic, with cubic form $G$ and quadratic form $Q$, that is bounded below on $\Z^3_+$. Then one of the following holds.
\begin{enumerate}[label=(\alph*)]
\item $g$ has a minimizer on $\Z^3_+$ of encoding length at most $\Phi(\varphi)$, for an effectively computable polynomial $\Phi$.
\item $g$ is a cubic Pell form in rational coordinates: there are a monic $h\in\Z[\lambda]$, irreducible with negative discriminant, an invertible $C\in\Q^{3\times3}$, $\boldsymbol\xi\in\Q^3$, $c_N\in\Q_{>0}$ and $c_0\in\Q$, all of polynomial encoding length, such that
\[
 g(\boldsymbol{u})=c_N\,N(C\boldsymbol u-\boldsymbol\xi)+c_0\qquad\text{for all }\boldsymbol{u}\in\R^3 .
\]
Moreover, the zero direction $\boldsymbol d^\star=C^{-1}\boldsymbol y^\star$ lies in $\intr\R^3_+$, and there is a short $c_1>0$ such that, for every $S\in\R$, every $\boldsymbol{u}\in\R^3_+$ with $s(C\boldsymbol u-\boldsymbol\xi)\le S$ satisfies $\norm{\boldsymbol{u}}_1\le(S+|s(\boldsymbol\xi)|)/c_1$.
\end{enumerate}
\end{theorem}

The elementary Pell family of Theorem~\ref{thm:largeoptimizers} shows that alternative (b) cannot be avoided. The two alternatives may overlap, because some instances in (b) have short optimizers.

\subsubsection{The zero set of the cubic form}\label{adp:sec:zeroset}

We first describe the zeros of a cubic form that is nonnegative on the orthant. Either they form finitely many rational cones, the case covered by Theorem~\ref{thm:rational-localization}, or they meet the interior of the orthant in a single irrational ray.

\begin{lemma}[Zeros on the orthant]\label{oc:lem:structure}
Let $k\in\{1,2,3\}$, let $G$ be a rational cubic form with $G\ge0$ on $\R^k_+$, and let $Z=\{\boldsymbol d\in\R^k_+:G(\boldsymbol d)=0\}$.
\begin{enumerate}[label=(\roman*)]
\item If $k\le2$, then $Z$ is a finite union of rational polyhedral cones.
\item If $k=3$, then either $Z$ is a finite union of rational polyhedral cones, or $Z\cap\intr\R^3_+$ is a single open ray spanned by a vector that is not a multiple of a rational vector. In the latter case $\nabla G$ vanishes on this ray.
\end{enumerate}
\end{lemma}

\begin{proof}
(i) For $k=1$, $Z$ is $\{\boldsymbol0\}$ or $\R_+$. Let $k=2$. A zero in the interior of $\R^2_+$ is a root of even multiplicity of the binary cubic $G$, so either $G$ vanishes identically or it has a single double root. That root is rational, because a repeated root of a rational polynomial is a root of its greatest common divisor with its derivative, which has rational coefficients and here has degree one. Hence $Z$ is $\R^2_+$ or a union of at most three rational rays.

(ii) On a proper face of $\R^3_+$, $G$ restricts to a cubic form in at most two variables that is nonnegative on that face. By (i), $Z$ meets every proper face in rational cones. In the interior, Lemma~\ref{lem:zero} gives $Z\cap\intr\R^3_+=\intr\R^3_+\cap L$ for a linear space $L$ on which $G$ vanishes. An interior zero is a local minimum, so $\nabla G=\boldsymbol0$ there. If $\dim L=3$, then $G\equiv0$. If $\dim L=2$, write $L=\{\pi=0\}$. Then $\pi$ divides $G$, and since $G\ge0$ on both sides of $L$ near interior points, $\pi^2$ divides $G$. So $\pi$ divides the greatest common divisor of $G$ and its partial derivatives, which has rational coefficients and is $\pi$ or $\pi^2$ up to scaling. Hence $\pi$ and $L$ are rational. If $\dim L=1$, $L$ is a line, rational or not. Taking closures gives the claim.
\end{proof}

The next proposition is the heart of the classification. Besides Fact~\ref{oc:fact:definable}, its proof uses linear algebra and one algebraic fact: replacing the algebraic coordinates of a point by their conjugates, that is, applying an embedding of the field they generate into $\C$, preserves every polynomial equation with rational coefficients.

\begin{proposition}[An irrational zero ray forces a cubic Pell form]\label{oc:thm:normform}
Let $G$ be a rational cubic form with $G\ge0$ on $\R^3_+$, let $Z=\{\boldsymbol d\in\R^3_+:G(\boldsymbol d)=0\}$, and suppose $Z\cap\intr\R^3_+=\R_{>0}\boldsymbol d^\star$ with $\boldsymbol d^\star$ not a multiple of a rational vector. Then there are a monic $h\in\Z[\lambda]$, irreducible with negative discriminant, an invertible $C\in\Q^{3\times3}$ and $c_N\in\Q_{>0}$, all of encoding length polynomial in that of $G$, such that
\[
 G(\boldsymbol u)=c_N\,N(C\boldsymbol u),\qquad s(C\boldsymbol u)>0\ \text{ for }\boldsymbol u\in\R^3_+\setminus\{\boldsymbol0\},\qquad \R\boldsymbol d^\star=\R\, C^{-1}\boldsymbol y^\star .
\]
In particular $Z=\R_{\ge0}\boldsymbol d^\star$.
\end{proposition}

\begin{proof}
\emph{The conjugate directions.} We first collect the conjugates of $\boldsymbol d^\star$. Normalize $\boldsymbol d^\star$ so that its coordinates sum to one. It is then the unique point of the open simplex where $G$ vanishes, so by Fact~\ref{oc:fact:definable} its coordinates are algebraic. Let $K\subseteq\R$ be the field they generate, of degree $e\ge2$ since $\boldsymbol d^\star$ is not rational, and let $\boldsymbol p_1=\boldsymbol d^\star,\boldsymbol p_2,\dots,\boldsymbol p_e\in\C^3$ be the conjugates of $\boldsymbol d^\star$, obtained by applying the $e$ embeddings of $K$ into $\C$ to the coordinates. Here $e=[K:\Q]$ is the degree of $K$, and $K$ has exactly $e$ embeddings into $\C$, which send a primitive element of $K$ to the roots of its minimal polynomial \cite[Theorem~4.1.8]{CohenANT}.

The conjugates $\boldsymbol p_i$ are pairwise distinct and, having coordinate sum one, pairwise non-proportional. Since $\nabla G(\boldsymbol d^\star)=\boldsymbol0$ by Lemma~\ref{oc:lem:structure}(ii) and $G$ has rational coefficients, $\nabla G(\boldsymbol p_i)=\boldsymbol0$ for all $i$.

\emph{Spanning three dimensions.} We claim that the conjugates span $\C^3$. Write $\boldsymbol d^\star=Y\boldsymbol\beta$, where $\boldsymbol\beta=(\beta_1,\dots,\beta_e)$ is a $\Q$-basis of $K$ and $Y\in\Q^{3\times e}$. Then $\boldsymbol p_i=Y\,\iota_i(\boldsymbol\beta)$ for the embeddings $\iota_1,\dots,\iota_e$ of $K$, and the $e\times e$ matrix $(\iota_i(\beta_j))$ is invertible \cite[Proposition~4.4.1]{CohenANT}. So the span $W$ of the $\boldsymbol p_i$ is the column space of $Y$: a rational subspace. Since $W$ contains $\boldsymbol d^\star$, which is not a multiple of a rational vector, $\dim W\ge2$. If $\dim W=2$, the restriction of $G$ to the rational plane $W$ is a binary cubic with the two double roots $\boldsymbol p_1,\boldsymbol p_2$, hence identically zero. Then $G$ vanishes on a plane through the interior point $\boldsymbol d^\star$, and $Z\cap\intr\R^3_+$ is not a ray.

\emph{Factoring the cubic.} Next, we show that $G$ is a product of three linear forms. Choose conjugates $\boldsymbol p_2,\boldsymbol p_3$ such that $\boldsymbol p_1,\boldsymbol p_2,\boldsymbol p_3$ is a basis of $\C^3$, and let $y_1,y_2,y_3$ be the coordinates in this basis. Vanishing of $G$ and $\nabla G$ at a basis vector $\boldsymbol p_i$ kills the coefficients of $y_i^3$ and of $y_i^2y_j$. Hence $G=c\,y_1y_2y_3$.

A further conjugate $\boldsymbol p$ would satisfy $\nabla(y_1y_2y_3)(\boldsymbol p)=(y_2y_3,y_1y_3,y_1y_2)(\boldsymbol p)=\boldsymbol0$, so two of its coordinates would vanish and $\boldsymbol p$ would be a multiple of a basis vector, which is excluded. Thus $e=3$, and $G=c\,l_0\,l_1\,l_2$, where $l_0,l_1,l_2$ are the linear forms dual to $\boldsymbol p_1,\boldsymbol p_2,\boldsymbol p_3$, that is, $l_0(\boldsymbol x)=\det(\boldsymbol x,\boldsymbol p_2,\boldsymbol p_3)/\det(\boldsymbol p_1,\boldsymbol p_2,\boldsymbol p_3)$ and so on.

\emph{Signs of the factors.} We now show that $l_1$ and $l_2$ are complex conjugate, that $l_0$ and $c$ are real, and that $c\,l_0\ge0$ on $\R^3_+$. At $\boldsymbol d^\star=\boldsymbol p_1$ we have $l_0=1$ and $l_1=l_2=0$. If $l_1,l_2$ were real, $l_1l_2$ would change sign near the interior point $\boldsymbol d^\star$, contradicting $G\ge0$. So $\boldsymbol p_3=\bar{\boldsymbol p}_2$ and $l_2=\bar l_1$. A real $\boldsymbol x$ with $l_1(\boldsymbol x)=0$ also has $\bar l_1(\boldsymbol x)=0$, so $\boldsymbol x\in\C\boldsymbol p_1\cap\R^3=\R\boldsymbol d^\star$. Hence $|l_1|^2>0$ off the line $\R\boldsymbol d^\star$. The form $l_0$ is real, because $l_0(\boldsymbol x)=\det(\boldsymbol x,\boldsymbol p_2,\bar{\boldsymbol p}_2)/\det(\boldsymbol d^\star,\boldsymbol p_2,\bar{\boldsymbol p}_2)$ is a quotient of two purely imaginary numbers for real $\boldsymbol x$. Evaluating $G=c\,l_0|l_1|^2$ at a real point $\boldsymbol x\notin\R\boldsymbol d^\star$ with $l_0(\boldsymbol x)\ne0$ shows that $c$ is real. Moreover, $c\ne0$ because $G\not\equiv0$. Since $G\ge0$, we get $c\,l_0\ge0$ on $\R^3_+$.

\emph{The field of the coefficients.} We claim that the coefficients of $l_0$ lie in $K$. Expanding the cubic $G$ at $\boldsymbol d^\star$, where $G$ and $\nabla G$ vanish, gives $G(\boldsymbol d^\star+\boldsymbol u)=H(\boldsymbol u)+G(\boldsymbol u)$ with $H(\boldsymbol u)=\frac12\boldsymbol u^\top\nabla^2G(\boldsymbol d^\star)\boldsymbol u$. Since $l_0(\boldsymbol d^\star)=1$ and $l_1(\boldsymbol d^\star)=0$, also $G(\boldsymbol d^\star+\boldsymbol u)=c\,(1+l_0(\boldsymbol u))|l_1(\boldsymbol u)|^2$. Comparing degrees, $H=c|l_1|^2$ and hence
\[
 G=l_0\cdot H .
\]
The quadratic form $H\ne0$ has coefficients in $K$, so the coefficient vector $\boldsymbol\omega=(\omega_1,\omega_2,\omega_3)$ of $l_0$ is the unique solution of the linear system $G=l_0\cdot H$. Since this system has coefficients in $K$ and a unique solution, $\boldsymbol\omega\in K^3$.

Next, we show that $l_1$ is a conjugate of $l_0$, and that the coefficients of $l_0$ are linearly independent over $\Q$. Let $\iota$ be the embedding of $K$ with $\iota(\boldsymbol d^\star)=\boldsymbol p_2$. Applying $\iota$ to $G=l_0H$ shows that the linear form $\iota(l_0)$, with coefficients $\iota(\boldsymbol\omega)$, divides $G$ and takes the value $\iota(l_0(\boldsymbol d^\star))=1$ at $\boldsymbol p_2$. By unique factorization of polynomials, $\iota(l_0)$ is a multiple of $l_0$, $l_1$ or $l_2$, and only $l_1$ is nonzero at $\boldsymbol p_2$. So $\iota(l_0)=l_1$. The $\omega_k$ are linearly independent over $\Q$: a rational $\boldsymbol x$ with $l_0(\boldsymbol x)=0$ also satisfies $l_1(\boldsymbol x)=\iota(l_0(\boldsymbol x))=0$ and $l_2(\boldsymbol x)=\overline{l_1(\boldsymbol x)}=0$, so $\boldsymbol x=\boldsymbol0$.

We now prove that $l_0$ is positive on $\R^3_+\setminus\{\boldsymbol0\}$. Since $c\,l_0\ge0$ on $\R^3_+$ and $l_0(\boldsymbol d^\star)=1$, we get $c>0$ and $l_0\ge0$ on $\R^3_+$. A zero of $l_0$ on $\R^3_+\setminus\{\boldsymbol0\}$ would give a coordinate vector with $\omega_k=l_0(\boldsymbol e_{k-1})=0$, which is excluded by independence. So $l_0>0$ on $\R^3_+\setminus\{\boldsymbol0\}$, and $Z=\R^3_+\cap\R\boldsymbol d^\star=\R_{\ge0}\boldsymbol d^\star$. Dividing $l_0$ by $\omega_1>0$, and $l_1,l_2$ by the images of $\omega_1$ under the two embeddings above, multiplies $c$ by $\omega_1|\iota(\omega_1)|^2>0$. So we may assume $\omega_1=1$.

\emph{The Pell representation.} It remains to write $G$ in the form $c_N N(C\boldsymbol u)$. Since the field degree $[K:\Q]=3$ is prime, $K=\Q(\omega_i)$ for an irrational coordinate $\omega_i$. If $r(t)=r_3t^3+\dots+r_0\in\Z[t]$ is its primitive minimal polynomial, that is, its minimal polynomial scaled to have coprime integer coefficients, then $\theta_0=r_3\omega_i$ is a root of the monic integer polynomial $h(\lambda)=r_3^2\,r(\lambda/r_3)$, irreducible of degree three, and $K=\Q(\theta_0)$. The embedding $\iota$ maps $\theta_0$ to a nonreal root $\theta_1$ of $h$ (otherwise $\iota$ would be real and $\boldsymbol p_2$ a real vector), so $h$ has negative discriminant. Let $C\in\Q^{3\times3}$ be the matrix whose $k$th column is the coordinate vector of $\omega_k$ in the basis $1,\theta_0,\theta_0^2$ of $K$. Then $\omega_k=\boldsymbol w_0C\boldsymbol e_{k-1}$ for $1\le k\le3$, where $\boldsymbol w_0=(1,\theta_0,\theta_0^2)$. So $l_0(\boldsymbol u)=\boldsymbol w_0C\boldsymbol u=s(C\boldsymbol u)$, and applying $\iota$ gives $l_1(\boldsymbol u)=\boldsymbol w_1C\boldsymbol u=z(C\boldsymbol u)$.

The matrix $C$ is invertible because the $\omega_k$ are independent over $\Q$. Thus $G(\boldsymbol u)=c_N\,s(C\boldsymbol u)|z(C\boldsymbol u)|^2=c_N N(C\boldsymbol u)$ with $c_N=c$, and $s(C\boldsymbol u)=l_0(\boldsymbol u)>0$ on $\R^3_+\setminus\{\boldsymbol0\}$.

The constant $c_N$ is rational, because $c_N=G(\boldsymbol e_1)/N(C\boldsymbol e_1)$ and $N(C\boldsymbol e_1)\ne0$ by Lemma~\ref{adp:lem:basic}(iii). The zero line of $z(C\cdot)$ is $C^{-1}\R\boldsymbol y^\star$ by Lemma~\ref{adp:lem:basic}(iv), and it equals $\R\boldsymbol d^\star$.

\emph{Encoding bounds.} Finally, we show that $h$, $C$ and $c_N$ are short. Since $l_0$ is the only real linear factor of $G$ with $\omega_1=1$, the vector $(\omega_2,\omega_3)$ is the unique real solution of the first-order formula ``there is a real quadratic form $q$ with $G(\boldsymbol{u})\equiv(u_1+\omega_2u_2+\omega_3u_3)q(\boldsymbol{u})$''. By Fact~\ref{oc:fact:definable}, $\omega_2,\omega_3$ have short minimal polynomials, so $h$ is short.

It remains to bound $C$ and $c_N$. Since $\omega_1=1$ and $\omega_i=\theta_0/r_3$, two columns of $C$ are $\boldsymbol e_0$ and $\boldsymbol e_1/r_3$. Let $k$ be the remaining index and $\boldsymbol c$ the remaining column. Then
\[
 G(\boldsymbol u)=c_N\det\Bigl(u_1I+\frac{u_i}{r_3}T+u_kM(\boldsymbol c)\Bigr),
\]
and setting $\boldsymbol u=(1,0,0)$ gives $c_N=G(1,0,0)$, which is short. The part of the determinant that is linear in $u_k$ is $u_k\operatorname{tr}\bigl(\operatorname{adj}(u_1I+\frac{u_i}{r_3}T)\,M(\boldsymbol c)\bigr)$. By Lemma~\ref{adp:lem:basic}(ii), this trace is $\sum_{\ell}(\boldsymbol w_\ell\boldsymbol c)\prod_{m\ne\ell}(u_1+\theta_mu_i/r_3)$, where the indices run over $0,1,2$ and we put $\theta_2=\bar\theta_1$ and $\boldsymbol w_2=\bar{\boldsymbol w}_1$. Writing $\tau_j=\operatorname{tr}(M(\boldsymbol c)T^j)=\sum_\ell(\boldsymbol w_\ell\boldsymbol c)\theta_\ell^{\,j}$, the coefficients of $u_1^2u_k$, $u_1u_iu_k$ and $u_i^2u_k$ in $G/c_N$ are therefore
\[
 \tau_0,\qquad \frac{h_2\tau_0-\tau_1}{r_3},\qquad \frac{-h_1\tau_0-h_2\tau_1+\tau_2}{r_3^2}.
\]
These three short rational numbers determine $\tau_0,\tau_1,\tau_2$ through a triangular system with determinant $-1/r_3^3$, and $(\tau_0,\tau_1,\tau_2)^\top=D\boldsymbol c$ for the integer matrix $D=(\operatorname{tr}T^{j+l})_{j,l=0}^2$, which has determinant $\operatorname{disc}h\ne0$. So $\boldsymbol c$ is the unique solution of a rational $3\times3$ linear system with short coefficients and determinant $-\operatorname{disc}(h)/r_3^3$, and it is short by Cramer's rule.
\end{proof}

\subsubsection{Completing the cube}\label{adp:sec:cube}

For a cubic Pell form, the analog of completing the square is \emph{completing the cube}: a rational translation absorbs part of the quadratic term. To identify that part we write quadratic and linear forms through traces of the matrices $M(\boldsymbol y)$. Recall from Lemma~\ref{adp:lem:multlattice}(ii) that $\operatorname{adj}M(\boldsymbol y)=M(\boldsymbol y^\#)$, where $\boldsymbol y^\#$ is quadratic in $\boldsymbol y$ with integer coefficients.

\begin{lemma}[Trace representation]\label{oc:lem:trace}
Every rational quadratic form $q$ on $\R^3$ can be written uniquely as
\[
 q(\boldsymbol y)=\operatorname{tr}\bigl(M(\boldsymbol\mu)M(\boldsymbol y)^2\bigr)+\operatorname{tr}\bigl(M(\boldsymbol\nu)\operatorname{adj}M(\boldsymbol y)\bigr),\qquad\boldsymbol\mu,\boldsymbol\nu\in\Q^3 .
\]
In terms of $s=s(\boldsymbol y)$ and $z=z(\boldsymbol y)$,
\begin{equation}\label{adp:eq:trace}
 q(\boldsymbol y)=s(\boldsymbol\mu)s^2+z(\boldsymbol\mu)z^2+\bar z(\boldsymbol\mu)\bar z^2+s(\boldsymbol\nu)z\bar z+z(\boldsymbol\nu)s\bar z+\bar z(\boldsymbol\nu)sz .
\end{equation}
Every rational linear form is uniquely $\boldsymbol y\mapsto\operatorname{tr}(M(\boldsymbol\gamma)M(\boldsymbol y))$ with $\boldsymbol\gamma\in\Q^3$.
\end{lemma}

\begin{proof}
We first prove \eqref{adp:eq:trace}. By Lemma~\ref{adp:lem:basic}(ii), the trace of $M(\boldsymbol x)$ is $s(\boldsymbol x)+z(\boldsymbol x)+\bar z(\boldsymbol x)$, and $s$, $z$ and $\bar z$ turn the product $\ast$ into the product of numbers. Moreover, $\operatorname{adj}M(\boldsymbol y)=M(\boldsymbol y^\#)$, $s(\boldsymbol y^\#)=|z(\boldsymbol y)|^2$ and $z(\boldsymbol y^\#)=s(\boldsymbol y)\bar z(\boldsymbol y)$ by Lemma~\ref{adp:lem:multlattice}(ii). So, writing $s=s(\boldsymbol y)$ and $z=z(\boldsymbol y)$,
\[
 \operatorname{tr}\bigl(M(\boldsymbol\mu)M(\boldsymbol y)^2\bigr)+\operatorname{tr}\bigl(M(\boldsymbol\nu)\operatorname{adj}M(\boldsymbol y)\bigr)=s(\boldsymbol\mu)s^2+z(\boldsymbol\mu)z^2+\bar z(\boldsymbol\mu)\bar z^2+s(\boldsymbol\nu)z\bar z+z(\boldsymbol\nu)s\bar z+\bar z(\boldsymbol\nu)sz.
\]

Next, we prove that the representation exists and is unique. Regard $s=\boldsymbol w_0\boldsymbol y$, $z=\boldsymbol w_1\boldsymbol y$ and $\bar z=\bar{\boldsymbol w}_1\boldsymbol y$ as linear forms on $\C^3$. They are linearly independent by Lemma~\ref{adp:lem:basic}(ii), so the six monomials $s^2$, $z^2$, $\bar z^2$, $z\bar z$, $s\bar z$, $sz$ are linearly independent quadratic forms. Hence the expression above vanishes identically only if $s$ and $z$ vanish at $\boldsymbol\mu$ and $\boldsymbol\nu$, that is, $\boldsymbol\mu=\boldsymbol\nu=\boldsymbol0$. So the map $(\boldsymbol\mu,\boldsymbol\nu)\mapsto q$, from $\Q^6$ to the six-dimensional space of rational quadratic forms, is injective, hence bijective. The linear case is the same argument with $s(\boldsymbol\gamma)s+z(\boldsymbol\gamma)z+\bar z(\boldsymbol\gamma)\bar z$.
\end{proof}

With this representation, completing the cube takes the following form.

\begin{proposition}[Normal form]\label{oc:prop:normal}
Let $g=G+Q+\boldsymbol a^\top\boldsymbol u+c$ be as in Theorem~\ref{oc:thm:dim3}. Suppose $G(\boldsymbol u)=c_N N(C\boldsymbol u)$, where $N$ is the cubic Pell form of some $h$ as in Definition~\ref{adp:def:pellform}, $C\in\Q^{3\times3}$ is invertible and $c_N\in\Q_{>0}$, and write $\boldsymbol y=C\boldsymbol u$ and, by Lemma~\ref{oc:lem:trace},
\[
 Q(\boldsymbol u)=\operatorname{tr}\bigl(M(\boldsymbol\mu)M(\boldsymbol y)^2\bigr)+\operatorname{tr}\bigl(M(\boldsymbol\nu)\operatorname{adj}M(\boldsymbol y)\bigr),\qquad \boldsymbol a^\top\boldsymbol u=\operatorname{tr}\bigl(M(\boldsymbol\gamma)M(\boldsymbol y)\bigr).
\]
Put $\boldsymbol\xi=-\boldsymbol\nu/c_N$, $\boldsymbol\kappa=\boldsymbol\gamma-c_N\boldsymbol\xi^\#+2\boldsymbol\mu\ast\boldsymbol\xi$, and $c_0=c+c_N N(\boldsymbol\xi)+\operatorname{tr}\bigl(M(\boldsymbol\gamma-c_N\boldsymbol\xi^\#)M(\boldsymbol\xi)\bigr)+\operatorname{tr}\bigl(M(\boldsymbol\mu)M(\boldsymbol\xi)^2\bigr)$. Then
\[
 g(\boldsymbol{u})=c_N N(\boldsymbol\eta)+\operatorname{tr}\bigl(M(\boldsymbol\mu)M(\boldsymbol\eta)^2\bigr)+\operatorname{tr}\bigl(M(\boldsymbol\kappa)M(\boldsymbol\eta)\bigr)+c_0,\qquad\boldsymbol\eta=C\boldsymbol u-\boldsymbol\xi ,
\]
and $Q(\boldsymbol d^\star)=s(\boldsymbol\mu)$ for $\boldsymbol d^\star=C^{-1}\boldsymbol y^\star$.
\end{proposition}

\begin{proof}
For $3\times3$ matrices, $\det(A+B)=\det A+\operatorname{tr}(\operatorname{adj}(A)B)+\operatorname{tr}(A\operatorname{adj}B)+\det B$. With $A=M(\boldsymbol y)$ and $B=-M(\boldsymbol\xi)$, and $\operatorname{adj}(-B)=\operatorname{adj}B$, this gives
\[
 c_N N(\boldsymbol y-\boldsymbol\xi)=c_N N(\boldsymbol y)+\operatorname{tr}\bigl(M(\boldsymbol\nu)\operatorname{adj}M(\boldsymbol y)\bigr)+\operatorname{tr}\bigl(M(c_N\boldsymbol\xi^\#)M(\boldsymbol y)\bigr)-c_N N(\boldsymbol\xi).
\]
So $g=c_N N(\boldsymbol y-\boldsymbol\xi)+\operatorname{tr}(M(\boldsymbol\mu)M(\boldsymbol y)^2)+\operatorname{tr}(M(\boldsymbol\gamma-c_N\boldsymbol\xi^\#)M(\boldsymbol y))+c+c_N N(\boldsymbol\xi)$. Substituting $\boldsymbol y=\boldsymbol\eta+\boldsymbol\xi$ and expanding $M(\boldsymbol\eta+\boldsymbol\xi)^2$ with commuting matrices gives the formula. At $\boldsymbol y=\boldsymbol y^\star$ we have $s=1$ and $z=0$, so only the term $s(\boldsymbol\mu)s^2$ in \eqref{adp:eq:trace} survives.
\end{proof}

\subsubsection{Proof of Theorem~\ref{oc:thm:dim3}}\label{adp:sec:proofdim3}

\emph{Reduction to an irrational zero ray.} We first show that boundedness below implies $G\ge0$ on $\R^3_+$. Indeed, if $G(\boldsymbol d)<0$ for some $\boldsymbol d\in\R^3_+$, then $g(t\boldsymbol d)\to-\infty$ as $t\to+\infty$, and Theorem~\ref{thm:integer-ray}, with $\boldsymbol z=\boldsymbol 0$, shows that $g$ is unbounded below on $\Z^3_+$.

Next, we reduce to the case of an irrational zero ray. Let $Z=\{\boldsymbol d\in\R^3_+:G(\boldsymbol d)=0\}$. If $Z$ is a finite union of rational cones, Theorem~\ref{thm:rational-localization} gives (a). Otherwise, by Lemma~\ref{oc:lem:structure}(ii) and Proposition~\ref{oc:thm:normform}, $G(\boldsymbol u)=c_N N(C\boldsymbol u)$ with short data, $s(C\boldsymbol u)>0$ on $\R^3_+\setminus\{\boldsymbol0\}$, and $Z=\R_{\ge0}\boldsymbol d^\star$ with $\boldsymbol d^\star=C^{-1}\boldsymbol y^\star\in\intr\R^3_+$. Indeed, $C^{-1}\boldsymbol y^\star$ spans the zero line, and it lies on the positive side, since $s(\boldsymbol y^\star)=1>0$ and $s(C\cdot)>0$ on $\R^3_+\setminus\{\boldsymbol0\}$.

\emph{Completing the cube.} We now bring $g$ into the normal form of Proposition~\ref{oc:prop:normal}. The vectors $\boldsymbol\mu,\boldsymbol\nu,\boldsymbol\gamma$ of Proposition~\ref{oc:prop:normal} solve rational linear systems with short coefficients (Lemma~\ref{oc:lem:trace}), so they are short by Cramer's rule, and so are $\boldsymbol\xi,\boldsymbol\kappa,c_0$. Let $\Gamma=C\Z^3-\boldsymbol\xi$, so that $\boldsymbol\eta=C\boldsymbol u-\boldsymbol\xi\in\Gamma$ for $\boldsymbol u\in\Z^3$.

\emph{Bounded real coordinate gives short points.} Next, we bound the norm of points of $\R^3_+$ with bounded $s(\boldsymbol\eta)$. For integer points, this gives a bound on the encoding length. Each $s(C\boldsymbol e_k)$, $0\le k\le2$, is positive and short, so $s(C\boldsymbol{u})\ge c_1\norm{\boldsymbol{u}}_1$ on $\R^3_+$ for a short $c_1>0$ (Fact~\ref{lem:separation}). Hence every $\boldsymbol{u}\in\R^3_+$ with $s(\boldsymbol\eta)=s(C\boldsymbol{u})-s(\boldsymbol\xi)\le S$ satisfies
\begin{equation}\label{adp:eq:shortS}
 \norm{\boldsymbol{u}}_1\le(S+|s(\boldsymbol\xi)|)/c_1 .
\end{equation}

\emph{Deciding between the two alternatives.} Finally, we show that the quadratic coefficient of $g$ along the zero ray decides between (a) and (b). Since $G(\boldsymbol d^\star)=0$, we have $g(t\boldsymbol d^\star)=t^2Q(\boldsymbol d^\star)+t\,\boldsymbol a^\top\boldsymbol d^\star+c$.
\begin{itemize}
\item If $Q(\boldsymbol d^\star)<0$, the ray from the integer point $\boldsymbol 0$ in direction $\boldsymbol d^\star$ is decreasing, and Theorem~\ref{thm:integer-ray} makes $g$ unbounded below on $\Z^3_+$, which is excluded.
\item If $Q(\boldsymbol d^\star)>0$, then $Q$ is positive at every nonzero zero of $G$ on $\R^3_+$. Since $\nabla G(\boldsymbol d^\star)=\boldsymbol0$, the quadratic ray coefficient $b(\boldsymbol{u},\boldsymbol d^\star)$ equals $Q(\boldsymbol d^\star)>0$ for every base point $\boldsymbol{u}$. So the hypothesis of Proposition~\ref{prop:smallgrowth} holds for every base point $\boldsymbol u$ in its set $B$, and the proposition gives (a).
\item If $Q(\boldsymbol d^\star)=0$, then $s(\boldsymbol\mu)=0$, so $\boldsymbol\mu=\boldsymbol0$ by Lemma~\ref{adp:lem:basic}(iii). In the coordinates $s=s(\boldsymbol\eta)$, $z=z(\boldsymbol\eta)$,
\[
 g=c_N s|z|^2+\kappa_0s+\kappa_1z+\bar\kappa_1\bar z+c_0,\qquad \kappa_0=s(\boldsymbol\kappa),\ \kappa_1=z(\boldsymbol\kappa).
\]
By Lemma~\ref{adp:lem:basic}(iii), $\kappa_0=0$ if and only if $\boldsymbol\kappa=\boldsymbol0$.
 \begin{itemize}
 \item $\kappa_0<0$ is impossible: $\Gamma$ contains some $\boldsymbol\eta$ with $N(\boldsymbol\eta)>0$ (for instance $\boldsymbol\eta=C(R_0,0,0)^\top-\boldsymbol\xi$ with $R_0$ a large integer), and Lemma~\ref{adp:lem:orbit}, applied to $c_N N(C\boldsymbol u-\boldsymbol\xi)$ and $P=\R^3_+$, gives points $\boldsymbol u_j\in\Z^3_+$ with $\boldsymbol\eta_j=C\boldsymbol u_j-\boldsymbol\xi$, $N(\boldsymbol\eta_j)=N(\boldsymbol\eta)$, $s(\boldsymbol\eta_j)\to\infty$ and $z(\boldsymbol\eta_j)\to0$. Along them, $g(\boldsymbol u_j)=c_N N(\boldsymbol\eta)+\kappa_0s(\boldsymbol\eta_j)+\kappa_1z(\boldsymbol\eta_j)+\bar\kappa_1\bar z(\boldsymbol\eta_j)+c_0\to-\infty$.
 \item If $\kappa_0>0$, then for $s\ge1$ we have $c_N s|z|^2+\kappa_1z+\bar\kappa_1\bar z\ge c_N|z|^2-2|\kappa_1||z|\ge-|\kappa_1|^2/c_N$, so $g\ge\kappa_0s-|\kappa_1|^2/c_N+c_0$. As $\kappa_0$ is a nonzero short algebraic number, $\kappa_0\ge2^{-\operatorname{poly}(\varphi)}$ by Fact~\ref{lem:separation}. Thus every $\boldsymbol{u}\in\Z^3_+$ with $g(\boldsymbol{u})\le g(\boldsymbol0)$ has $s(\boldsymbol\eta)$ bounded by a short number, and \eqref{adp:eq:shortS} gives (a).
 \item If $\boldsymbol\kappa=\boldsymbol0$, then $g(\boldsymbol u)=c_N N(C\boldsymbol u-\boldsymbol\xi)+c_0$, which is (b). \qed
 \end{itemize}
\end{itemize}

\subsubsection{Arbitrary polyhedra and short values}\label{adp:sec:polyhedra}

Lemma~\ref{lem:cover} covers the integer points of a rational polyhedron $P\subseteq\R^3$ by orthant pieces $\boldsymbol p+R\Z^k_+$ with $k\le3$. Theorem~\ref{oc:thm:dim3} handles the pieces with $k=3$. Pieces with $k\le2$ are easier, by the following lemma.

\begin{lemma}[Pieces of dimension at most two]\label{adp:lem:lowdim}
Let $k\le2$, and let $g$ be a rational cubic in $k$ variables that is bounded below on $\Z^k_+$. Then $g$ has a short minimizer on $\Z^k_+$.
\end{lemma}

\begin{proof}
For $k=0$ there is nothing to prove, so let $k\ge1$. The cubic form of $g$ is nonnegative on $\R^k_+$, since otherwise $g$ would be unbounded below on $\Z^k_+$ by Theorem~\ref{thm:integer-ray}. So its zero set on $\R^k_+$ is a finite union of rational cones by Lemma~\ref{oc:lem:structure}(i), and Theorem~\ref{thm:rational-localization} gives a short minimizer.
\end{proof}

So Theorem~\ref{oc:thm:dim3} extends to all rational polyhedra in dimension three. The following form is used in Subsection~\ref{adp:sec:np}.

\begin{corollary}[Dimension three]\label{oc:cor:dim3P}
Let $P\subseteq\R^3$ be a rational polyhedron and let $f$ be a rational cubic, bounded below on $P\cap\Z^3\ne\varnothing$. Either $f$ has a minimizer of encoding length at most $\Phi'(\varphi)$, for an effectively computable polynomial $\Phi'$, or there are data $h,C,\boldsymbol\xi,c_N,c_0$ of polynomial encoding length as in Theorem~\ref{oc:thm:dim3}\textup{(b)} such that
\begin{enumerate}[label=(\roman*)]
\item $f(\boldsymbol{x})=c_N N(C\boldsymbol x-\boldsymbol\xi)+c_0$ for all $\boldsymbol{x}\in\R^3$;
\item the zero direction $\boldsymbol d^\star=C^{-1}\boldsymbol y^\star$ lies in $\intr\rec(P)$;
\item $\min_{P\cap\Z^3}f=c_N N(\boldsymbol\eta^*)+c_0$ for some $\boldsymbol\eta^*\in C\Z^3-\boldsymbol\xi$ with $N(\boldsymbol\eta^*)>0$.
\end{enumerate}
\end{corollary}

\begin{proof}
We first reduce to an orthant piece. Let $q_f$ be a positive integer clearing the denominators of $f$. Its values at integer points lie in $q_f^{-1}\Z=\{k/q_f:k\in\Z\}$, so the minimum is attained. Let $\boldsymbol{x}^*$ be a minimizer and $\boldsymbol p+R\Z^k_+$ a piece of Lemma~\ref{lem:cover} containing it, and put $g(\boldsymbol{u})=f(\boldsymbol p+R\boldsymbol{u})$. The function $g$ has short coefficients and the same minimum.

If $k\le2$, then $f$ has a short minimizer. Indeed, Lemma~\ref{adp:lem:lowdim} gives a short minimizer $\boldsymbol u$ of $g$, and $\boldsymbol p+R\boldsymbol u$ is a short minimizer of $f$.

Now let $k=3$. If $g$ is in alternative (a) of Theorem~\ref{oc:thm:dim3}, we are done again. In alternative (b), $g(\boldsymbol u)=c_N N(C\boldsymbol u-\boldsymbol\xi)+c_0$. Substituting $\boldsymbol{u}=R^{-1}(\boldsymbol{x}-\boldsymbol p)$ replaces $C$ by $CR^{-1}$ and $\boldsymbol\xi$ by $\boldsymbol\xi+CR^{-1}\boldsymbol p$, which gives (i) with short data. The zero direction becomes $R\boldsymbol d^\star$, which lies in $\intr\cone(R)\subseteq\intr\rec(P)$. This is (ii).

It remains to prove (iii). Let $\boldsymbol{u}^*=R^{-1}(\boldsymbol{x}^*-\boldsymbol p)\in\Z^3_+$ and $\boldsymbol\eta^*=C\boldsymbol{u}^*-\boldsymbol\xi$, which is unchanged by the substitution. If $s(\boldsymbol\eta^*)\le0$, then $\boldsymbol{u}^*$, and hence $\boldsymbol{x}^*$, is short by the last assertion of Theorem~\ref{oc:thm:dim3}(b). Otherwise $s(\boldsymbol\eta^*)>0$, so the rational vector $\boldsymbol\eta^*$ is nonzero. By Lemma~\ref{adp:lem:basic}(iii), $z(\boldsymbol\eta^*)\ne0$. So $N(\boldsymbol\eta^*)>0$.
\end{proof}

The same pieces show that optimal values are short whenever $\dim\rec(P)\le3$. This bounds the binary search for the optimal value in Subsection~\ref{adp:sec:np}.

\begin{corollary}[Short optimal values for $\dim\rec(P)\le3$]\label{oc:cor:shortvalues}
Let $P\subseteq\R^n$ be a rational polyhedron with $\dim\rec(P)\le3$, for any $n$, and let $f$ be a rational cubic, bounded below on $P\cap\Z^n\ne\varnothing$. Then the optimal value has encoding length polynomial in $\varphi$, independently of $n$.
\end{corollary}

\begin{proof}
Let $\boldsymbol p+R\Z^k_+$ be a piece of Lemma~\ref{lem:cover} that contains a minimizer, where $k\le3$, and put $g(\boldsymbol u)=f(\boldsymbol p+R\boldsymbol u)$. If $k\le2$, then $g$ has a short minimizer by Lemma~\ref{adp:lem:lowdim}. If $k=3$, Theorem~\ref{oc:thm:dim3} applies to $g$. If $g$ has a short minimizer, the value is $g$ at a short point. Otherwise, $g$ is in alternative (b), and by its last assertion every minimizer has $s(\boldsymbol\eta)>0$, so $\boldsymbol\eta$ is a nonzero rational vector, $z(\boldsymbol\eta)\ne0$ by Lemma~\ref{adp:lem:basic}(iii), and $N(\boldsymbol\eta)=s(\boldsymbol\eta)|z(\boldsymbol\eta)|^2>0$, so the minimum exceeds $c_0$. It lies in $[c_0,f(\boldsymbol{x}_0)]\cap q_f^{-1}\Z$, where $q_f$ clears the denominators of $f$ and $\boldsymbol{x}_0$ is a short feasible point, which exists by \cite[Corollary~17.1b]{Schrijver}. So the value is short.
\end{proof}

% Part of repository-root main.tex. Stable labels are shared across these files.
\subsection{Certificates by repeated squaring}\label{adp:sec:compact}

This subsection bounds the size of a repeated-squaring program in terms of the lattice data, the norm of the represented vector, and its logarithmic size, and shows how to verify the required properties without expanding the vector. A minimizer of a cubic Pell form can require exponentially many bits, like a large Pell solution. Writing it as a short vector times a power of $\boldsymbol\varepsilon_0$ does not help, because $\boldsymbol\varepsilon_0$ itself can require exponentially many bits. The minimizer can nevertheless be written down by a short repeated-squaring program: start from a short matrix $M(\boldsymbol\delta_0)$, and repeatedly square and multiply by a short correction matrix $M(\boldsymbol\delta_j)$, as in fast exponentiation.

Lemma~\ref{adp:lem:moderate} and Lemma~\ref{adp:lem:pellcert}(iii) will control the represented vector so that these bounds give certificates of polynomial size in the original instance length.

\begin{definition}[Repeated-squaring program]\label{adp:def:compact}
A \emph{repeated-squaring program} for $\widehat{\boldsymbol y}\in\Q^3\setminus\{\boldsymbol0\}$ is a sequence of nonzero vectors $\boldsymbol\delta_0,\dots,\boldsymbol\delta_k\in\Q^3$ with
\[
 \boldsymbol\gamma_0=\boldsymbol\delta_0,\qquad M(\boldsymbol\gamma_j)=M(\boldsymbol\gamma_{j-1})^2M(\boldsymbol\delta_j)\quad(1\le j\le k),\qquad \boldsymbol\gamma_k=\widehat{\boldsymbol y} .
\]
Here $\widehat{\boldsymbol y}$ is the vector represented by the program, while $\boldsymbol\gamma_j$ are its intermediate vectors and $\boldsymbol\delta_j$ are the supplied correction vectors. The hat indicates the represented output; it does not denote an approximation. Its \emph{length} is $k$, and its \emph{size} is the total encoding length of the $\boldsymbol\delta_j$.
\end{definition}

For example, a program of length two represents $M(\widehat{\boldsymbol y})=M(\boldsymbol\delta_0)^4M(\boldsymbol\delta_1)^2M(\boldsymbol\delta_2)$. Such representations of algebraic numbers are studied in \cite{BTW,Thiel}. Repeated squaring allows a short list to specify a large vector, but an arbitrary list need not be efficiently verifiable. The next theorem supplies programs whose intermediate determinants and denominators are controlled, and Lemma~\ref{adp:lem:verify} uses these controls.

\begin{theorem}[Short programs exist]\label{adp:thm:compact}
Let $\mathcal O$ be a multiplicative lattice with basis matrix $B$, let $\sigma$ be the total encoding length of $h$ and $B$, and let $\boldsymbol 0\ne\widehat{\boldsymbol y}\in\mathcal O$. Put $k=\lceil\log_2(\norm{\Log\widehat{\boldsymbol y}}_\infty+2)\rceil$ and $H=3\log M_{\mathcal O}+|\log|N(\widehat{\boldsymbol y})||$. Then $\widehat{\boldsymbol y}$ has a repeated-squaring program $\boldsymbol\delta_0,\dots,\boldsymbol\delta_k$ with the following properties:
\begin{enumerate}[label=(\roman*)]
\item $\boldsymbol\gamma_j\in\mathcal O$ for all $j$, and $1\le|N(\boldsymbol\gamma_j)|\le M_{\mathcal O}$ for $j<k$;
\item $\norm{\Log\boldsymbol\gamma_0}_\infty\le1+2H$ and $\norm{\Log\boldsymbol\delta_j}_\infty\le2H$ for $j\ge1$;
\item $\boldsymbol\delta_0\in\mathcal O$ and $N(\boldsymbol\gamma_{j-1})^2\boldsymbol\delta_j\in\mathcal O$ for $j\ge1$.
\end{enumerate}
In particular, every $\boldsymbol\delta_j$ has encoding length polynomial in $\sigma$ and $H$, and the program has size polynomial in $\sigma$, $H$ and $\log(\norm{\Log\widehat{\boldsymbol y}}_\infty+2)$.
\end{theorem}

\begin{proof}
The proof uses Lemma~\ref{adp:lem:minkowski} to choose $\boldsymbol\gamma_{j-1}$ so that each coordinate of $\Log\boldsymbol\gamma_{j-1}$ is close to half the corresponding coordinate of $\Log\boldsymbol\gamma_j$. The vector $\boldsymbol\gamma_{j-1}$ need not have short coordinates. Instead, dividing $\boldsymbol\gamma_j$ by its square, using the multiplication $\ast$, gives the correction $\boldsymbol\delta_j$, whose encoding length we bound below.

\emph{Constructing the program.} We first construct the program and prove (i)--(iii). Put $\boldsymbol\gamma_k=\widehat{\boldsymbol y}$, and construct $\boldsymbol\gamma_{k-1},\dots,\boldsymbol\gamma_0$ downward. Given $\boldsymbol\gamma_j$, apply Lemma~\ref{adp:lem:minkowski} with $(t_0,t_1)=\frac12\Log\boldsymbol\gamma_j$ to obtain $\boldsymbol\gamma_{j-1}\in\mathcal O$ with $1\le|N(\boldsymbol\gamma_{j-1})|\le M_{\mathcal O}$ and $\Log\boldsymbol\gamma_{j-1}=\frac12\Log\boldsymbol\gamma_j+\boldsymbol{v}^{(j)}$. Here $t_0+2t_1=\frac12\log|N(\boldsymbol\gamma_j)|$, so
\[
 \norm{\boldsymbol{v}^{(j)}}_\infty\le2\log M_{\mathcal O}+|\log|N(\boldsymbol\gamma_j)||\le H .
\]
Define $\boldsymbol\delta_0=\boldsymbol\gamma_0$ and $\boldsymbol\delta_j=\boldsymbol\gamma_j\ast\boldsymbol\gamma_{j-1}^{-1}\ast\boldsymbol\gamma_{j-1}^{-1}$. Then the program reproduces $\widehat{\boldsymbol y}$, (i) holds, and $\Log\boldsymbol\delta_j=\Log\boldsymbol\gamma_j-2\Log\boldsymbol\gamma_{j-1}=-2\boldsymbol{v}^{(j)}$. Unrolling the recursion gives
\[
 \Log\boldsymbol\gamma_0=2^{-k}\Log\widehat{\boldsymbol y}+\sum_{j=1}^k2^{-(j-1)}\boldsymbol{v}^{(j)},
\]
so $\norm{\Log\boldsymbol\gamma_0}_\infty\le2^{-k}\norm{\Log\widehat{\boldsymbol y}}_\infty+2H\le1+2H$. This proves (ii). For (iii), $\boldsymbol\delta_0=\boldsymbol\gamma_0\in\mathcal O$, and \eqref{adp:eq:adjugate} gives $N(\boldsymbol\gamma_{j-1})^2\boldsymbol\delta_j=\boldsymbol\gamma_j\ast\boldsymbol\gamma_{j-1}^\#\ast\boldsymbol\gamma_{j-1}^\#\in\mathcal O$.

\emph{Bounding the correction vectors.} For the size bound, let $E$ be the matrix defined before Lemma~\ref{adp:lem:minkowski}. Its entries are at most $(1+\max_i|h_i|)^2$ in absolute value, by Cauchy's bound on the roots of $h$ \cite[Problem~5.6.P27]{HornJohnson}, and $|\det E|=\frac12\sqrt{|\operatorname{disc}h|}\ge\frac12$ by Lemma~\ref{adp:lem:minkowski}. So $E^{-1}=\operatorname{adj}(E)/\det E$ has entries at most $2^{\operatorname{poly}(\sigma)}$. Hence a vector of $\mathcal O$ with $|s|,|z|\le e^{\beta}$ has coordinates bounded by $2^{\operatorname{poly}(\sigma)}e^{\beta}$, and denominators dividing the common denominator of $B$. By (ii) and (iii), this applies to $\boldsymbol\delta_0$ with $\beta=1+2H$, and to $N(\boldsymbol\gamma_{j-1})^2\boldsymbol\delta_j$ with $\beta=2H+2\log M_{\mathcal O}$. Moreover, $N(\boldsymbol\gamma_{j-1})^2\le M_{\mathcal O}^2$. Hence every $\boldsymbol\delta_j$ has encoding length polynomial in $\sigma$ and $H$. Since the program consists of $k+1\le\log_2(\norm{\Log\widehat{\boldsymbol y}}_\infty+2)+2$ vectors, its size is polynomial in $\sigma$, $H$ and $\log(\norm{\Log\widehat{\boldsymbol y}}_\infty+2)$.
\end{proof}

The verifier of the next lemma never expands the program. Instead, for each $j$, it keeps a Hermite normal form basis of the column lattice $\boldsymbol\gamma_j\ast\mathcal O$ of $M(\boldsymbol\gamma_j)B$, a residue representative, and approximations to two logarithms. By \eqref{adp:eq:index}, the lattice index gives $|N(\boldsymbol\gamma_j)|$ exactly. The intermediate index checks are essential: they keep the computation polynomial even for a malformed program. For a multiplicative lattice $\mathcal O$ with basis matrix $B$, they compare the index with the cutoff $B_{\mathcal O}:=|\operatorname{disc}h|\,|\det B|$.

\begin{lemma}[Verifying a program]\label{adp:lem:verify}
Let $\mathcal O$ be a multiplicative lattice with basis matrix $B$, and let $\sigma$ be the total encoding length of $h$ and $B$. There is an algorithm with the following specification, running in time polynomial in $\sigma$, the size of the program, $\log\nu$ and the requested precision $q$ (equivalently, $q$ is supplied in unary).

Its input is $B$, nonzero $\boldsymbol\delta_0,\dots,\boldsymbol\delta_k\in\Q^3$, an integer $\nu\ge1$ and an integer $q\ge1$.

It computes the lattices $\Lambda_0=\boldsymbol\delta_0\ast\mathcal O$ and $\Lambda_j=\boldsymbol\delta_j\ast(\Lambda_{j-1}\ast\Lambda_{j-1})$, and checks that each $\Lambda_j$ is contained in $\mathcal O$ and that the index $[\mathcal O:\Lambda_j]$ is at most $B_{\mathcal O}$ for $j<k$, rejecting as soon as a check fails. Every repeated-squaring program of Theorem~\ref{adp:thm:compact} for $\mathcal O$ passes the checks. If the checks pass, then:
\begin{enumerate}[label=(\roman*)]
\item $\Lambda_j=\boldsymbol\gamma_j\ast\mathcal O$ for all $j$. In particular, $\boldsymbol\gamma_k\in\mathcal O$ and $|N(\boldsymbol\gamma_k)|=[\mathcal O:\Lambda_k]$;
\item the sign of $N(\boldsymbol\gamma_k)$ is the sign of $s(\boldsymbol\delta_k)$;
\item the algorithm outputs $\boldsymbol r\in\mathcal O$ with $\boldsymbol\gamma_k\equiv\boldsymbol r\pmod{\nu\mathcal O}$;
\item the algorithm outputs $\Log\boldsymbol\gamma_k=\sum_{j=0}^k2^{k-j}\Log\boldsymbol\delta_j$ to absolute precision $2^{-q}$.
\end{enumerate}
\end{lemma}

\begin{proof}
(i) \emph{Lattice identities and running time.} By induction: $\Lambda_0=\boldsymbol\gamma_0\ast\mathcal O$, and $\Lambda_j=\boldsymbol\delta_j\ast(\boldsymbol\gamma_{j-1}\ast\mathcal O)\ast(\boldsymbol\gamma_{j-1}\ast\mathcal O)=\boldsymbol\gamma_j\ast\mathcal O$, since $\mathcal O\ast\mathcal O=\mathcal O$ (as $\boldsymbol e_0\in\mathcal O$). As $\boldsymbol e_0\in\mathcal O$, $\boldsymbol\gamma_k\in\Lambda_k\subseteq\mathcal O$, and \eqref{adp:eq:index} gives the determinant.

\emph{Encoding bounds.} The Hermite normal forms keep all intermediate lattices of polynomial size, because the index $[\mathcal O:\Lambda_{j-1}]$ is at most $B_{\mathcal O}$ for $j-1<k$, and $B_{\mathcal O}=|\operatorname{disc}h|\,|\det B|$ has encoding length polynomial in $\sigma$.

The last lattices $\Lambda_k$ and $\nu\Lambda_k$, whose indices in $\mathcal O$ are $|N(\boldsymbol\gamma_k)|$ and $\nu^3|N(\boldsymbol\gamma_k)|$, respectively, are computed once from nine generators of polynomial size. Their Hermite normal forms have polynomial size \cite{KannanBachem}, and their indices are bounded by Hadamard's inequality \cite[Corollary~7.8.3]{HornJohnson}.

(ii) \emph{The sign.} $s(\boldsymbol\gamma_k)=s(\boldsymbol\gamma_{k-1})^2s(\boldsymbol\delta_k)$ (for $k=0$, $\boldsymbol\gamma_0=\boldsymbol\delta_0$), and $N=s|z|^2$ has the sign of $s$.

(iii) \emph{The residue.} Put $\boldsymbol r_0=\boldsymbol\delta_0\in\Lambda_0$. Suppose $\boldsymbol r_{j-1}\in\Lambda_{j-1}$ and $\boldsymbol\gamma_{j-1}-\boldsymbol r_{j-1}\in\nu\Lambda_{j-1}$. Then
\[
 \boldsymbol\gamma_j-\boldsymbol\delta_j\ast\boldsymbol r_{j-1}\ast\boldsymbol r_{j-1}=\boldsymbol\delta_j\ast(\boldsymbol\gamma_{j-1}-\boldsymbol r_{j-1})\ast(\boldsymbol\gamma_{j-1}+\boldsymbol r_{j-1})\in\nu\Lambda_j,
\]
and $\boldsymbol\delta_j\ast\boldsymbol r_{j-1}\ast\boldsymbol r_{j-1}\in\Lambda_j$. Reducing it modulo the lattice $\nu\Lambda_j$ gives a short $\boldsymbol r_j\in\Lambda_j$ with $\boldsymbol\gamma_j-\boldsymbol r_j\in\nu\Lambda_j$. At the end, $\nu\Lambda_k\subseteq\nu\mathcal O$.

(iv) \emph{The logarithms.} $\Log$ is a homomorphism, by Lemma~\ref{adp:lem:basic}(ii).
Each $\Log\boldsymbol\delta_j$ is computed to precision $2^{-q-k-1}$. The error in either coordinate of the weighted sum is at most
\[
 \sum_{j=0}^k2^{k-j}2^{-q-k-1}<2^{-q}.
\]
These approximations take polynomial time. The positive algebraic numbers
$|s(\boldsymbol\delta_j)|$ and $|z(\boldsymbol\delta_j)|$ have bounded degree
and polynomial encoding length. Fact~\ref{lem:separation} bounds them away
from zero, so polynomially many bits of absolute precision suffice for the
required relative precision. To compute a logarithm, scale its positive
argument by a power of two into $[1,2]$ and use
$\log v=2\sum_{i\ge0}((v-1)/(v+1))^{2i+1}/(2i+1)$.
The ratio has absolute value at most $1/3$, so the series converges
geometrically; the same series computes $\log2$. The required number of
terms and arithmetic precision are polynomial in the input length and
$q+k$.

\emph{Acceptance of the constructed programs.} Finally, we show that every program of Theorem~\ref{adp:thm:compact} passes the checks. By Theorem~\ref{adp:thm:compact}(i), $\boldsymbol\gamma_j\in\mathcal O$ for all $j$, and $|N(\boldsymbol\gamma_j)|\le M_{\mathcal O}$ for $j<k$. As in (i), $\Lambda_j=\boldsymbol\gamma_j\ast\mathcal O$, which is contained in $\mathcal O$ because $\mathcal O\ast\mathcal O\subseteq\mathcal O$, and has index $|N(\boldsymbol\gamma_j)|$ by \eqref{adp:eq:index}. Since $|\operatorname{disc}h|\ge1$, we have $B_{\mathcal O}=|\operatorname{disc}h|\,|\det B|\ge\frac2\pi\sqrt{|\operatorname{disc}h|}\,|\det B|=M_{\mathcal O}$. So the index checks pass for $j<k$.
\end{proof}

% Part of repository-root main.tex. Stable labels are shared across these files.
\subsection{Membership in NP and optimal values}\label{adp:sec:np}

This subsection proves parts~(i) and~(iii) of Theorem~\ref{thm:optimization}: cubic integer threshold feasibility in dimension three is in NP, and optimal values and compact representations of optimizers are computable in $\mathrm{FP}^{\mathrm{NP}}$. Once threshold feasibility is in NP, the short-value bound of Corollary~\ref{oc:cor:shortvalues} permits binary search with polynomially many oracle calls.

By Corollary~\ref{oc:cor:dim3P}, a feasible bounded-below instance either has a short minimizer or is a cubic Pell form in rational coordinates. In the second case, the certificate is a Pell certificate (Definition~\ref{adp:def:pellcert}): the data of the cubic Pell form and a repeated-squaring program for a lattice vector $\widehat{\boldsymbol y}$. The point that $\widehat{\boldsymbol y}$ encodes may lie outside $P$, so the certificate checks instead that the zero direction lies in the interior of $\rec(P)$. Lemma~\ref{adp:lem:orbit} then moves this point into $P$ without changing its value (Lemma~\ref{adp:lem:pellcert}). For compact representations of optimizers, the feasibility test of Lemma~\ref{adp:lem:pellcert}(iv) checks in addition that the encoded point itself lies in $P$.

\begin{definition}[Pell certificate]\label{adp:def:pellcert}
Let $P=\{\boldsymbol x\in\R^3:A\boldsymbol x\le\boldsymbol b\}$ be a rational polyhedron, let $f$ be a rational cubic, and let $\tau\in\Q$. For a monic $h\in\Z[\lambda]$ of degree three with no rational root and negative discriminant (so $h$ is irreducible, as in Definition~\ref{adp:def:pellform}), an invertible $C\in\Q^{3\times3}$ and $\boldsymbol\xi\in\Q^3$, let $N$ be the cubic Pell form of $h$ and $\mathcal M=C\Z^3$. Let $q_0$ and $m$ be the least positive integers with $q_0(\mathcal M\ast\mathcal M)\subseteq\mathcal M$ and $m\boldsymbol\xi\in\mathcal M$, and let $\mathcal O=\Z\boldsymbol e_0+q_0\mathcal M$, a multiplicative lattice by Lemma~\ref{adp:lem:multlattice}(iii), and $\mathcal L=q_0m\mathcal M$. A \emph{Pell certificate} for $(f,P,\tau)$ consists of such $h$, $C$ and $\boldsymbol\xi$, together with $c_N\in\Q_{>0}$, $c_0\in\Q$ and nonzero $\boldsymbol\delta_0,\dots,\boldsymbol\delta_k\in\Q^3$, such that:
\begin{enumerate}[label=(\alph*)]
\item $f(\boldsymbol x)=c_N N(C\boldsymbol x-\boldsymbol\xi)+c_0$ for all $\boldsymbol x\in\R^3$;
\item $A_i\boldsymbol d^\star<0$ for every nonzero row $A_i$ of $A$, where $\boldsymbol d^\star=C^{-1}\boldsymbol y^\star$;
\item $\boldsymbol\delta_0,\dots,\boldsymbol\delta_k$ pass the checks of Lemma~\ref{adp:lem:verify} for $\mathcal O$, and $\widehat{\boldsymbol y}=\boldsymbol\gamma_k$ satisfies $\widehat{\boldsymbol y}\equiv-q_0m\boldsymbol\xi\pmod{\mathcal L}$ and $0<N(\widehat{\boldsymbol y})\le(q_0m)^3(\tau-c_0)/c_N$.
\end{enumerate}
\end{definition}

The next lemma finds, in an orbit of Pell solutions, a point with prescribed bounds on $s$ and $z$ whose logarithmic size is controlled by the encoding length. Lemma~\ref{adp:lem:pellcert}(iii) uses it to build Pell certificates.

\begin{lemma}[Orbit points of moderate size]\label{adp:lem:moderate}
Let $h$, $C$ and $\boldsymbol\xi$ be as in Definition~\ref{adp:def:pellcert}, of encoding length at most $\sigma$, let $N$, $\mathcal M$, $q_0$, $m$ and $\mathcal O$ be as there, and let $\Gamma=\mathcal M-\boldsymbol\xi$. Let $\boldsymbol\varepsilon$ be the Pell solution of Lemma~\ref{adp:lem:regulator}(i) for $\mathcal O$ and $m$. Let $\boldsymbol\eta^*\in\Gamma$ with $0<N(\boldsymbol\eta^*)\le\bar N$, and let $S,Z_1>0$. Then, for some $j\in\Z$, the vector $\boldsymbol\eta=M(\boldsymbol\varepsilon)^j\boldsymbol\eta^*$ lies in $\Gamma$ and satisfies $N(\boldsymbol\eta)=N(\boldsymbol\eta^*)$, $s(\boldsymbol\eta)\ge S$, $|z(\boldsymbol\eta)|\le Z_1$ and
\[
 \norm{\Log\boldsymbol\eta}_\infty\le2^{\operatorname{poly}(\sigma)}+2|\log\bar N|+|\log S|+2|\log Z_1| .
\]
\end{lemma}

\begin{proof}
We first choose $j$ and bound $\norm{\Log\boldsymbol\eta}_\infty$ in terms of $N(\boldsymbol\eta^*)$. The integers $q_0$ and $m$ are the least common denominators of the entries of the vectors $C^{-1}(C\boldsymbol e_i\ast C\boldsymbol e_j)$, $0\le i,j\le2$, and of $C^{-1}\boldsymbol\xi$, so they have encoding length polynomial in $\sigma$. By Lemma~\ref{adp:lem:multlattice}(iii), $\mathcal O$ is a multiplicative lattice with $\mathcal O\ast\mathcal M\subseteq\mathcal M$, and it has a basis of encoding length polynomial in $\sigma$. So $\log s(\boldsymbol\varepsilon)\le m^3\,2^{\operatorname{poly}(\sigma)}=2^{\operatorname{poly}(\sigma)}$ by Lemma~\ref{adp:lem:regulator}(i). Put $N^*=N(\boldsymbol\eta^*)$, so that $s(\boldsymbol\eta^*)>0$, and $\boldsymbol\eta_j=M(\boldsymbol\varepsilon)^j\boldsymbol\eta^*$ for $j\in\Z$. By Lemma~\ref{adp:lem:regulator}(ii), $\boldsymbol\eta_j\in\Gamma$, $N(\boldsymbol\eta_j)=N^*$, $s(\boldsymbol\eta_j)=s(\boldsymbol\varepsilon)^js(\boldsymbol\eta^*)$ and $|z(\boldsymbol\eta_j)|^2=N^*/s(\boldsymbol\eta_j)$. So the conditions $s(\boldsymbol\eta_j)\ge S$ and $|z(\boldsymbol\eta_j)|\le Z_1$ both hold exactly when $s(\boldsymbol\eta_j)\ge S':=\max\{S,N^*/Z_1^2\}$. Let $j$ be the least integer with this property, and let $\boldsymbol\eta=\boldsymbol\eta_j$. Then $S'\le s(\boldsymbol\eta)<S's(\boldsymbol\varepsilon)$ and $2\log|z(\boldsymbol\eta)|=\log N^*-\log s(\boldsymbol\eta)$. Hence
\[
 \norm{\Log\boldsymbol\eta}_\infty\le|\log S'|+|\log N^*|+\log s(\boldsymbol\varepsilon)\le|\log S|+2|\log N^*|+2|\log Z_1|+\log s(\boldsymbol\varepsilon).
\]

It remains to bound $|\log N^*|$. Since $m\boldsymbol\eta^*=m(\boldsymbol\eta^*+\boldsymbol\xi)-m\boldsymbol\xi\in\mathcal M=C\Z^3$, the number $m^3N^*=N(m\boldsymbol\eta^*)$ is a positive value of the cubic form $\boldsymbol u\mapsto N(C\boldsymbol u)$ at an integer point. So $m^3N^*\ge1/q_N$, where $q_N$ is a common denominator of the coefficients of this form, of encoding length polynomial in $\sigma$. Together with $N^*\le\bar N$, this gives $|\log N^*|\le|\log\bar N|+\log(m^3q_N)$, and the claim follows.
\end{proof}

In the following lemma, parts (i)--(iii) distinguish polynomial-time verification, soundness, and existence of short certificates. Part (iv) adds a test for feasibility of the particular point represented by the program.

\begin{lemma}[Pell certificates]\label{adp:lem:pellcert}
Let $P$, $f$ and $\tau$ be as in Definition~\ref{adp:def:pellcert}.
\begin{enumerate}[label=(\roman*)]
\item Whether given data form a Pell certificate for $(f,P,\tau)$ can be decided in time polynomial in $\varphi$ and the encoding length of the data.
\item If $(f,P,\tau)$ has a Pell certificate, then $\boldsymbol x=C^{-1}(\widehat{\boldsymbol y}/(q_0m)+\boldsymbol\xi)$ is an integer vector with $f(\boldsymbol x)\le\tau$. If moreover $P\ne\varnothing$, then $f(\boldsymbol x')\le\tau$ for some $\boldsymbol x'\in P\cap\Z^3$.
\item Let $f(\boldsymbol x)=c_N N(C\boldsymbol x-\boldsymbol\xi)+c_0$ be a cubic Pell form in rational coordinates whose data $h,C,\boldsymbol\xi,c_N,c_0$ satisfy condition~(b) of Definition~\ref{adp:def:pellcert}. Suppose that $c_N N(\boldsymbol\eta^*)+c_0\le\tau$ for some $\boldsymbol\eta^*\in C\Z^3-\boldsymbol\xi$ with $N(\boldsymbol\eta^*)>0$, and let $S,Z_1>0$. Then $(f,P,\tau)$ has a Pell certificate with these $h,C,\boldsymbol\xi,c_N,c_0$ such that $\boldsymbol\eta=\widehat{\boldsymbol y}/(q_0m)$ satisfies $N(\boldsymbol\eta)=N(\boldsymbol\eta^*)$, $s(\boldsymbol\eta)\ge S$ and $|z(\boldsymbol\eta)|\le Z_1$. Its encoding length is polynomial in $\varphi$, the encoding length of these data, $|\log S|$ and $|\log Z_1|$.
\item There is an algorithm, the \emph{feasibility test}, that takes a Pell certificate for $(f,P,\tau)$ and rationals $S,Z_1>0$, and accepts or rejects in time polynomial in $\varphi$ and the encoding length of its input. If it accepts, then the integer vector $\boldsymbol x$ of (ii) lies in $P$. If moreover $P\ne\varnothing$, there is a rational $S_0>0$, of encoding length polynomial in $\varphi$ and the encoding length of $h$, $C$ and $\boldsymbol\xi$, such that the test accepts whenever $Z_1=1$, $S\ge S_0$, and $\boldsymbol\eta=\widehat{\boldsymbol y}/(q_0m)$ satisfies $s(\boldsymbol\eta)\ge2S$ and $|z(\boldsymbol\eta)|\le1/2$.
\end{enumerate}
\end{lemma}

\begin{proof}
(i) \emph{Polynomial-time verification.} We first show that the data can be checked in polynomial time. Since $h$ is monic, a rational root of $h$ is an integer, so it suffices to approximate the real roots of $h$ to within $1/4$ and to test the nearest integers. The sign of the discriminant is computed from the coefficients of $h$.

\emph{Lattice data.} The integers $q_0$ and $m$ are the least common denominators of the entries of the vectors $C^{-1}(C\boldsymbol e_i\ast C\boldsymbol e_j)$, $0\le i,j\le2$, and of $C^{-1}\boldsymbol\xi$, respectively. Here $\boldsymbol e_0,\boldsymbol e_1,\boldsymbol e_2$ are the coordinate vectors defined in Section~\ref{adp:sec:prelim}. Bases of $\mathcal O$ and $\mathcal L$ are computed by Hermite normal form \cite{KannanBachem}. Since $\mathcal L\subseteq q_0\mathcal M\subseteq\mathcal O$, the index $\nu=[\mathcal O:\mathcal L]$ is computed in the same way, and it satisfies $\nu\mathcal O\subseteq\mathcal L$.

Condition~(a) is checked by comparing the coefficients of two cubic polynomials.

In condition~(b), the entries of $\boldsymbol y^\star$ are rational functions of the real root $\theta_0$ of $h$ with short coefficients (Lemma~\ref{adp:lem:basic}(iv)). So each $A_i\boldsymbol d^\star$ is a short element of $\Q(\theta_0)$, and its sign is decided by approximating $\theta_0$ to polynomially many bits, by Fact~\ref{lem:separation}.

For condition~(c), Lemma~\ref{adp:lem:verify} gives $|N(\widehat{\boldsymbol y})|$, its sign, and a vector $\boldsymbol r\in\mathcal O$ with $\widehat{\boldsymbol y}\equiv\boldsymbol r\pmod{\nu\mathcal O}$. Since $\nu\mathcal O\subseteq\mathcal L$, the congruence in condition~(c) holds if and only if $\boldsymbol r+q_0m\boldsymbol\xi\in\mathcal L$.

(ii) \emph{Soundness.} Put $\boldsymbol\eta=\widehat{\boldsymbol y}/(q_0m)$. By condition~(c), $\widehat{\boldsymbol y}+q_0m\boldsymbol\xi\in\mathcal L=q_0m\mathcal M$, so $\boldsymbol\eta+\boldsymbol\xi\in\mathcal M=C\Z^3$, that is, $\boldsymbol x\in\Z^3$. Moreover, $0<N(\boldsymbol\eta)=N(\widehat{\boldsymbol y})/(q_0m)^3\le(\tau-c_0)/c_N$, so $f(\boldsymbol x)=c_N N(\boldsymbol\eta)+c_0\le\tau$ by condition~(a).

Now let $P\ne\varnothing$. Since $N=s|z|^2$, we have $s(\boldsymbol\eta)>0$. By condition~(a), $f$ is a cubic Pell form in rational coordinates with zero direction $\boldsymbol d^\star$. Since $\rec(P)=\{\boldsymbol d:A\boldsymbol d\le\boldsymbol0\}$, condition~(b) gives $\boldsymbol d^\star\in\intr\rec(P)$. So Lemma~\ref{adp:lem:orbit}, applied to $\boldsymbol\eta\in C\Z^3-\boldsymbol\xi$, gives points $\boldsymbol x_j\in P\cap\Z^3$ with $f(\boldsymbol x_j)=c_N N(\boldsymbol\eta)+c_0\le\tau$.

(iii) \emph{Existence of short certificates.} Let $\mathcal M$, $q_0$, $m$, $\mathcal O$ and $\mathcal L$ be as in Definition~\ref{adp:def:pellcert}. By Lemma~\ref{adp:lem:moderate} with $\bar N=(\tau-c_0)/c_N$, there is $\boldsymbol\eta\in C\Z^3-\boldsymbol\xi$ with $N(\boldsymbol\eta)=N(\boldsymbol\eta^*)$, $s(\boldsymbol\eta)\ge S$, $|z(\boldsymbol\eta)|\le Z_1$ and $\norm{\Log\boldsymbol\eta}_\infty\le2^{\operatorname{poly}(\varphi')}+|\log S|+2|\log Z_1|$, where $\varphi'$ is $\varphi$ plus the encoding length of the data.

The vector $\widehat{\boldsymbol y}=q_0m\boldsymbol\eta$ lies in $q_0\mathcal M\subseteq\mathcal O$, since $m\boldsymbol\eta=m(\boldsymbol\eta+\boldsymbol\xi)-m\boldsymbol\xi\in\mathcal M$. It satisfies $\widehat{\boldsymbol y}+q_0m\boldsymbol\xi=q_0m(\boldsymbol\eta+\boldsymbol\xi)\in\mathcal L$ and $1\le N(\widehat{\boldsymbol y})\le(q_0m)^3(\tau-c_0)/c_N$.

\emph{Program size.} By Theorem~\ref{adp:thm:compact}, it has a repeated-squaring program of size polynomial in $\varphi'$, $|\log S|$ and $|\log Z_1|$. This program passes the checks of Lemma~\ref{adp:lem:verify}, so condition~(c) holds.

(iv) \emph{Feasibility of the represented point.} We first describe the test. Let $\mathcal Z=\{\boldsymbol\eta:s(\boldsymbol\eta)\ge S,\ |z(\boldsymbol\eta)|\le Z_1\}$. By Lemma~\ref{adp:lem:basic}(ii), for $\boldsymbol x=C^{-1}(\boldsymbol\eta+\boldsymbol\xi)$ each inequality $A_i\boldsymbol x\le b_i$ of $P$ becomes $\alpha_is(\boldsymbol\eta)+\beta_iz(\boldsymbol\eta)+\bar\beta_i\bar z(\boldsymbol\eta)\le b_i'$, with $\alpha_i=A_i\boldsymbol d^\star$, $\beta_i\in\C$ and $b_i'=b_i-A_iC^{-1}\boldsymbol\xi$. Since $s(\boldsymbol\eta)$ and $z(\boldsymbol\eta)$ take all values in $\R\times\C$, this inequality holds on $\mathcal Z$ if and only if $\alpha_i\le0$ and $\alpha_iS+2|\beta_i|Z_1\le b_i'$. The test first checks these conditions, which we call (T1).

Each of the numbers $\alpha_i$ and $\alpha_iS+2|\beta_i|Z_1-b_i'$ is real and uniquely specified by a short first-order formula, so by Fact~\ref{oc:fact:definable} it is either $0$ or at least $2^{-\operatorname{poly}}$ in absolute value, where the polynomial is in the encoding length of the input. So its sign is decided by approximation.

It then computes $\Log\widehat{\boldsymbol y}$ by Lemma~\ref{adp:lem:verify}(iv), and $\log(q_0m)$, $\log(2S)$ and $\log(Z_1/2)$, all to precision $0.01$. Finally, it checks that these approximations satisfy $\log s(\widehat{\boldsymbol y})-\log(q_0m)\ge\log(2S)-0.1$ and $\log|z(\widehat{\boldsymbol y})|-\log(q_0m)\le\log(Z_1/2)+0.1$, which we call (T2). Each of these inequalities combines three approximations, so its error is at most $0.03$. In both directions, this error is absorbed by the margin $0.1$.

\emph{Soundness of the feasibility test.} Next, we show that acceptance implies $\boldsymbol x\in P$. Check (T2) gives $\log s(\boldsymbol\eta)\ge\log(2S)-0.13>\log S$ and $\log|z(\boldsymbol\eta)|\le\log(Z_1/2)+0.13<\log Z_1$, so $\boldsymbol\eta\in\mathcal Z$. Check (T1) then gives $\boldsymbol x=C^{-1}(\boldsymbol\eta+\boldsymbol\xi)\in P$.

\emph{Acceptance under the stated conditions.} Finally, we show that the test accepts under the stated conditions. Let $P\ne\varnothing$ and $Z_1=1$. A zero row $A_i$ has $\alpha_i=0$, $\beta_i=0$ and $b_i'=b_i\ge0$. For a nonzero row, $\alpha_i<0$ by condition~(b), and $\alpha_i$, $|\beta_i|$ and $b_i'$ are short algebraic numbers. Choose
\[
 S_0=\left\lceil\max\left(\{1\}\cup
 \left\{\frac{2|\beta_i|-b_i'}{-\alpha_i}:A_i\ne0\right\}\right)\right\rceil.
\]
Fact~\ref{lem:separation} bounds the numerator magnitudes and bounds
$-\alpha_i$ away from zero, so each ratio, and hence $S_0$, has a
magnitude bound with polynomial binary length. Thus $S_0$ is a positive
integer of the required encoding length. By construction,
$\alpha_iS+2|\beta_i|\le b_i'$ for every row and every $S\ge S_0$,
so (T1) passes. If moreover $s(\boldsymbol\eta)\ge2S$ and $|z(\boldsymbol\eta)|\le1/2$, then the approximations differ from the true values by at most $0.03$, so (T2) passes.
\end{proof}

We can now prove part~(i) of Theorem~\ref{thm:optimization}.

\begin{proof}[Proof of Theorem~\ref{thm:optimization}(i)]
We first describe the verifier. It runs the algorithm of Theorem~\ref{thm:decision}, which takes polynomial time in dimension three, rejects if $P\cap\Z^3=\varnothing$, and accepts if $f$ is unbounded below. Otherwise it accepts two kinds of certificates. The first is a point $\boldsymbol x\in P\cap\Z^3$ with $f(\boldsymbol x)\le\tau$ and encoding length at most $\Phi'(\varphi)$, for the polynomial $\Phi'$ of Corollary~\ref{oc:cor:dim3P}. The second is a Pell certificate for $(f,P,\tau)$ of encoding length at most $\Phi''(\varphi)$, for a polynomial $\Phi''$ fixed below. By Lemma~\ref{adp:lem:pellcert}(i), the verifier runs in polynomial time. Since $P\ne\varnothing$ at this point, Lemma~\ref{adp:lem:pellcert}(ii) shows that it accepts a Pell certificate only for a yes-instance.

Conversely, we show that every yes-instance has a certificate. Suppose $(f,P,\tau)$ is a yes-instance with $f$ bounded below. If $f$ has a minimizer of encoding length at most $\Phi'(\varphi)$, it is a certificate of the first kind. Otherwise, Corollary~\ref{oc:cor:dim3P} gives short data $h,C,\boldsymbol\xi,c_N,c_0$ with condition~(a) of Definition~\ref{adp:def:pellcert}, and with $\boldsymbol d^\star\in\intr\rec(P)$, which is condition~(b). It also gives $\boldsymbol\eta^*\in C\Z^3-\boldsymbol\xi$ with $N(\boldsymbol\eta^*)>0$ and $c_N N(\boldsymbol\eta^*)+c_0=\min_{P\cap\Z^3}f\le\tau$. By Lemma~\ref{adp:lem:pellcert}(iii) with $S=Z_1=1$, $(f,P,\tau)$ has a Pell certificate of encoding length polynomial in $\varphi$, and we let $\Phi''$ be this polynomial.
\end{proof}

\begin{corollary}[NP-completeness]\label{adp:cor:npc}
Cubic integer threshold feasibility in dimension three is NP-complete. It remains NP-complete when restricted to instances with $P\cap\Z^3\ne\varnothing$ and $f$ bounded below on $P\cap\Z^3$.
\end{corollary}

\begin{proof}
Membership is Theorem~\ref{thm:optimization}(i). Hardness follows from Lemma~\ref{adp:thm:nphard} with $k=1$ and $\tau=1$, whose instances are nonempty and bounded below.
\end{proof}

For part~(iii) of Theorem~\ref{thm:optimization}, certifying the existence of a feasible point is not enough: we must represent a particular feasible optimizer. A Pell certificate may encode a point outside $P$ and establish feasibility only through its orbit. We therefore add the checks of Lemma~\ref{adp:lem:pellcert}(iv), which ensure that the represented point itself lies in $P$.

\begin{definition}[Compact representation]\label{adp:def:comprep}
Let $P\subseteq\R^3$ be a rational polyhedron and let $f$ be a rational cubic, bounded below on $P\cap\Z^3\ne\varnothing$, with optimal value $\tau$. A \emph{compact representation} of an optimizer has one of the following two forms:
\begin{enumerate}[label=(\roman*)]
\item \emph{Explicit representation:} the binary coordinates of a point $\boldsymbol x\in P\cap\Z^3$ with $f(\boldsymbol x)=\tau$.
\item \emph{Compressed representation:} a Pell certificate for $(f,P,\tau)$, together with rationals $S,Z_1>0$ for which the feasibility test of Lemma~\ref{adp:lem:pellcert}(iv) accepts.
\end{enumerate}
\end{definition}

In the compressed case, the repeated-squaring program in the Pell certificate specifies $\widehat{\boldsymbol y}$. The represented point is
\[
 \boldsymbol x=C^{-1}\left(\frac{\widehat{\boldsymbol y}}{q_0m}+\boldsymbol\xi\right),
\]
where $C,q_0,m,\boldsymbol\xi$ are the data specified in Definition~\ref{adp:def:pellcert}. Lemma~\ref{adp:lem:pellcert}(ii) and~(iv) ensure that this point is integer feasible and has value at most $\tau$, hence is an optimizer. The auxiliary data $S,Z_1$ allow feasibility of this particular point to be checked without expanding its coordinates. Given the optimal value $\tau$, the checks take polynomial time in the input and representation lengths; they do not independently certify optimality of $\tau$. We now prove that a representation of polynomial encoding length can always be found with an NP oracle.

\begin{proof}[Proof of Theorem~\ref{thm:optimization}(iii)]
We first compute the optimal value. Compute a short feasible integer point ${\boldsymbol{x}}_0$ using
Lemma~\ref{lem:hullalgorithm}, and let $D_f$ clear the denominators of $f$. By Corollary~\ref{oc:cor:shortvalues}, the value lies in $D_f^{-1}\Z\cap[-2^{\operatorname{poly}(\varphi)},f({\boldsymbol{x}}_0)]$, so binary search with the oracle of Theorem~\ref{thm:optimization}(i) finds it.

Let $\Phi'$ be the polynomial of Corollary~\ref{oc:cor:dim3P}. If an optimizer of encoding length at most $\Phi'(\varphi)$ exists, we construct its explicit representation. For a polynomial-time verifier and a polynomial bound on the length of its certificates, the \emph{prefix-extension problem} asks, given an instance and a string, whether some certificate of the prescribed length that the verifier accepts starts with this string. It is in NP. Querying it once for each bit, with longer and longer prefixes, constructs an accepted certificate. With $\tau$ equal to the optimal value, we first ask whether a feasible point of encoding length at most $\Phi'(\varphi)$ with $f\le\tau$ exists. If so, we construct one in this way, for the verifier that accepts such points.

If no such point exists, we construct a compressed representation. A Pell certificate shows that some point of $P\cap\Z^3$ has value at most $\tau$, but not that the point $\boldsymbol x$ of Lemma~\ref{adp:lem:pellcert}(ii) is feasible. So we now use certificates that consist of a Pell certificate and rationals $S,Z_1>0$, and that pass the feasibility test of Lemma~\ref{adp:lem:pellcert}(iv). By Lemma~\ref{adp:lem:pellcert}(ii) and~(iv), such a certificate gives $\boldsymbol x\in P\cap\Z^3$ with $f(\boldsymbol x)\le\tau$, so $\boldsymbol x$ is an optimizer.

These certificates exist. Let $\boldsymbol\eta^*$ be as in Corollary~\ref{oc:cor:dim3P}(iii), so that $N(\boldsymbol\eta^*)=(\tau-c_0)/c_N$, since $\tau$ is the optimal value. The data of Corollary~\ref{oc:cor:dim3P} satisfy condition~(b) of Definition~\ref{adp:def:pellcert}. Take $Z_1=1$ and $S=S_0$ as in Lemma~\ref{adp:lem:pellcert}(iv). Lemma~\ref{adp:lem:pellcert}(iii), with $2S$ and $1/2$ in place of $S$ and $Z_1$, gives a Pell certificate for which $\boldsymbol\eta=\widehat{\boldsymbol y}/(q_0m)$ satisfies $s(\boldsymbol\eta)\ge2S$ and $|z(\boldsymbol\eta)|\le1/2$. By Lemma~\ref{adp:lem:pellcert}(iv), it passes the feasibility test. Its encoding length, together with that of $S$ and $Z_1$, is at most a polynomial in $\varphi$, and we let $\Phi'''$ be this polynomial. The prefix-extension problem, for the verifier that accepts these certificates, then constructs, bit by bit, the lexicographically first such certificate. The output is this Pell certificate together with $S$ and $Z_1$. Expanding the coordinates of $\boldsymbol x$ may take exponential time.
\end{proof}

The proofs of Theorem~\ref{thm:optimization}(i) and~(iii), together with part~(ii) proved in Subsection~\ref{adp:sec:nphard}, complete the theorem. Corollary~\ref{adp:cor:npc} establishes the NP-completeness stated after it.

% Part of repository-root main.tex. Stable labels are shared across these files.
\section{Conclusion and further questions}\label{sec:open}
Cubic integer unboundedness is polynomial-time decidable in every fixed dimension. In dimension three, threshold feasibility is NP-complete. Its membership in NP rests on the classification by cubic Pell forms and on compact representations, which give polynomial-size certificates although optimizers can need exponentially many bits. With an NP oracle, they also give exact optimal values and compact representations of optimizers. Optimal values are NP-hard to approximate within a factor $2^{c\cdot\varphi}$.

Section~\ref{sec:finiteoptima} gives sufficient conditions for short explicit optimizers, both from growth of the objective and from rationality of its cubic zero cones. These contrast with the large-optimizer construction in Section~\ref{sec:pell-long} and the compact representations of Section~\ref{sec:certificates-three}.

\begin{question}[Values in higher dimension]\label{q:value}
For fixed dimension at least four, do all feasible bounded-below cubic instances have optimal values of polynomial encoding length, and what is the complexity of computing them? Corollary~\ref{oc:cor:shortvalues} answers the first question when $\dim\rec(P)\le3$.
\end{question}
\begin{question}[Compact representations in higher dimension]\label{q:compactopt}
Does every feasible bounded-below cubic instance in fixed dimension at least four have an optimizer with a representation of polynomial size from which feasibility and the objective value can be checked efficiently, as in Definition~\ref{adp:def:comprep}?
\end{question}
\begin{question}[Compact certificates]\label{q:np}
Is cubic threshold feasibility in NP in every fixed dimension at least four? The dimension-three proof uses its classification by cubic Pell forms and does not establish this extension.
\end{question}
\begin{question}[Approximation over the orthant]\label{q:orthant}
Is there a constant $c>0$ such that approximating the optimal value of a cubic over $\Z^3_+$ within a factor $2^{c\cdot\varphi}$ is NP-hard?
\end{question}
\begin{question}[Variable dimension of the recession cone]\label{q:variable}
Is cubic integer unboundedness in NP when the dimension of the recession cone is part of the input?
\end{question}

\begin{question}[Algebraic quadratic coefficients]
Does mixed-integer quadratic feasibility remain in NP, in variable dimension, when the objective coefficients lie in one exactly encoded real number field of fixed degree and the linear constraints are rational? Lemma~\ref{lem:quadratic} fixes the dimension, so its induction does not resolve this question.
\end{question}

\appendix
% Detailed estimates supporting the preliminary statements.
\section{Encoding estimates}\label{app:encoding}
\subsection{Algebraic separation}\label{app:separation}
\begin{proof}[Proof of Fact~\ref{lem:separation}]
This is a standard consequence of the upper and lower Cauchy root bounds; see \cite[Lemma~4.2]{BDH}, which records both bounds and points to \cite[Theorem~10.2]{BPR} for a proof. To connect them to our representation, the nonzero integer polynomial
$R(Y)=\operatorname{Res}_t(p(t),qY-g(t))$ vanishes at $a$. Its degree is at most $D$, and its coefficients have polynomial bit length because its defining determinant has bounded size; see \cite{BPR} for background on resultants. Here is an explicit version of the last step. Factor out any power of $Y$ from $R$, obtaining $S(Y)=\sum_{j=0}^{d}s_jY^j$ with $s_0s_d\ne0$. The nonzero number $a$ remains a root. If $C=\max_j|s_j|\ge1$, the elementary root bound applied to $S$ and its reciprocal polynomial gives
\[
 \frac{1}{1+C}\le |a|\le1+C.
\]
Indeed, for $|z|>1+C$ the leading term of $S(z)$ exceeds the sum of all lower terms in absolute value; the same argument for $Y^dS(1/Y)$ excludes $|a|<(1+C)^{-1}$. Since $\log_2(1+C)$ is polynomial in the representation length, these explicit bounds give the assertion. In particular, a nonzero represented number cannot be arbitrarily close to zero relative to its encoding length.
\end{proof}

\subsection{Eigenvalue bounds}\label{app:eigenvalues}
This is a standard consequence of Cauchy's root bounds
\cite[Lemma~4.2]{BDH} and \cite[Theorem~10.2]{BPR}, applied to an integer
polynomial containing the eigenvalues among its roots. We give the
construction to make the encoding bound explicit; resultant background
can be found in \cite{BPR}.
\begin{proof}[Proof of Fact~\ref{fact:eigenvalue-separation}]
Write $B=G(\theta)/q$, with $q\in\Z_{>0}$, $G$ an integer polynomial matrix of degree less than $e=[\Q(\theta):\Q]\le D$, and $p$ the defining polynomial of $\theta$. The polynomial
\[
 R(t)=\operatorname{Res}_z\bigl(p(z),\det(qtI-G(z))\bigr)
\]
is nonzero and vanishes at every eigenvalue: over the conjugates of $\theta$ it is a nonzero constant times a product of degree-$d$ polynomials with leading coefficient $q^d$. For fixed $d,D$, the determinant and resultant have bounded order, so $R$ has bounded degree and polynomial coefficient bit length. Remove its power of $t$, obtaining $S$ with nonzero constant coefficient. If $S$ is nonconstant and $C$ bounds its coefficient magnitudes, the reciprocal Cauchy bound gives $|\lambda|\ge(1+C)^{-1}$ at every nonzero root. Round this lower bound down to a dyadic number to obtain $\mu$; if $S$ is constant take $\mu=1$. Fact~\ref{lem:separation} supplies $H$. The spectral theorem gives the final assertion.
\end{proof}

\subsection{Approximation and sign preservation}\label{app:sign-preservation}
We give the detailed estimates supporting Proposition~\ref{prop:bounded-box-approximation}. Parts (ii)--(iv) justify its approximation and sign-preservation claims; part (i) records the rounding estimate used in Lemma~\ref{lem:quadratic}.
For fixed dimension $m$, polynomial degree $d$, and coefficient-field
degree $D$, let $p({\boldsymbol{x}})=\sum_{|\boldsymbol{\nu}|\le d}c_{\boldsymbol{\nu}} {\boldsymbol{x}}^{\boldsymbol{\nu}}$ have exactly
encoded algebraic coefficients, and let $T\ge1$ be rational, given in binary.
\begin{enumerate}[label=(\roman*)]
\item A real unit vector ${\boldsymbol{v}}$ has a dyadic approximation ${\boldsymbol{w}}\in2^{-k}\Z^m$
with $\|{\boldsymbol{w}}-{\boldsymbol{v}}\|_2\le\sqrt m\,2^{-k}$. This is coordinatewise rounding;
no computation of ${\boldsymbol{v}}$ is asserted. Dirichlet's simultaneous approximation
theorem is a different, stronger denominator/error statement
\cite[section ``Simultaneous approximation'']{HardyWright}; it is used later in
the threshold-witness proof in Appendix~\ref{app:threshold-witnesses}, and is not needed for this rounding estimate.
\item An encoded real algebraic coefficient can be approximated within
$2^{-k}$ in time polynomial in its encoding length and $k$, using
isolating-interval refinement and exact root counting; see
\cite[chapter ``Real Roots'']{BPR}. Bisection retains the half containing
the isolated root, or terminates exactly if the midpoint is that root.
\item A common positive dyadic $\Delta$ of polynomial encoding length
can be computed such that $p({\boldsymbol{x}})=0$ or $|p({\boldsymbol{x}})|\ge\Delta$ for every
${\boldsymbol{x}}\in[-T,T]^m\cap\Z^m$. To see uniformity, write
$p({\boldsymbol{x}})=s_0^{-1}\sum g_{\boldsymbol{\nu}}(\theta){\boldsymbol{x}}^{\boldsymbol{\nu}}$, with integral $g_{\boldsymbol{\nu}}$.
If their coefficients have magnitude at most $C$ and there are at most
$M=\binom{m+d}{d}$ monomials, the numerator at any integer ${\boldsymbol{x}}$ in the box
has coefficients bounded by $MCT^d$. Apply Fact~\ref{lem:separation}
to this bound and $s_0$. No integer points need be enumerated.
\item If $|c_{\boldsymbol{\nu}}-\widetilde c_{\boldsymbol{\nu}}|<\Delta/(4MT^d)$, then
\[
 \sup_{\boldsymbol{x}\in[-T,T]^m}|p({\boldsymbol{x}})-\widetilde p({\boldsymbol{x}})|<\Delta/4,
 \qquad
 p({\boldsymbol{x}})<0\ \Longleftrightarrow\ \widetilde p({\boldsymbol{x}})+\Delta/2<0
 \quad({\boldsymbol{x}}\in[-T,T]^m\cap\Z^m).
\]
The first claim follows by summing the coefficient errors times
$|{\boldsymbol{x}}^{\boldsymbol{\nu}}|\le T^d$. For the second, a negative value is at most $-\Delta$;
a nonnegative value, including zero, becomes strictly positive after
the shift. The precision requires only
$O(1+\log M+d\log T+\log(1/\Delta))$ bits.
\end{enumerate}
This is \emph{coefficient perturbation preserving integer feasibility on a
bounded box}. The error estimate is a Lipschitz bound in the coefficient
vector. For the related estimate obtained by perturbing the point instead,
see \cite[Lemma~3.1]{BDH}; one may take the box radius at least one.
The discrete sign-preservation viewpoint is developed by Frank--Tardos
\cite{FrankTardos} and, for rational polynomials on bounded integer boxes,
by Etscheid et al.\ \cite[Lemma~15 and Theorem~16]{EtscheidEtAl}.
Here the algebraic separation gap and the positive threshold shift give
the required strict-feasibility equivalence, including at exact zeros.

\subsection{Coefficient lengths through the quadratic induction}
\label{app:linear-witness-bound}
We make the bound in Lemma~\ref{lem:quadratic} quantitative. Throughout
this subsection, $m$ bounds the dimension and $D$ bounds the degree of
one fixed field $\Q(\theta)$. Represent each field element by a rational
polynomial of degree less than $D$ in $\theta$. Let $\tau\ge1$ bound the
bit length of each integer numerator and denominator in these
representations and in the rational constraints, as well as the
coefficients of the defining polynomial and the endpoints of the
isolating interval. This is an entrywise bound, not the total input
length. All constants below are independent of the number of constraints.

\begin{lemma}[Quantitative bound for quadratic witnesses]\label{lem:quantitative-quadratic-witness}
Under the hypotheses of Lemma~\ref{lem:quadratic}, with the entrywise encoding bound $\tau$ above, there is an effectively choosable absolute constant $c$ such that, if $R\cap\Z^m\cap\{q<0\}\ne\varnothing$, it contains a point $\boldsymbol x$ satisfying
\[
 \log_2(1+\|\boldsymbol x\|_\infty)
 \le (m+D+2)^{c(m+1)^4}(\tau+1).
\]
The coefficient bit lengths in the resulting bounded rational quadratic instance are at most $C_{m,D}(\tau+1)$ for an effectively computable constant $C_{m,D}$ depending only on $m,D$.
\end{lemma}
\begin{proof}

\medskip\noindent\textbf{One boundary reduction.}
There is an absolute constant $a$ such that, with
$K=(m+D+2)^a$, every boundary reduction in the proof can be carried out
with new coefficient bit lengths at most $K(\tau+1)$. To see this,
first clear denominators separately in each constraint row. A row has
at most $m+1$ entries, so its bit length grows by a factor depending
only on $m$; we never multiply denominators from different rows.
Similarly, the quadratic has only $O((m+1)^2D)$ rational coordinates,
so a common denominator for its coefficients costs a factor polynomial
in $m,D$.

The determinant and resultant in Appendix~\ref{app:eigenvalues} have
orders and degrees polynomial in $m,D$. Expanding a determinant adds
the bit lengths of its factors and the logarithm of the number of
summands. Consequently their coefficient bit lengths are at most
$(m+D+2)^{O(1)}(\tau+1)$. The Cauchy bounds therefore give
\[
 \log_2 H+\log_2(1/\mu)
 \le (m+D+2)^{O(1)}(\tau+1).
\]
It follows from the rounding precision in Lemma~\ref{lem:quadratic}
that each coordinate of the integer displacement $\boldsymbol u$ has
this same type of bound. The inequality
$|k_i|\le |h_i|+|A_i\boldsymbol u|$ then bounds the bit length of the
slice right-hand side by the same expression, regardless of the size
of the original negative point.

For completeness, a single integer equation admits a lattice
parameterization with this linear dependence on coefficient bit
length. Successively apply two-by-two extended-gcd transformations to
its row vector. The Bezout coefficients can be chosen no larger than
the entries being combined; multiplying at most $m$ such unimodular
matrices, and using cofactors for their inverses, gives entries of bit
length $m^{O(1)}(\tau+1)$ when the row entries have bit length $\tau$.
Apply this to the already enlarged slice data. The translation
$\boldsymbol z_0=(k_i/g)V_1$ obeys the same bound. The displayed
substitutions for $AU$, $B'$, $\boldsymbol b'$ and $b'_0$ contain only
polynomially many additions and products in $m,D$, of bounded algebraic
depth. Thus their rational coordinate bit lengths grow linearly in
$\tau+1$, with a factor polynomial in $m,D$. In fact the substitution
uses only rational linear combinations of the old quadratic
coefficients; it introduces no field extension. Enlarging $a$ gives
the asserted uniform value of $K$.

\medskip\noindent\textbf{Terminal cases.}
If the integer displacement is a recession direction, the standard
small integer-point bound for rational polyhedra
\cite[Corollary~17.1b]{Schrijver} gives $\boldsymbol x_0$ of coordinate
bit length $m^{O(1)}(\tau+1)$. This bound uses maximum row encoding
length, rather than the number of rows. To apply the flooring argument
when the polyhedron has lineality, first intersect it with a closed
coordinate orthant containing a feasible integer point. This adds only
$m$ unit-coefficient inequalities and gives a pointed polyhedron.
Caratheodory's theorem and flooring then give a feasible integer base
point using at most $m+1$ short vertices and $m$ short recession
generators. Their determinant bounds depend on row bit length and
$m$, not on the number of rows. The resultant bound for the
three coefficients of $q(\boldsymbol x_0+t\boldsymbol u)$ is again
linear in $\tau+1$. The integer $t>\max\{1,2M/\eta\}$ and the resulting
point therefore have bit length $(m+D+2)^{O(1)}(\tau+1)$.

If the quadratic is positive semidefinite, use a single existential
real variable to specify $\theta$ by its defining polynomial and
isolating interval. After substituting the coordinate polynomials,
the defining polynomials have degree at most $D+2$ and coefficient bit
length $(m+D+2)^{O(1)}(\tau+1)$. Add an integer objective coordinate
fixed to zero, so any feasible point is optimal. Theorem~1.1 of
\cite{KP}, with at most $m+1$ integer coordinates and one quantified
real variable, bounds the coordinate bit length of a feasible integer
point by
\[
 J(\tau+1),\qquad J=(m+D+2)^{O((m+1)^4)}.
\]
This is Theorem~\ref{thm:convex-integer}(a) applied to the expanded rational system with $k=1$, as prescribed in part~(c). Only the projected set must be convex.
The theorem allows strict inequalities and does not put the number
of defining polynomials in this size bound. We use its size bound here,
not its integer-feasibility algorithm: the later algorithm solves the
bounded rational IQP instead. The zero-dimensional terminal case is immediate.

\medskip\noindent\textbf{Iteration and lifting.}
Write $\tau_0=\tau$ and let $\tau_j$ bound the coefficient bit lengths
after $j$ reductions. Increase $K$ to be at least two. Since
$\tau_{j+1}\le K(\tau_j+1)$, induction gives
$\tau_j+1\le(2K)^j(\tau+1)$ for $j\le m$.
The defining polynomial and isolating interval of the field do not
change and remain covered by these bounds. Lifting $\boldsymbol z$ through
$\boldsymbol x=\boldsymbol z_0+U\boldsymbol z$ adds at most
$K(\tau_j+1)+O(\log(m+1))$ to its maximum coordinate bit length.
Summing these contributions and the terminal bound gives
\[
 \log_2(1+\|\boldsymbol x\|_\infty)
 \le (J+mK+m)(2K)^{m+1}(\tau+1)
 \le (m+D+2)^{c(m+1)^4}(\tau+1)
\]
for a sufficiently large, effectively choosable absolute constant $c$.
This proves the bound used in Lemma~\ref{lem:quadratic}. In particular,
there is no iterated power of the input length hidden in the induction.

\medskip\noindent\textbf{The bounded rational quadratic.}
Choose an integer $C_{m,D}$ satisfying the last bound and set
$T=2^{\lceil C_{m,D}(\tau+1)\rceil+1}$. Evaluating the quadratic at an
integer point of this box increases the numerator coefficient bit
length by at most $O(\log T+\log(m+1))$, after denominators are cleared.
The resultant in Appendix~\ref{app:separation} consequently gives a
uniform gap with
\[
 \log_2(1/\Delta)\le C'_{m,D}(\tau+1).
\]
The precision in Proposition~\ref{prop:bounded-box-approximation}
is also at most $C''_{m,D}(\tau+1)$. Hence the rational quadratic and
box constraints passed to IQP have entry bit lengths linear in
$\tau+1$, with a computable factor depending only on $m,D$.
Computing these bounds and approximations uses a fixed-degree
polynomial in $\tau+1$, with a factor depending on $m,D$.
The box adds only $2m$ inequalities; it does not enumerate slices or
integer points.

\end{proof}

\subsection{Running time of the unboundedness algorithm}
\label{app:runtime}
\begin{proof}[Detailed running-time proof for Theorem~\ref{thm:decision}]
Write $\varphi$ for total binary input length, $n$ for the dimension,
and $m$ for the original number of inequalities. The explicit input
convention gives $m,n\le\varphi$. We show that the algorithm of
Proposition~\ref{prop:directn} can be implemented in
\[
 2^{n^{O(1)}}(1+\varphi)^{O(n^3)}
\]
bit operations. Here $2^{n^{O(1)}}$ means at most $2^{C(n+1)^c}$
for some absolute, effectively choosable constants $C,c$; we do not
optimize $c$. For readability, write $g(n)$ for dimension-only factors
in the accounting below. We then prove that every such factor is
bounded by $2^{n^{O(1)}}$. All exponents denoted $O(n)$, $O(n^2)$,
and $O(n^3)$ below have absolute constants. This is a conservative bound for explicit
hull and face enumeration, not a claim of optimal dimension dependence.

\medskip\noindent\textbf{Integer hull and faces.}
The truncation in Lemma~\ref{lem:hullalgorithm} can be chosen as the
intersection of $P$ with a rational box of polynomial encoding length.
Indeed, the flooring argument bounds the coordinates of the required
integer base points using the vertex and ray bounds; adding the box
retains those points. It adds $2n$ inequalities. The
Cook--Hartmann--Kannan--McDiarmid bound \cite{CHKM} gives at most
\[
 V=g(n)(1+\varphi)^{O(n)}
\]
vertices of its integer hull. Each vertex has coordinate encoding
length polynomial in the original input length with absolute exponent
\cite[Chapter~17]{Schrijver}.

One can enumerate these vertices within $g(n)(1+\varphi)^{O(n^2)}$
time. For example, use incremental convex-hull construction with an
integer linear optimization oracle over the bounded truncation.
First obtain a vertex by lexicographically optimizing the coordinates.
Maintain an affinely independent collection of discovered vertices.
For each vector in a basis of the orthogonal complement of its affine
span, maximize and minimize the corresponding linear functional over
the feasible integer points. Either all these values agree with the
span, proving it is the full affine hull, or lexicographic refinement
of a deviating optimum gives a vertex outside the span. At most $n$
such enlargements are needed. In that affine hull, enumerate candidate
facets of the convex hull of the vertices found so far and test their
inequalities by integer linear optimization. A violated facet gives
a new vertex, again by lexicographic refinement with at most $n$
further optimizations. Each refinement restricts to the previously
optimal face, so the point returned is a vertex of the full integer
hull, not merely an arbitrary improving integer point. There are at
most $V$ vertex insertions and $V^{O(n)}$ candidate systems per
iteration. If no facet is violated, the current hull is the integer
hull. Integer infeasibility and a zero-dimensional hull are handled
before facet enumeration. For a uniform bound, these bounded linear
integer programs can be solved by the cited IQP algorithm with zero
quadratic part in $2^{O(n\log(n+1))}(1+\varphi)^{O(n)}$ time per
call, including lexicographic refinements. Combined with the
$V^{O(n)}$ candidate systems, this is sufficient for the stated
$g(n)(1+\varphi)^{O(n^2)}$ bound; sharper output-sensitive
enumeration is not needed.

The recession cone has at most $g(n)(m+1)^{O(n)}$ generators, including
a signed basis for its lineality space. Homogenize the description
$H=\conv(B)+K$ using generators $(\boldsymbol u,1)$ for
$\boldsymbol u\in B$ and $(\boldsymbol r,0)$ for generators of $K$.
The span of any face of this cone has a basis drawn from at most $n+1$
of these generators. Enumerate those subsets and test whether their
span $W$ is a face span. Write the homogenized generators as
$\boldsymbol a_1,\ldots,\boldsymbol a_v$, and let the columns of $U_W$
be a rational basis of $W$. Solve the rational LP feasibility problem
\[
 U_W^\top\boldsymbol c=\boldsymbol0,\qquad
 \boldsymbol c^\top\boldsymbol a_j\le-1
 \quad(\boldsymbol a_j\notin W),
\]
so that the first condition makes the functional vanish on $W$.
If this system is feasible, the exposed face is exactly
the cone generated by the $\boldsymbol a_j$ in $W$: no nonnegative
combination using an outside generator can have zero scalar product.
Its span is $W$, since the selected subset spans $W$. Conversely, every
face is exposed; a supporting functional can be scaled to satisfy
all the displayed inequalities. This proves that the test enumerates
exactly the face spans, including in the presence of lineality.
Include the empty subset to cover the zero-dimensional span. The full
cone is obtained by a subset spanning all the generators; its test
has no outside-generator inequalities.

Retain a face precisely when it contains a generator with last
coordinate one, and deduplicate by its span. These are exactly the
nonempty faces of $H$. The procedure takes $V^{O(n)}$ time after
enlarging $V$ to include recession generators: there are at most
$\sum_{j=0}^{n+1}\binom{V}{j}$ subsets, and every test is an LP in
$n+1$ variables with at most $V+O(n)$ constraints.
To obtain a complete inequality description of a lower-dimensional
$H$, include equations for its affine hull as well as its relative
facet inequalities. The affine hull is obtained by intersecting the
span of the homogenized cone with the last-coordinate-one hyperplane;
its equations contribute at most $2n$ inequalities.
Thus the number $M_H$ of inequalities describing $H$ and the number
$F_H$ of its faces both satisfy
\[
 M_H,F_H\le g(n)(1+\varphi)^{O(n^2)}.
\]
Their individual coefficients and the relative-interior points
$\boldsymbol p_G$ have polynomial bit length with absolute exponent,
by determinant bounds and rational LP. Face descriptions use the
inequalities of $H$ and at most $n$ additional independent equations.

\medskip\noindent\textbf{Directions and field degrees.}
Apply the quantitative bounds in
Proposition~\ref{thm:algebraic-sampling}(a)--(b). In particular, the exponent
of the coefficient bit length is absolute, and sample degrees do not
depend on the number of constraints. Coefficients in one encoded field
are handled by one additional variable. This changes the degree
parameter, but not the $O(n)$ exponent on the number of constraints.

In the first zero-cone decomposition, each face of $K$ uses its
original $m$ inequalities and at most $n$ independent equations.
The resulting cone adds at most $n$ equations defining a subspace.
The second decomposition has the same form, with only $O(n)$ more
rows, rather than the total output of the first decomposition as its
input. Thus, for each face $G$ of $H$, the number of generated
candidate directions is at most $g(n)(m+n+1)^{O(n)}$.
The two successive samples enlarge the field degree to at most
$D_n=2^{O((n+1)^2)}$, as justified below. Their coefficient bit lengths
are at most $g(n)(1+\varphi)^{O(n)}$, as are those of the subsequent
linear algebra and generators. Independent samples stay in separate
fields. All this work, over all $F_H$ faces, takes at most
$g(n)(1+\varphi)^{O(n^2)}$ time. The tests in Steps~1 and~2 satisfy
smaller bounds of the same form.

\medskip\noindent\textbf{Quadratic searches and total time.}
There are at most
\[
 F_H\,g(n)(m+n+1)^{O(n)}
 \le g(n)(1+\varphi)^{O(n^2)}
\]
quadratic searches. Each uses a face of $H$ with at most $M_H+O(n)$
constraints and algebraic coefficients of bit length at most
$g(n)(1+\varphi)^{O(n)}$, in a field of degree at most $D_n$.
The linear coefficient-length bound of
Appendix~\ref{app:linear-witness-bound} gives a bounded rational IQP
instance of total length
\[
 \sigma\le g(n)(1+\varphi)^{O(n^2)}.
\]
Constructing it costs a fixed-degree polynomial in this length, with a
factor depending only on $n$. The total-input IQP bound
\cite[Theorem~1.1]{AHHidden} is
$2^{O(n\log(n+1))}(1+\sigma)^{O(n)}$.
Substitution and multiplication by the number of calls give the
claimed $g(n)(1+\varphi)^{O(n^3)}$ bound.

\medskip\noindent\textbf{Conversion to one number field.}
We give the uniform accounting behind the field-degree claim; a
fixed-degree polynomial-time statement alone would not suffice here.
Suppose a sample in $k$ coordinates is returned as
\[
 p(\alpha)=0,\qquad
 x_i=g_i(\alpha)/g_0(\alpha),\qquad g_0(\alpha)\ne0,
\]
with a real root $\alpha$ selected by its Thom encoding, degrees at
most $d$, and integer coefficient bit lengths at most $h$.
An isolating interval can be used instead, with its endpoint lengths
included in $h$. There is a conversion to
our power-basis representation in $(k+d+h+1)^{O(1)}$ bit
operations, with an absolute exponent. More precisely, the resulting
coefficient and interval-endpoint bit lengths are
$(k+d+1)^{O(1)}(h+1)$.

First remove repeated factors of $p$ and factor its primitive part
over $\Q$ using the polynomial-time algorithm of
Lenstra--Lenstra--Lov\'asz~\cite{LLLFactor}. This is factorization of
rational polynomials, not integer factorization or factorization over
an unspecified extension field. Root isolation and the supplied root
encoding identify the irreducible factor $p_*$ having $\alpha$ as a
root, and give a rational isolating interval; see
\cite[Chapters~10--12]{BPR}. The usual univariate factor-height and
root-separation bounds give coefficient and endpoint bit lengths
polynomial in $d$ and linear in $h+1$. In the field
$\Q[t]/(p_*)$, invert $g_0$ and reduce $g_i g_0^{-1}$ modulo $p_*$.
The inverse exists because $g_0(\alpha)\ne0$. These operations can be
performed by rational linear algebra on matrices of order at most
$d$ (or the extended Euclidean algorithm). Explicitly, if
$e=\deg p_*$, form the $e\times e$ matrix whose $j$th column
is the power-basis coefficient vector of $g_0(t)t^{j-1}$ modulo
$p_*$. Solving this matrix system with right-hand side
$(1,0,\ldots,0)^\top$ gives $g_0^{-1}$ modulo $p_*$.
The matrix is nonsingular because $p_*$ is irreducible and
$g_0(\alpha)\ne0$. Determinant bounds
show that their coefficient lengths are polynomial in $k,d$
and linear in $h+1$. This proves the asserted conversion bounds.
No search for an additional primitive element is necessary: $\alpha$
already generates a field containing every returned coordinate.

This observation also handles a sample over an existing field
$\Q(\theta)$. Replace each coefficient by its polynomial expression
in a new real variable $z$, and impose the defining equation and
isolating interval for $\theta$ on $z$. If the original polynomial
degree is at most $d$ and the old field degree is $D$, the resulting
rational system has one extra variable and degree at most $d+D$.
Clear denominators separately in each polynomial. The number of
coefficients per polynomial is at most $(n+D+d+2)^{O(n+1)}$, so this
expansion and denominator clearing have that same factor in their
size bounds. The sample includes $z$ among its coordinates. After
the conversion just described, both $\theta=z$ and all new coordinates
are polynomials in one selected root $\alpha$. Substituting the
expression for $z$ into an old coefficient and reducing modulo $p_*$
therefore embeds the old data into the new field exactly. Polynomial
composition modulo $p_*$ has degree and coefficient-length bounds
polynomial in the two field degrees and linear in the old and new
coefficient lengths. Thus this step neither forms a splitting field
nor combines the fields of different samples.

\medskip\noindent\textbf{Uniform bounds for the two sampling levels.}
In the first application of Lemma~\ref{lem:zero}, all input data are
rational and the polynomial degrees are at most three. The sample
bounds in Proposition~\ref{thm:algebraic-sampling}(b) give degree
$D_1=2^{O(n+1)}$. The preceding conversion and the subsequent
linear algebra keep coefficient lengths within a factor
$2^{n^{O(1)}}$ of their rational input lengths. For the second
application, use the extra-variable construction following
Proposition~\ref{thm:algebraic-sampling}(c), with $D=D_1$ and
$d\le3$. Its sampling degree is at most
\[
 D_2\le (D_1+3)^{O(n+2)}=2^{O((n+1)^2)}.
\]
The conversion does not increase this degree. All equations, Hessian
kernels, and cone generators on this branch then lie in this one
field. Computing kernels and generators uses matrices of order at
most $n$ over it. Fraction-free elimination, or determinant formulas
followed by reduction modulo $p_*$, gives coefficient lengths
polynomial in $n,D_2$ times the incoming lengths. Sign tests and root
refinement have polynomial bit complexity in these representations
and the requested precision~\cite[Chapters~10--12]{BPR}.

Only the two sampled zeros are used to extend a branch's field.
Samples from feasibility tests identifying face spans are discarded;
the span itself is computed from the input rows. Samples from other
faces and from Steps~1 and~2 likewise need not be combined with this
branch. This is why the number of faces does not enter the degree
bound. The sampling costs have factors $(d+D)^{O(n)}$, not
$2^{D^{O(n)}}$. Substituting $D_1$ and then $D_2$ in all these
size and time bounds therefore produces only $2^{n^{O(1)}}$ factors.
The two sampling levels and the bounded number of subsequent linear
algebra stages also preserve the previously stated
$(1+\varphi)^{O(n)}$ bound on individual coefficient lengths.

\medskip\noindent\textbf{The remaining dimension-only factors.}
The rational truncation, vertex and ray bounds, and the
Cook--Hartmann--Kannan--McDiarmid vertex bound use determinants of
order $O(n)$ and powers with polynomial exponents in $n$
\cite{Schrijver,CHKM}. Their dimension-only constants are bounded by
$2^{n^{O(1)}}$. Integer linear optimization in the enumeration can
be implemented by the cited IQP algorithm with zero quadratic part;
its dimension-only factor is $2^{O(n\log(n+1))}$.
The subset enumerations above raise these factors to powers $O(n)$
a bounded number of times. Rational LP and linear algebra have
absolute polynomial bit complexity in the displayed inputs. Hence
all dimension-only factors in the hull and face construction are
also bounded by $2^{n^{O(1)}}$.

For a quadratic search, put $D=D_2$. The bound proved in
Appendix~\ref{app:linear-witness-bound} satisfies
\[
 C_{n,D}\le(n+D+2)^{c(n+1)^4}=2^{n^{O(1)}}.
\]
The same conclusion holds for $C'_{n,D}$ and $C''_{n,D}$ there:
after the box radius is fixed, the separation resultant has order
polynomial in $n,D$, so its coefficient lengths and the required
approximation precision are polynomial in $n,D$ times
$C_{n,D}(\tau+1)$. The induction has at most $n$ steps and never
extends the field. We use only the Khachiyan--Porkolab witness-size
bound, not an additional invocation of its feasibility algorithm.
It follows that constructing each rational IQP has only a
$2^{n^{O(1)}}$ dimension-only factor. Its total length obeys
\[
 \sigma\le 2^{n^{O(1)}}(1+\varphi)^{O(n^2)}.
\]
Finally, raising this bound to the $O(n)$ power in the IQP algorithm
and multiplying by at most
$2^{n^{O(1)}}(1+\varphi)^{O(n^2)}$ calls gives
\[
 2^{n^{O(1)}}(1+\varphi)^{O(n^3)}.
\]
All algorithms and bounds used above are effective and have absolute
constants. This proves the claimed rough order of the dimension
factor without selecting an optimized degree for its exponent.
The argument does not give the IQP exponent $O(n)$ in the original
input length, nor does it remove the original right-hand side from
the factor with dimension-dependent exponent. Those stronger
conclusions would require a different accounting or a reduction
avoiding the explicit integer-hull description.
\end{proof}

% Full fixed-dimensional proof, using only results in the main paper and classical approximation.
\section{Short integer points below a threshold}\label{app:threshold-witnesses}

We prove Theorem~\ref{thm:main}. Theorem~\ref{thm:decision} supplies a short algebraic decreasing ray, but the ray need not contain any integer point beyond its base. The argument below approximates a distant point on the ray while keeping certain coordinates exactly zero. These equalities prevent a positive higher-degree term from destroying descent.

\subsection{Choosing a decreasing ray on the orthant}
We use the cubic decomposition and ray coefficients defined in Section~\ref{sec:preliminaries}.

\begin{proposition}[A decreasing ray with polynomial encoding length]\label{app:prop:orthant-ray}
For each fixed $m$, if a rational cubic on $\R_+^m$ has an integer-based decreasing real ray, it has such a ray $({\boldsymbol{z}},{\boldsymbol{d}})$ with short ${\boldsymbol{z}}$ and short algebraic ${\boldsymbol{d}}$ of degree bounded only by $m$. It can be selected in one of these forms:
\begin{enumerate}[label=(\alph*)]
\item ${\boldsymbol{z}}=\boldsymbol0$ and $F({\boldsymbol{d}})<0$;
\item ${\boldsymbol{z}}=\boldsymbol0$, $F({\boldsymbol{d}})=0$, and $Q({\boldsymbol{d}})<0$;
\item $F\ge0$ on the orthant, $Q\ge0$ at every orthant zero of $F$, and
\[
 F(\boldsymbol{d})=Q(\boldsymbol{d})=0,\quad \boldsymbol{\gamma}(\boldsymbol{d})^\top \boldsymbol{z}=0,\quad \ell(\boldsymbol{z},\boldsymbol{d})<0.
\]
\end{enumerate}
\end{proposition}
\begin{proof}
If $F(\boldsymbol{d})<0$ for some orthant direction, Proposition~\ref{thm:algebraic-sampling}(a)--(b) samples such a direction on the unit sphere, giving (a). If not, $F\ge0$ on the orthant. If $F(\boldsymbol{d})=0$ and $Q(\boldsymbol{d})<0$ is possible, the same sampling result gives (b).

In the remaining case, $Q\ge0$ on every orthant zero of $F$. The assumed ray and Theorem~\ref{thm:integer-ray} imply integer unboundedness. Apply Theorem~\ref{thm:decision} in dimension $m$ to obtain a short integer base $\boldsymbol{z}$ and a short algebraic descent direction $\boldsymbol{d}$. The sampling and arithmetic in that theorem bound its field degree solely in terms of $m$. Since $F\ge0$, descent forces $F(\boldsymbol{d})=0$. Lemma~\ref{lem:signs} gives
\[
 b(\boldsymbol{z},\boldsymbol{d})=Q(\boldsymbol{d})+
 \boldsymbol{\gamma}(\boldsymbol{d})^\top\boldsymbol{z}\ge0.
\]
Descent therefore forces both nonnegative terms to vanish and $\ell(\boldsymbol{z},\boldsymbol{d})<0$, which is (c). This reuses the algorithm rather than repeating its zero-cone construction.
\end{proof}

\subsection{Approximating distant points on the ray}

The next lemma is an immediate consequence of Dirichlet's simultaneous approximation theorem, applied to $T\boldsymbol d$; see \cite[section ``Simultaneous approximation'']{HardyWright}. Nonnegativity, preservation of zero coordinates, and the size estimate are elementary consequences. No algebraicity assumption on $\boldsymbol d$ is needed. We retain the classical pigeonhole proof to make the precise bounds, including the strict error inequality, explicit.

\begin{lemma}[Dirichlet approximation, with coordinate consequences {\cite[section ``Simultaneous approximation'']{HardyWright}}]\label{app:lem:ray-approximation}
One can approximate a sufficiently distant point on a nonnegative ray by an integer point while preserving its zero coordinates. Precisely, let ${\boldsymbol{d}}\in\R_+^m$, $T\ge1$ an integer, and $N\ge2$ an integer. There exist integers $1\le q\le N^m$ and ${\boldsymbol{v}}\in\Z_+^m$ such that, with $t=qT$,
\[
 T\le t\le TN^m,\qquad \norm{\boldsymbol{v}-t \boldsymbol{d}}_\infty<1/N,
 \qquad d_i=0\Longrightarrow v_i=0.
\]
Also $\norm{\boldsymbol v}_\infty\le TN^m\norm{\boldsymbol d}_\infty+1$.
\end{lemma}
\begin{proof}[Classical pigeonhole proof, with coordinate consequences]
Partition $[0,1)^m$ into $N^m$ half-open cubes of side $1/N$. Among the $N^m+1$ fractional-part vectors of $jT{\boldsymbol{d}}$, $0\le j\le N^m$, two belong to one cube. Subtraction gives the asserted $q$ and integer ${\boldsymbol{v}}$. Since $td_i\ge0$ and the error is less than $1/N\le1/2$, no coordinate of ${\boldsymbol{v}}$ can be negative. If $d_i=0$, that coordinate is an integer of absolute value less than one and hence is zero. The size bound follows by the triangle inequality.
\end{proof}

\subsection{Preserving the negative leading coefficient}

\begin{proposition}[Threshold witnesses on the orthant]\label{app:prop:orthant-threshold}
Fix $m$ and a degree bound for ${\boldsymbol{d}}$. For any ray $({\boldsymbol{z}},{\boldsymbol{d}})$ satisfying one of the three cases of Proposition~\ref{app:prop:orthant-ray} and any $\tau\in\Q$, there is ${\boldsymbol{x}}\in\Z_+^m$ with $f({\boldsymbol{x}})<\tau$ whose size is polynomial in the input, ray representation, and threshold sizes; more precisely, $\log_2(1+\norm{\boldsymbol{x}}_\infty)$ is bounded by a polynomial in the input and ray sizes plus $\size(\tau)$.
\end{proposition}
\begin{proof}
For cases (a) and (b), put $R=\R_+^m$ and $k=3$ or $k=2$, respectively. In case (c), set
\[
 I=\{i:\gamma_i(\boldsymbol{d})>0\},\qquad R=\{\boldsymbol{x}\ge\boldsymbol0:x_i=0\ (i\in I)\},\qquad k=1.
\]
Lemma~\ref{lem:signs} gives $d_i=0$ on $I$. Nonnegativity of ${\boldsymbol{z}},\boldsymbol{\gamma}({\boldsymbol{d}})$ and $\boldsymbol{\gamma}({\boldsymbol{d}})^\top {\boldsymbol{z}}=0$ give $z_i=0$ on $I$. Therefore ${\boldsymbol{z}},{\boldsymbol{d}}\in R$, and $b({\boldsymbol{x}},{\boldsymbol{d}})=0$ for all ${\boldsymbol{x}}\in R$. This is a rational coordinate face even when ${\boldsymbol{d}}$ is irrational.

For a perturbation ${\boldsymbol{e}}$, expand exactly
\begin{equation}\label{app:eq:threshold-perturb}
 f(\boldsymbol{z}+t \boldsymbol{d}+\boldsymbol{e})-\tau=\sum_{j=0}^3 c_j(\boldsymbol{e})t^j,
\end{equation}
where $c_0({\boldsymbol{e}})=f({\boldsymbol{z}}+{\boldsymbol{e}})-\tau$, $c_1({\boldsymbol{e}})=\ell({\boldsymbol{z}}+{\boldsymbol{e}},{\boldsymbol{d}})$, $c_2({\boldsymbol{e}})=b({\boldsymbol{z}}+{\boldsymbol{e}},{\boldsymbol{d}})$, and $c_3({\boldsymbol{e}})=F({\boldsymbol{d}})$. The selected coefficient $c_k(0)$ is strictly negative. All coefficients of the $c_j$ have short representations in the field of ${\boldsymbol{d}}$. Fact~\ref{lem:separation} provides a short rational $\eta>0$ with $c_k(0)\le-\eta$. Bounding coefficient sums and derivative coefficient sums on $\norm{\boldsymbol e}_\infty\le1$ gives short rationals $U_0,L_0\ge1$, independent of $\tau$, such that, with $U=U_0+|\tau|$,
\[
 |c_j(\boldsymbol{e})|\le U,\qquad |c_k(\boldsymbol{e})-c_k(0)|\le L_0\norm{\boldsymbol{e}}_\infty.
\]
Choose short positive rational $\delta\le\min\{1/2,\eta/(2L_0)\}$ and set $T=\lfloor1+6U/\eta\rfloor+1$.

For $\norm{\boldsymbol e}_\infty\le\delta$ we have $c_k({\boldsymbol{e}})\le-\eta/2$. In case (a) there are no higher coefficients. In case (b), $c_3=0$. In case (c), if $e_i=0$ on $I$, then $\boldsymbol{\gamma}({\boldsymbol{d}})^\top {\boldsymbol{e}}=0$, and $c_2({\boldsymbol{e}})=0$ as well as $c_3=0$. Thus for these perturbations and every $t\ge T$,
\[
 f(\boldsymbol{z}+t \boldsymbol{d}+\boldsymbol{e})-\tau
 \le-\tfrac\eta2t^k+U\sum_{j<k}t^j
 \le-\tfrac\eta2t^k+3Ut^{k-1}<0.
\]
Set $N=\max\{2,\lceil1/\delta\rceil\}$. Lemma~\ref{app:lem:ray-approximation} gives ${\boldsymbol{v}}\ge\boldsymbol0$ integer and $t\in[T,TN^m]$ such that ${\boldsymbol{e}}={\boldsymbol{v}}-t{\boldsymbol{d}}$ satisfies $\|\boldsymbol{e}\|_\infty<1/N$. In case (c), $e_i=0$ on $I$ because both $d_i$ and $v_i$ are zero. Hence ${\boldsymbol{x}}={\boldsymbol{z}}+{\boldsymbol{v}}$ is integer feasible and satisfies the strict threshold.

Finally $\log T$, $\log N$, and $\log(1+\norm{\boldsymbol d}_\infty)$ are polynomially bounded in the input, ray, and threshold sizes. The bound on ${\boldsymbol{v}}$ in Lemma~\ref{app:lem:ray-approximation} proves the claimed size.
For the additive form, note that $\tau$ enters only through $c_0$. Thus $\eta,L_0,\delta,N$ are independent of $\tau$, and our choice of $T$ gives
\[
 T\le 2+6(U_0+|\tau|)/\eta
 \le(2+6U_0/\eta)(1+|\tau|).
\]
Consequently,
\[
 \log_2T\le\log_2(2+6U_0/\eta)+\size(\tau).
\]
The bound from Lemma~\ref{app:lem:ray-approximation} now yields
\[
 \log_2(1+\|\boldsymbol x\|_\infty)
 \le \log_2T+m\log_2N+
       \log_2(2+\|\boldsymbol z\|_\infty+\|\boldsymbol d\|_\infty).
\]
All terms except $\size(\tau)$ are bounded by an effectively computable polynomial in the input and ray encoding lengths. The pigeonhole argument is used only for existence; no enumeration of $N^m$ points is asserted to be efficient.
\end{proof}

\begin{remark}
In the linear-descent case, preserving the specified zero coordinates keeps the quadratic coefficient exactly zero. Arbitrary rounding would not preserve this equality and could introduce a positive quadratic term, overwhelming the negative linear term for large $t$.
\end{remark}

\subsection{Passing from an orthant to a polyhedron}
\begin{proof}[Proof of Theorem~\ref{thm:main}]
By Lemma~\ref{lem:cover}, the integer points of $P$ are covered by finitely many sets $\boldsymbol p+R\Z_+^m$. Since $f$ is unbounded below, it is unbounded below on at least one of these sets. Indeed, otherwise the minimum of their finitely many lower bounds would bound $f$ on all of $P\cap\Z^n$.

Choose such a piece and put
\[
 g(\boldsymbol u)=f(\boldsymbol p+R\boldsymbol u),\qquad \boldsymbol u\in\R_+^m.
\]
Here $1\le m\le n$: a zero-dimensional piece is a singleton. The data $\boldsymbol p,R$ and the coefficients of $g$ have encoding length polynomial in $\varphi$. Since $n$ is fixed, so is $m$.

Theorem~\ref{thm:integer-ray} supplies an integer-based decreasing ray for $g$. Proposition~\ref{app:prop:orthant-ray} selects one with polynomial encoding length and bounded field degree. Proposition~\ref{app:prop:orthant-threshold} then gives $\boldsymbol u\in\Z_+^m$ with $g(\boldsymbol u)<\tau$ and
\[
 \log_2(1+\|\boldsymbol u\|_\infty)
 \le a_n(\varphi)+\size(\tau)
\]
for an effectively computable polynomial $a_n$. Taking a common bound over $1\le m\le n$ is valid because $n$ is fixed.

The point $\boldsymbol x=\boldsymbol p+R\boldsymbol u$ is integer feasible and satisfies $f(\boldsymbol x)<\tau$. Moreover,
\[
 1+\|\boldsymbol x\|_\infty
 \le(1+\|\boldsymbol p\|_\infty+\|R\|_\infty)
       (1+\|\boldsymbol u\|_\infty).
\]
The first factor has polynomial binary length. Absorbing its logarithm into $a_n$ gives the polynomial $p_n$ in the theorem and preserves the additive dependence on $\size(\tau)$.

This proof uses the unboundedness algorithm, not the threshold-witness result, to obtain the ray. It does not use any finite-optimization or NP-membership result. The finite cover and the pigeonhole argument establish existence; no efficient enumeration of their elements is required.
\end{proof}

\section*{Declarations}
\begin{itemize}
\item \textbf{Funding.} Alberto Del Pia is partially funded by AFOSR grant FA9550-23-1-0433 and ONR grant N00014-25-1-2490. Any opinions, findings, and conclusions or recommendations expressed in this material are those of the authors and do not necessarily reflect the views of the Air Force Office of Scientific Research or the Office of Naval Research. Cinar Ari and Robert Hildebrand have no funding to declare.
\item \textbf{Competing interests.} Alberto Del Pia is an Associate Editor of Mathematical Programming. The authors have no other relevant financial or non-financial interests to disclose.
\item \textbf{Data availability.} No datasets were generated or analysed in this work.
\item \textbf{Code availability.} Not applicable.
\item \textbf{Ethics approval and consent.} Not applicable.
\item \textbf{Use of AI tools.} The authors used the large language models Claude (Anthropic) and ChatGPT (OpenAI) extensively in preparing this paper, including developing and checking proofs, drafting and reorganizing the text, and preparing figures. The authors have verified all mathematical content and take full responsibility for the paper.
\end{itemize}

\end{document}